\documentclass[12pt]{amsart}

\usepackage{amsmath,amssymb,amsthm}
\usepackage[a4paper,margin=1.1in]{geometry}
\usepackage{enumitem}
\usepackage[T1]{fontenc}
\usepackage{lmodern}
\usepackage{microtype}
\usepackage{hyperref}
\usepackage{xcolor}
\hypersetup{colorlinks=true,linkcolor=teal,citecolor=blue,urlcolor=teal}

\numberwithin{equation}{section}
\newtheorem{theorem}{Theorem}[section]
\newtheorem{proposition}[theorem]{Proposition}
\newtheorem{lemma}[theorem]{Lemma}
\newtheorem{corollary}[theorem]{Corollary}
\theoremstyle{remark}
\newtheorem{remark}[theorem]{Remark}

\newcommand{\ZZ}{\mathbb{Z}}
\newcommand{\QQ}{\mathbb{Q}}
\newcommand{\RR}{\mathbb{R}}
\newcommand{\NN}{\mathbb{N}}
\newcommand{\PP}{\mathbb{P}}
\newcommand{\bx}{\mathbf{x}}
\newcommand{\by}{\mathbf{y}}
\newcommand{\bz}{\mathbf{z}}
\newcommand{\bk}{\mathbf{k}}
\newcommand{\bl}{\mathbf{l}}
\newcommand{\bm}{\mathbf{m}}
\newcommand{\bu}{\mathbf{u}}
\newcommand{\bv}{\mathbf{v}}
\newcommand{\bw}{\mathbf{w}}
\newcommand{\ba}{\mathbf{a}}
\newcommand{\bb}{\mathbf{b}}
\newcommand{\bc}{\mathbf{c}}
\newcommand{\bzero}{\mathbf{0}}
\newcommand{\bnu}{\boldsymbol{\nu}}

\newcommand{\bell}{\boldsymbol{\ell}}
\newcommand{\bgam}{\boldsymbol{\gamma}}
\newcommand{\bth}{\boldsymbol{\theta}}

\newcommand{\cH}{\mathcal{H}}

\newcommand{\cR}{\mathcal{R}}
\newcommand{\cE}{\mathcal{E}}
\newcommand{\cU}{\mathcal{U}}

\newcommand{\fS}{\mathfrak{S}}
\newcommand{\fJ}{\mathfrak{J}}
\newcommand{\fM}{\mathfrak{M}}
\newcommand{\fF}{\mathfrak{F}}
\newcommand{\sumstar}{\sideset{}{^*}\sum}
\newcommand{\one}{\mathbf{1}}
\newcommand{\Qt}{\widetilde{Q}}
\newcommand{\cf}{\operatorname{cf}}
\newcommand{\meas}{\operatorname{meas}}
\newcommand{\supp}{\operatorname{supp}}

\newcommand{\eps}{\varepsilon}
\allowdisplaybreaks
\begin{document}

\title[Intersections of cubic and quadric hypersurfaces in $28$ variables]{Rational points on intersections of cubic and quadric hypersurfaces in $28$ variables}
\author{Esrafil Ali Molla}
\address{Department of Mathematics, Indian Institute of Technology Bombay, Mumbai 400076, India}
\email{esrafil.math@gmail.com}
\date{\today}

\begin{abstract}
Let $X\subset\mathbb{P}^{n-1}$ be a non-singular complete intersection of a cubic and a quadric hypersurface defined over $\mathbb{Q}$. In this article we establish an asymptotic formula for a smoothly weighted count of the integral points on $X$ in an expanding box, provided that $n\geqslant28$. We deduce that $X$ satisfies the Hasse principle and weak approximation.
\end{abstract}

\maketitle

\setcounter{tocdepth}{1}
\tableofcontents

\section{Introduction}
Let $C,Q\in\QQ[x_1,\dots,x_n]$ be a cubic form and a quadratic form whose common zero locus is a complete intersection $X\subset\PP^{n-1}$. This paper is concerned with the Hasse principle for $X$. Thus we would like to show that $X(\QQ)$ is non-empty as soon as $X$ has points over $\RR$ and over $\QQ_p$ for every prime $p$, under the mildest possible assumption on the number of variables $n$.

For complete intersections cut out by forms of the same degree, a classical theorem of Birch~\cite{Bir} establishes the Hasse principle when the number of variables is sufficiently large in terms of the degree, the number of forms and the dimension of a certain singular locus. In Birch's theorem the number of variables has to grow quadratically with the number of forms. For systems of quadratic forms and of cubic forms that define a smooth complete intersection, Rydin Myerson~\cite{RM18,RM19} has shown that linear growth suffices. For a non-singular intersection of two cubic hypersurfaces, Northey and Vishe~\cite{NV} have established the Hasse principle when $n\geqslant39$. Birch's method does not adapt easily to forms of differing degrees, because the process of differencing loses all trace of the forms of lower degree. The main general result for systems of forms of differing degrees is due to Schmidt~\cite{Sch}. For a cubic form and a quadratic form that are both diagonal, work of Wooley~\cite{Woo91,Woo98} handles $n\geqslant13$, under mild conditions on the coefficients. For general forms the first results are due to Browning, Dietmann and Heath-Brown~\cite{BDHB}. Among other things they proved that if $X$ is non-singular and $n\geqslant29$, then $X(\QQ)\neq\emptyset$ if and only if $X(\RR)\neq\emptyset$; in this range $X$ has points over $\QQ_p$ for every $p$. Their proof is based on a version of the Hardy--Littlewood circle method in two variables. Browning and Heath-Brown~\cite{BHB} later extended Birch's method to systems of forms of differing degrees. For a non-singular intersection of a cubic and a quadric, their work gives an asymptotic formula with a power saving when $n\geqslant37$ \cite[Corollary~1.8]{BHB}, and hence the Hasse principle and weak approximation in this range. Over the function field $\mathbb{F}_q(t)$ with $\operatorname{char}(\mathbb{F}_q)>3$, Glas~\cite{Gla} has obtained an asymptotic formula and weak approximation for $n\geqslant26$, by means of a two-dimensional version of the $\delta$-method. Over $\QQ$ a two-dimensional $\delta$-symbol has recently been developed by Li, Rydin Myerson and Vishe~\cite{LRV}, who applied it to pairs of quadratic forms.

A different approach to systems of two equations was introduced by Munshi~\cite{Mun15}, who established an asymptotic formula for the number of integral points of bounded height on non-singular intersections of two quadrics in at least $11$ variables. (For non-singular intersections of two quadrics the Hasse principle had been established by Colliot-Th\'el\`ene, Sansuc and Swinnerton-Dyer~\cite{CTSSD} in at least $9$ variables, by algebraic methods.) A two-dimensional Kloosterman refinement of the circle method for pairs of quadratic forms was developed by Heath-Brown and Pierce~\cite{HBP}. In Munshi's \emph{nested $\delta$-method} the first equation is detected by the $\delta$-symbol of Duke, Friedlander and Iwaniec~\cite{DFI} and of Heath-Brown~\cite{HB96} with a modulus $q_1$; the second equation is then split into a congruence modulo $q_1$ and an equation of smaller size, and the latter is detected by a second $\delta$-symbol with a correspondingly smaller modulus $q_2$. The idea of combining a congruence condition modulo one modulus with a $\delta$-symbol of correspondingly smaller level for the remaining equation appears already in the work of Browning and Munshi~\cite{BM} on singular intersections of two quadrics. In~\cite[\S1, p.~1192]{Mun15} it is remarked that for the intersection of a quadric and a cubic this method should yield an asymptotic formula as soon as $n\geqslant28$. The purpose of this paper is to establish this, by a variant of the nested $\delta$-method.

\begin{theorem}\label{thm:HP}
Let $n\geqslant28$ and let $X\subset\PP^{n-1}$ be a non-singular complete intersection of a cubic hypersurface and a quadric hypersurface, both defined over $\QQ$. Then $X(\QQ)\neq\emptyset$ if and only if $X(\RR)\neq\emptyset$.
\end{theorem}

For $n\geqslant29$ this is contained in~\cite[Theorem~1.3]{BDHB}, so that the new case is $n=28$. The quadric hypersurface containing $X$ is unique, and if $X$ is non-singular then the corresponding quadratic form has rank $n$ or $n-1$, by~\cite[Corollary~3.2]{BDHB}. Both cases are covered by Theorem~\ref{thm:HP}. They require different arguments at one point of the proof, as we explain below. No conditions at the finite primes appear in Theorem~\ref{thm:HP}, because $X(\QQ_p)\neq\emptyset$ for every prime $p$ in this range (see Lemmas~\ref{lem:local} and~\ref{lem:localsing}). For an arbitrary intersection of a cubic and a quadric in $n>13$ variables, Zahid~\cite{Zah} has shown that $X(\QQ_p)\neq\emptyset$ for every prime $p>293$.

Theorem~\ref{thm:HP} is a consequence of an asymptotic formula. By~\cite[Corollary~3.2]{BDHB}, after a linear change of variables over $\QQ$, a variety $X$ as in Theorem~\ref{thm:HP} is given by $C=Q=0$, where
\begin{equation}\label{eq:normal}
\begin{gathered}
C\in\ZZ[x_1,\dots,x_n]\ \text{is a non-singular cubic form},\\
Q(\bx)=\sum_{i=1}^nd_ix_i^2,\qquad d_i\in\ZZ,\quad d_1\cdots d_{n-1}\neq0.
\end{gathered}
\end{equation}
Thus $Q$ has rank $n$ if $d_n\neq0$, and rank $n-1$ if $d_n=0$. For a weight function $w$ on $\RR^n$ and $P\geqslant1$ let
\[
N_w(P)=\sum_{\substack{\bx\in\ZZ^n\\ C(\bx)=Q(\bx)=0}}w(\bx/P).
\]

\begin{theorem}\label{thm:asymp}
Let $n\geqslant28$, let $C$ and $Q$ be as in~\eqref{eq:normal}, and suppose that $X:C=Q=0$ is non-singular and $X(\RR)\neq\emptyset$. Let $w$ be the weight function constructed in \S\ref{ss:weight}. Then for every $\eps>0$
\[
N_w(P)=\fS\,\fJ\,P^{n-5}+O_\eps\bigl(P^{n-5-1/43+\eps}\bigr),
\]
where $\fS$ and $\fJ$ are the singular series and the singular integral defined in \S\ref{sec:major}. Both are positive.
\end{theorem}

The exponent $1/43$ is dictated by the case $n=28$. For larger $n$ it could be improved, but we have not pursued this.

The method also yields weak approximation. Recall that $X$ is said to satisfy weak approximation if the image of $X(\QQ)$ under the diagonal embedding is dense in $X(\RR)\times\prod_pX(\QQ_p)$, where the product is over all primes and carries the product topology.

\begin{theorem}\label{thm:WA}
Let $n\geqslant28$ and let $X$ be as in Theorem~\ref{thm:HP}. Then $X$ satisfies weak approximation.
\end{theorem}

Since $X$ is non-singular, it is absolutely irreducible, and $X(\RR)$ is Zariski dense in $X$ as soon as it is non-empty, by~\cite[Lemme~3.1.2]{CTCS}. Theorem~\ref{thm:WA} therefore implies that $X(\QQ)$ is Zariski dense in $X$ whenever $X(\RR)\neq\emptyset$.

Over $\mathbb{F}_q(t)$ the corresponding statement for $n\geqslant26$ is due to Glas~\cite{Gla}. Over $\QQ$ it is remarked in~\cite{BDHB} that the arguments given there may be developed to establish weak approximation; the details are left to the reader. For $n\geqslant37$ weak approximation follows from~\cite[Corollary~1.8]{BHB}. Theorem~\ref{thm:WA} is deduced from a version of Theorem~\ref{thm:asymp} in which $\bx$ is restricted to a residue class $\bx\equiv\bb\pmod H$ (Theorem~\ref{thm:cong}). We detect the congruence condition by additive characters. This leads to the sums $S(\alpha,\beta)$ with an additional factor $e(\bth\cdot\bx)$, where $\bth\in H^{-1}\ZZ^n$. In the argument outlined below, the only effect of this factor is that the dual variable $\bm$ is replaced by $\bm-q_1q_2\bth$ in the oscillatory integrals. The complete exponential sums are the same as before. The necessary changes are described in \S\ref{sec:WA}.

If one follows the nested $\delta$-method of Munshi, the main difficulty of the problem is to establish square-root cancellation in the complete exponential sums that arise after Poisson summation. The phase of these sums is a linear combination of the cubic form $C$ and the quadratic form $Q$. For a pair of quadratic forms the corresponding sums are quadratic Gauss sums, which can be evaluated. For forms of differing degrees no such evaluation is available, and square-root cancellation is much harder to prove. We obtain it, for moduli without a large cube-full part, from the estimates of~\cite[\S6]{BDHB}, which rest on Deligne's theorem; see the outline below.

\subsection*{Outline of the proof}
We write
\[
S(\alpha,\beta)=\sum_{\bx}w(\bx/P)e(\alpha C(\bx)+\beta Q(\bx)),
\]
so that $N_w(P)$ is the integral of $S(\alpha,\beta)$ over the unit square. The argument of~\cite{BDHB} combines a Weyl bound, which depends only on a rational approximation to $\alpha$, with a bound obtained from Poisson summation to a modulus that is a common denominator for $\alpha$ and $\beta$. Neither bound exploits cancellation in the sums over the numerators. Our approach is based on Heath-Brown's $\delta$-symbol~\cite{HB96}.
Applying it to the equation $C(\bx)=0$ with parameter $P^{3/2}$,
we obtain the identity
\begin{equation}\label{eq:introid}
N_w(P)=\frac{c}{P^3}
\sum_{q_1\ll P^{3/2}}
\sumstar_{a_1\bmod q_1}
\int_{\RR}p_{r_1}(t)\,
\cH\Bigl(\frac{a_1}{q_1}+\frac{t}{P^3}\Bigr)\,dt,
\end{equation}
where
\[
\cH(\alpha)=\int_0^1 S(\alpha,\beta)\,d\beta,
\qquad r_1=q_1P^{-3/2},
\]
and $c=1+O_N(P^{-N})$ for any $N>0$.
The function $p_{r_1}$ is uniformly bounded and, up to a negligible
error, the integral in~\eqref{eq:introid} may be restricted to
$|t|\leqslant P^{3/2+\eps}/q_1$
(see Lemma~\ref{lem:identity}).

Put $\Theta=1+|t|$. Discarding the negligible contribution from
$|t|>P^{3/2+\eps}/q_1$, we partition the remaining pairs $(q_1,t)$
into three regions.

The first consists of those pairs for which both $q_1$ and $\Theta$
are bounded by a small power of $P$. These constitute the major
arcs for the cubic equation and yield the main term by standard
arguments (see \S\ref{sec:major}).

The second region is characterised by the inequality
\[
q_1^{n/8-2}\Theta^{n/8-1}\geqslant P^{2+\eta_0},
\]
where $\eta_0>0$ is a small parameter. In this region we estimate
$\cH(\alpha)$ using the Weyl bound
\[
S(\alpha,\beta)\ll P^{n+\eps}(q_1\Theta)^{-n/8},
\]
uniformly in $\beta$. This bound follows from
\cite[Lemma~4.1]{BDHB}, which is based on Davenport's form of
Weyl differencing. The contribution from this \emph{Weyl region}
is shown in \S\ref{sec:dissection} to be
$O(P^{n-5-\eta_0+\eps})$.

In the remaining region, we detect the equation $Q(\bx)=0$
using a variant of Munshi's nested $\delta$-method. We impose
the congruence $q_1\mid Q(\bx)$ and apply a second $\delta$-symbol
to the equation $Q(\bx)/q_1=0$, at level
\[
R=\frac{P}{(q_1\Theta)^{1/2}}.
\]
The dependence of this level on $t$ is an important feature
of our argument. Indeed, we may insert a factor
$B(\Theta Q(\bx/P))$, where $B$ is a smooth, compactly supported
function satisfying $B(0)=1$, without altering the sum.
The derivatives of this factor occur on the same scale as
those of the oscillatory factor $e(tC(\bx/P))$ already present.
On the support of $B$, we thus have
\[
\frac{Q(\bx)}{q_1}\ll \frac{P^2}{q_1\Theta}=R^2.
\]
The modulus of the second $\delta$-symbol is consequently
restricted to $q_2\ll R$. Applying Poisson summation modulo
$q_1q_2$ then yields an expression of the form
\[
\sumstar_{a_1\bmod q_1}
\cH\Bigl(\frac{a_1}{q_1}+\frac{t}{P^3}\Bigr)
\approx
\frac{P^n}{R^2}
\sum_{q_2\ll R}\frac{1}{(q_1q_2)^n}
\sum_{\bm\in\ZZ^n}
S_{q_1,q_2}(\bm)\,I_{q_1,q_2}(t;\bm),
\]
where $S_{q_1,q_2}(\bm)$ is a complete exponential sum modulo
$q_1q_2$ and $I_{q_1,q_2}(t;\bm)$ is an oscillatory integral;
see Lemma~\ref{lem:nested}.
Outside the Weyl region, the resulting conductor
$P(q_1\Theta)^{1/2}$ is bounded by $P^{5/3+\eta_0}$.

The complete sum $S_{q_1,q_2}(\bm)$ involves sums over the reduced
residue classes $a_1$ modulo $q_1$ and $a_2$ modulo $q_2$,
together with a sum over $\bk$ modulo $q_1q_2$ subject to
$q_1\mid Q(\bk)$. Our treatment of the sum over $\bk$ draws
on the estimates in~\cite[\S6]{BDHB}, which are based on
Deligne's theorem and yield square-root cancellation for
suitable moduli. While we estimate the sum over $a_1$
trivially, it is essential to exploit cancellation in the
sum over $a_2$. For primes dividing $q_2$ but not $q_1$,
and away from the bad primes, the sum over $\bk$ reduces
to a product of quadratic Gauss sums. The remaining sum
over $a_2$ is a Ramanujan sum when $n$ is even, as in the
critical case $n=28$, and a twisted character sum when
$n$ is odd. This structure yields, on average, the saving
of a square root of the corresponding part of $q_2$
(Lemma~\ref{lem:gauss}).
The primes common to $q_1$ and $q_2$ require a separate
treatment, based on stationary phase modulo prime powers
(Lemma~\ref{lem:mixed}).
These estimates culminate in the mean value bound of
Proposition~\ref{prop:mean}, which constitutes the principal
arithmetic ingredient of the argument.
The oscillatory integrals $I_{q_1,q_2}(t;\bm)$ are analysed
in \S\ref{sec:delta}, with the resulting bounds assembled
in Lemmas~\ref{lem:LPa}--\ref{lem:LPe}.

The preceding discussion concerns the case in which $Q$
has full rank. When $d_n=0$, the absence of the variable
$x_n$ from $Q$ prevents us from obtaining the same
pointwise saving in the sum over $a_2$.
This loss is compensated for by a restriction on the
dual frequencies. Indeed, shifting $k_n$ by multiples
of $q_1$ reveals that
\[
S_{q_1,q_2}(\bm)=0
\qquad\text{unless}\qquad q_2\mid m_n
\]
(see Lemma~\ref{lem:supp}).
The resulting sparsity of the dual variables compensates,
on average, for the loss of cancellation in the complete
sums. The appropriate analogue of Proposition~\ref{prop:mean}
is Proposition~\ref{prop:meansing}, whose proof relies on
the estimates of~\cite[\S6]{BDHB}, valid also for quadratic
forms of rank $n-1$. As we show in \S\ref{sec:sing},
the rank-deficient case admits the same power saving
in the error term as the full-rank case.

\subsection*{The savings}
To see where the savings in our argument come from, consider the
pairs $(q_1,t)$ with $q_1\asymp Q_1$ and $\Theta\asymp1$.
Ignoring the integration over $t$, which ranges over a bounded
interval, we see from~\eqref{eq:introid} that their contribution
to $N_w(P)$ is essentially
\[
\frac1{P^3}\sum_{q_1\asymp Q_1}\ \sumstar_{a_1\bmod q_1}
\cH\Bigl(\frac{a_1}{q_1}+\frac t{P^3}\Bigr).
\]
The trivial bound $\cH(\alpha)\ll P^{n-2}$ gives
$P^{n-5}Q_1^2$. Thus we need to save a factor $Q_1^2$,
which is $P^{8/3}$ when $Q_1=P^{4/3}$ and $P^3$ for
the largest moduli.

After applying the second $\delta$-symbol and Poisson summation,
the dual variable $\bm$ ranges over a box of side length
$q_1q_2/P$. Let us consider the range $q_2\asymp R$ and
$q_1q_2\gg P$. The number of dual frequencies is then of
order $(q_1q_2/P)^n$, which cancels the factor
$P^n(q_1q_2)^{-n}$. At a heuristic level, the contribution
is therefore bounded by
\begin{equation}\label{eq:heur}
\frac1{P^3}\cdot Q_1\cdot\frac1{R^2}\cdot R
\cdot\max|S_{q_1,q_2}(\bm)|
=\frac{Q_1}{P^3R}\,\max|S_{q_1,q_2}(\bm)|,
\qquad R=PQ_1^{-1/2},
\end{equation}
where the maximum is taken over $q_1\asymp Q_1$,
$q_2\asymp R$ and the relevant $\bm$.

For the moment, we disregard exceptional moduli and dual
frequencies. Square-root cancellation in the sum over $\bk$
would give
$|S_{q_1,q_2}(\bm)|\ll q_1q_2(q_1q_2)^{n/2}$.
The additional cancellation in the sum over $a_2$ gives,
on average, a bound of the order of
$q_1q_2^{1/2}(q_1q_2)^{n/2}$.
Using this saving in~\eqref{eq:heur}, with
$q_1q_2\asymp PQ_1^{1/2}$, we arrive at
\[
\frac{Q_1^2}{P^3R^{1/2}}\,(PQ_1^{1/2})^{n/2}
=P^{\frac n2-\frac72}\,Q_1^{\frac{n+9}4},
\]
which is the first term in Proposition~\ref{prop:res}.
This expression increases with $Q_1$. Outside the Weyl
region we have
$Q_1\leqslant P^{8(2+\eta_0)/(n-16)}$.
For $n=28$, on letting $\eta_0\to0$, the critical range is
therefore $Q_1=P^{4/3}$, with $R=P^{1/3}$ and
$q_1q_2\asymp P^{5/3}$.
Since the main term is of order $P^{23}$, it is instructive
to compare the contributions arising from the following
three estimates.

\begin{center}
\renewcommand{\arraystretch}{1.25}
\begin{tabular}{p{0.47\textwidth}ll}
\hline
Estimate used for $S_{q_1,q_2}(\bm)$
&Bound for $|S_{q_1,q_2}(\bm)|$&Contribution\\
\hline
Trivial
&$(q_1q_2)^{n+1}$&$P^{139/3}$\\
Square-root cancellation in the sum over $\bk$
&$q_1q_2\,(q_1q_2)^{n/2}$&$P^{23}$\\
Additional cancellation in the sum over $a_2$
&$q_1q_2^{1/2}(q_1q_2)^{n/2}$&$P^{23-1/6}$\\
\hline
\end{tabular}
\end{center}
Thus, in the critical range, the square-root cancellation
provided by the bounds in~\cite{BDHB} brings us precisely
to the order of magnitude of the main term when $n=28$.
It is the additional saving in the sum over $a_2$ that
allows us to handle this case.

When $Q$ has rank $n-1$, the saving in the last line of
the table is obtained in a different way. The corresponding
bound for an individual sum is
$q_1q_2^{3/2}(q_1q_2)^{n/2}$, which is larger than that
in the second line. However, only those $\bm$ for which
$q_2\mid m_n$ contribute. Since $q_1q_2/P>q_2$ in the
critical range, this restriction saves a factor $q_2$
in the number of dual frequencies. The resulting
contribution is again $P^{23-1/6}$.

The saving in the Weyl region is $P^{\eta_0}$, whereas
enlarging the complementary region by increasing the
threshold in the Weyl condition costs a factor
$P^{(37/6)\eta_0}$ in the critical range
(see Lemma~\ref{lem:LPa}). Balancing the two savings,
we obtain
\[
\eta_0+\frac{37}{6}\eta_0=\frac16,
\]
which gives $\eta_0=1/43$.

A second critical range occurs when
$q_1\asymp\Theta\asymp P^{1/2}$ and $q_2\asymp1$.
Here the contribution from moduli $q_1$ with a large
cube-full part is dominant, and again leads to the bound
$P^{23-1/6}$ when $\eta_0\to0$
(see Lemma~\ref{lem:LPe}).
The calculation for the first critical range also shows the limitation of the
present method: when $n=27$, the bound $P^{\frac n2-\frac72}Q_1^{\frac{n+9}4}$ at the edge of the Weyl region
exceeds the main term by a factor of about $P^{12/11}$.

\subsection*{Notation}
Throughout the paper, $n$ denotes the number of variables.
We assume that $n\geqslant28$ in the statements of the main
theorems, in Proposition~\ref{prop:major}, and throughout
\S\S\ref{sec:delta}--\ref{sec:WA}. Some of the intermediate
results are valid for smaller values of $n$.

For $\bx\in\RR^n$ we write $|\bx|=\max_i|x_i|$.
As usual, we put $e(x)=e^{2\pi ix}$ and $e_q(x)=e(x/q)$.
We denote Lebesgue measure on $\RR^n$ by $\meas$ and write
$\one[\mathcal P]$ for the indicator function of a condition
$\mathcal P$. The notation $\sumstar_{a\bmod q}$ indicates
that the summation is over reduced residue classes modulo $q$.
Throughout, $\eps$ denotes an arbitrarily small positive
number, whose value may vary from one occurrence to the next,
and $N$ denotes an arbitrarily large positive number.
Unless otherwise stated, the implied constants may depend
on $n$, $C$, $Q$, $w$, $\eps$ and $N$.

For a positive integer $q$, we write $\omega(q)$ for the
number of distinct prime divisors of $q$, $\tau(q)$ for
the number of positive divisors of $q$, and $v_p(q)$ for
the $p$-adic valuation of $q$. We put
\[
D=d_1\cdots d_n,\qquad
\Delta=2D,\qquad
\Qt(\bm)=\sum_{i=1}^nm_i^2\prod_{j\neq i}d_j,
\]
and, for any positive integer $q$, define
\[
q^\flat=\prod_{p\mid\Delta}p^{v_p(q)},\qquad
q^\sharp=q/q^\flat,\qquad
\cf(q)=\prod_{p^e\|q,\ e\geqslant3}p^e,\qquad
\kappa(q)=q^\flat\,\cf(q^\sharp).
\]
In \S\ref{sec:sing}, where $d_n=0$, we instead take
$D=d_1\cdots d_{n-1}$. We write $b\mid\Delta^\infty$
to mean that every prime divisor of $b$ divides $\Delta$.
We shall frequently use the elementary facts that the
number of positive integers $b\leqslant x$ satisfying
$b\mid\Delta^\infty$ is $O((\log 3x)^{\omega(\Delta)})$,
and that the number of cube-full integers up to $x$
is $O(x^{1/3})$.

\section{Preliminaries}\label{sec:prelim}
In this section we normalise the forms $C$ and $Q$, fix the
weight function, and collect some results concerning the
$\delta$-symbol and oscillatory integrals.

\subsection{Normalisation}
Let $X$ be as in Theorem~\ref{thm:HP}. By~\cite[Corollary~3.2]{BDHB},
which relies on a result of Aznar~\cite[\S2]{Azn}, there exist
a non-singular cubic form $C\in\ZZ[\bx]$ and a diagonal
quadratic form $Q\in\ZZ[\bx]$ of rank at least $n-1$ such
that, after a linear change of variables over $\QQ$, the
variety $X$ is given by $C=Q=0$. Permuting the variables if
necessary, we may assume that~\eqref{eq:normal} holds.
Since Theorem~\ref{thm:HP} is invariant under linear changes
of variables over $\QQ$, it suffices to establish
Theorem~\ref{thm:asymp}. Henceforth we assume that $C$ and $Q$
are as in~\eqref{eq:normal}, that $X$ is non-singular and
that $X(\RR)\neq\emptyset$.

\emph{Throughout \S\S\ref{sec:prelim}--\ref{sec:proofs}
we make the further assumption that $d_n\neq0$.}
The case $d_n=0$ will be treated in \S\ref{sec:sing},
where we shall indicate which of the preceding results
remain valid and establish suitable analogues of the others.

\begin{remark}\label{rem:diagonal}
The assumption that $Q$ is diagonal in~\eqref{eq:normal}
entails no loss of generality in Theorem~\ref{thm:HP}.
Indeed, any quadratic form over $\QQ$ can be diagonalised
by a linear change of variables over $\QQ$. Such a
transformation preserves the rational and real points up
to isomorphism, as well as the non-singularity of $X$
and the rank of $Q$. The resulting cubic form can be
taken to have integer coefficients upon clearing
denominators.

There are three reasons for working with a diagonal
quadratic form. First, the estimates for complete exponential
sums in~\cite[\S6]{BDHB}, which we recall
in~\eqref{eq:BDHBmult} and
Lemmas~\ref{lem:BDHBii}--\ref{lem:BDHBiv}, are stated in
this setting. Secondly, the Gauss sums in Lemma~\ref{lem:gauss}
factorise over the coordinates. Finally, we have
$\nabla Q(\bz)=(2d_iz_i)_i$ with $|d_i|\geqslant1$, a fact
used in Lemma~\ref{lem:Jv}. The new estimates established in
\S\ref{sec:sums}, namely Lemmas~\ref{lem:gauss},
\ref{lem:statphase} and~\ref{lem:mixed}, extend to quadratic
forms $Q(\bx)=\bx^T\mathbf A\bx$, with $\mathbf A$ a symmetric
integer matrix, at primes $p\nmid2\det\mathbf A$. In this
setting one replaces $\Qt$ by the adjoint form associated
with $\mathbf A$.

Theorem~\ref{thm:asymp}, however, is stated for the normalised
forms. Under the above change of variables, the integral
points in the original coordinates correspond to points
of a lattice in the new coordinates, rather than to all
of $\ZZ^n$. To obtain an asymptotic formula in the original
coordinates one would therefore need to impose a lattice
condition on $\bx$. This can be accommodated, after clearing
denominators, by considering a union of residue classes of
the type treated in \S\ref{sec:WA}. We shall not pursue
this here.
\end{remark}

\subsection{The weight function}\label{ss:weight}
Since $X(\RR)\neq\emptyset$ and $X$ is non-singular, we may,
by homogeneity, choose a point $\bz_0\in\RR^n$ with
$0<|\bz_0|\leqslant1/4$ such that $C(\bz_0)=Q(\bz_0)=0$
and the gradients $\nabla C(\bz_0)$ and $\nabla Q(\bz_0)$
are linearly independent. We fix indices $i_1\neq i_2$
for which the corresponding $2\times2$ minor of the
matrix with rows $\nabla C(\bz_0)$ and $\nabla Q(\bz_0)$
is non-zero. By continuity, compactness and the inverse
function theorem, we may choose $\rho_0>0$ and $c_0>0$
such that the closed ball
$\cU=\{\bz:|\bz-\bz_0|\leqslant2\rho_0\}$
has the following properties:
\begin{enumerate}[label=\textup{(U\arabic*)}]
\item $\cU\subset(-1/2,1/2)^n$ and $|\bz|\geqslant|\bz_0|/2$
for $\bz\in\cU$;
\item $|s_3\nabla C(\bz)+s_2\nabla Q(\bz)|
\geqslant c_0(|s_3|+|s_2|)$ for all $\bz\in\cU$
and $(s_3,s_2)\in\RR^2$;
\item the minor above does not vanish on $\cU$, and the map
$\bz\mapsto(C(\bz),Q(\bz),(z_i)_{i\neq i_1,i_2})$
is a diffeomorphism from a neighbourhood of $\cU$
onto its image.
\end{enumerate}

To justify (U3), consider the map
\[
\Psi(\bz)=(C(\bz),Q(\bz),(z_i)_{i\neq i_1,i_2}).
\]
Its Jacobian matrix consists of the rows $\nabla C(\bz)$
and $\nabla Q(\bz)$, together with the unit vectors
$\mathbf e_i$ for $i\neq i_1,i_2$. Expanding the Jacobian
determinant along the latter $n-2$ rows, we recover,
up to sign, the chosen $2\times2$ minor.
Since this minor is non-zero at $\bz_0$, the inverse
function theorem shows that $\Psi$ is a diffeomorphism
from an open neighbourhood $W$ of $\bz_0$ onto its image.
In particular, $C(\bz)$, $Q(\bz)$ and the coordinates
$z_i$ with $i\neq i_1,i_2$ provide a system of local
coordinates on $W$. Taking $\rho_0$ sufficiently small
that $\{\bz:|\bz-\bz_0|<3\rho_0\}\subset W$, we obtain (U3).
The same argument is used in~\cite[\S8]{BDHB} to establish
the positivity of the singular integral.

Let $w_0\in C^\infty(\RR^n)$ be a non-negative function
supported in $\{|\by|\leqslant1\}$, with $w_0(\bzero)>0$,
and define
\[
w(\bz)=w_0\bigl((\bz-\bz_0)/\rho_0\bigr).
\]
Then $w$ is smooth and non-negative, with
\[
\operatorname{supp}w\subset
\{|\bz-\bz_0|\leqslant\rho_0\}\subset\cU,
\qquad w(\bz_0)>0.
\]
For instance, we may take
$w_0(\by)=\exp\bigl(-1/(1-y_1^2-\dots-y_n^2)\bigr)$
if $y_1^2+\dots+y_n^2<1$, and $w_0(\by)=0$ otherwise.
This choice gives the weight function used
in~\cite[\S8]{BDHB}, with $\bz_0$ and $\rho_0$ in place
of $\mathbf x_0$ and $\xi$, respectively. We write
\begin{align}
S(\alpha,\beta)&=\sum_{\bx\in\ZZ^n}w(\bx/P)\,
e\bigl(\alpha C(\bx)+\beta Q(\bx)\bigr),\label{eq:Sdef}\\
\cH(\alpha)&=\sum_{\substack{\bx\in\ZZ^n\\ Q(\bx)=0}}
w(\bx/P)\,e\bigl(\alpha C(\bx)\bigr)
=\int_0^1S(\alpha,\beta)\,d\beta.\label{eq:Hdef}
\end{align}

\subsection{The \texorpdfstring{$\delta$}{delta}-symbol}
Let $\varpi\in C^\infty(\RR)$ be the non-negative function
introduced in~\cite[\S3]{HB96}, supported in $[1/2,1]$ and
normalised so that $\int\varpi=1$. For $x>0$ and $y\in\RR$
we define
\[
h(x,y)=\sum_{j=1}^\infty\frac1{xj}
\Bigl\{\varpi(xj)-\varpi\Bigl(\frac{|y|}{xj}\Bigr)\Bigr\}.
\]

\begin{lemma}\label{lem:delta}
For every $R>1$ there is a constant $c_R$, satisfying
$c_R=1+O_N(R^{-N})$ for any $N>0$, such that
\[
\delta(k)=\frac{c_R}{R^2}\sum_{q=1}^\infty\
\sumstar_{a\bmod q}e_q(ak)\,
h\Bigl(\frac qR,\frac k{R^2}\Bigr)
\]
for every $k\in\ZZ$, where $\delta(0)=1$ and $\delta(k)=0$
for $k\neq0$. The function $h$ is smooth on
$(0,\infty)\times\RR$ and vanishes unless
$x\leqslant\max\{1,2|y|\}$. Moreover, for all integers
$j,N\geqslant0$, we have
\begin{equation}\label{eq:hbound}
\frac{\partial^jh}{\partial y^j}(x,y)
\ll_{j,N}x^{-1-j}
\Bigl(x^N+\min\Bigl\{1,\Bigl(\frac{x}{|y|}\Bigr)^N\Bigr\}\Bigr),
\end{equation}
where the term $x^N$ may be omitted if $j\geqslant1$.
\end{lemma}

\begin{proof}
See~\cite[Theorem~1 and Lemma~5]{HB96}.
\end{proof}

We shall need three consequences of Lemma~\ref{lem:delta}.
Lemma~\ref{lem:pri} is a variant of~\cite[Lemma~9]{HB96},
while Lemmas~\ref{lem:prii} and~\ref{lem:priii} are related
to the treatment of the integrals $I_q(\mathbf{c})$
in~\cite{HB96}. We give the proofs for completeness.

Put $c_C=\sup_{\bz\in\cU}|C(\bz)|$ and
$r_0=\max\{4,2c_C\}$. Fix $\psi\in C_c^\infty(\RR)$
with $\psi=1$ on $[-c_C,c_C]$, and a smooth even
function $B$ with $B=1$ on $[-1,1]$ and
$\supp B\subset[-2,2]$. For $0<r\leqslant r_0$ we define
\begin{gather}
p_r(t)=\int_{\RR}h(r,y)\psi(y)e(-ty)\,dy,\label{eq:prdef}\\
g_r(y)=h(r,y)B(y).\label{eq:grdef}
\end{gather}

\begin{lemma}\label{lem:pri}
Let $f\in C_c^\infty(\RR)$ and $x>0$. Then, for every
integer $N\geqslant2$, we have
\[
\int_{\RR}f(y)h(x,y)\,dy
=f(0)+O_N\Bigl(x^{N-1}
\bigl(\|f\|_{L^1}+\|f^{(N)}\|_{L^1}\bigr)\Bigr).
\]
\end{lemma}

\begin{proof}
Put
\[
\Omega(s)=\frac{\varpi(s)}s,\qquad
G(s)=\int_0^\infty\{f(sv)+f(-sv)\}\varpi(v)\,dv,
\]
where $\Omega$ is extended by zero at the origin.
Both functions are smooth and compactly supported,
and $G$ is even with $G(0)=2f(0)$.
By the definition of $h$ and a change of variables,
\[
\int_{\RR}f(y)h(x,y)\,dy
=\Bigl(\int f\Bigr)\sum_{j\in\ZZ}\Omega(xj)
-\frac12\sum_{j\in\ZZ}G(xj)+f(0).
\]
Applying Poisson summation, we obtain
\[
\int_{\RR}f(y)h(x,y)\,dy-f(0)
=\frac1x\sum_{k\in\ZZ}
\left\{\Bigl(\int f\Bigr)\widehat\Omega(k/x)
-\frac12\widehat G(k/x)\right\}.
\]
The term $k=0$ vanishes, since
\[
\widehat G(0)=2\Bigl(\int f\Bigr)
\int_0^\infty\frac{\varpi(v)}v\,dv
=2\Bigl(\int f\Bigr)\widehat\Omega(0).
\]
For $k\neq0$, repeated integration by parts gives
\[
\widehat\Omega(k/x)\ll_N(x/|k|)^N,\qquad
\widehat G(k/x)\ll_N(x/|k|)^N\|G^{(N)}\|_{L^1}.
\]
Moreover,
\[
\|G^{(N)}\|_{L^1}
\leqslant2\|f^{(N)}\|_{L^1}
\int_0^\infty\varpi(v)v^{N-1}\,dv
\leqslant2\|f^{(N)}\|_{L^1}.
\]
Summing over $k\neq0$ completes the proof.
\end{proof}

\begin{lemma}\label{lem:prii}
For $0<r\leqslant r_0$ and $|y|\leqslant c_C$ we have
\[
h(r,y)=\int_{\RR}p_r(t)e(ty)\,dt.
\]
Moreover,
\[
p_r(t)\ll_N\min\{1,(r|t|)^{-N}\},\qquad
p_r(t)=1+O_N\bigl(r^{N-1}(1+|t|)^N\bigr).
\]
\end{lemma}

\begin{proof}
The first assertion follows from~\eqref{eq:prdef} by Fourier inversion, since $\psi(y)=1$ for $|y|\leqslant c_C$.
By~\eqref{eq:hbound}, we have
\[
\int_{\RR}|h(r,y)\psi(y)|\,dy\ll1,\qquad
\int_{\RR}|\partial_y^j(h(r,y)\psi(y))|\,dy
\ll_jr^{-j}\quad(j\geqslant1),
\]
uniformly for $0<r\leqslant r_0$.
The first bound for $p_r(t)$ thus follows by repeated
integration by parts. For the second, we apply
Lemma~\ref{lem:pri} with $f(y)=\psi(y)e(-ty)$, noting that
\[
\|f\|_{L^1}+\|f^{(N)}\|_{L^1}\ll_N(1+|t|)^N.
\]
This establishes the assertion for $N\geqslant2$,
and the case $N=1$ follows from the first bound.
\end{proof}

\begin{lemma}\label{lem:priii}
For $0<r\leqslant r_0$ the Fourier transform of $g_r$
satisfies
\[
\widehat g_r(\tau)\ll_N\min\{1,(r|\tau|)^{-N}\}.
\]
\end{lemma}

\begin{proof}
The proof is identical to that of the first bound in
Lemma~\ref{lem:prii}, with $B$ in place of $\psi$.
\end{proof}

\subsection{Oscillatory integrals}\label{ss:osc}
For $\bgam=(\gamma_3,\gamma_2)\in\RR^2$ and $\bu\in\RR^n$,
we put
\begin{gather*}
f_{\bgam}(\bz)=\gamma_3C(\bz)+\gamma_2Q(\bz),
\qquad \|\bgam\|=1+|\gamma_3|+|\gamma_2|,\\
J(\bgam;\bu)=\int_{\RR^n}w(\bz)\,
e\bigl(f_{\bgam}(\bz)-\bu\cdot\bz\bigr)\,d\bz.
\end{gather*}
The latter is the integral $I(\bgam;\bu)$ of~\cite[\S6]{BDHB}.
For a multi-index $\mathbf a=(a_1,\dots,a_n)\in\ZZ_{\geqslant0}^n$
we write
\[
\partial^{\mathbf a}
=\frac{\partial^{a_1+\dots+a_n}}
{\partial z_1^{a_1}\cdots\partial z_n^{a_n}},
\]
and refer to $a_1+\dots+a_n$ as the order of $\mathbf a$.
We begin with a standard non-stationary phase estimate.

\begin{lemma}\label{lem:ibp}
Let $N\geqslant1$ be an integer and $A\geqslant1$.
Suppose that $v\in C_c^\infty(\RR^n)$ is supported in
$\{|\by|\leqslant2\}$ and that
$|\partial^{\mathbf a}v|\leqslant A$ for all multi-indices
$\mathbf a$ of order at most $N$.
Let $F$ be a smooth real-valued function on a neighbourhood
of $\supp v$. Suppose that, on $\supp v$,
$|\nabla F|\geqslant\lambda$ and
$|\partial^{\mathbf a}F|\leqslant A\lambda$ for all
$\mathbf a$ of order between $2$ and $N+1$, where
$\lambda\geqslant1$. Then
\[
\int_{\RR^n}v(\by)e(F(\by))\,d\by
\ll_{n,N,A}\lambda^{-N}.
\]
\end{lemma}

\begin{proof}
Let $|\cdot|_2$ denote the Euclidean norm and put
$G=|\nabla F|_2^2$ and $\mathbf b=\nabla F/G$.
Since $\mathbf b\cdot\nabla e(F)=2\pi i\,e(F)$,
repeated integration by parts gives
\[
\int_{\RR^n}v\,e(F)
=\int_{\RR^n}((L^*)^Nv)\,e(F),
\qquad
L^*v=-\frac1{2\pi i}\sum_{i=1}^n
\frac{\partial}{\partial y_i}(b_iv).
\]
We claim that
\begin{equation}\label{eq:bbound}
\partial^{\mathbf c}b_i\ll_{n,N,A}\lambda^{-1}
\end{equation}
on $\supp v$ for every multi-index $\mathbf c$ of order
at most $N$.

By Leibniz's rule and the hypotheses on $F$, we have
$\partial^{\mathbf c}G\ll_{n,N,A}\lambda|\nabla F|_2$
whenever $\mathbf c$ has positive order at most $N$.
Repeated differentiation of $b_i=\partial_iF/G$ thus
gives a linear combination of terms of the form
\[
\frac{\partial^{\mathbf c_0}(\partial_iF)
\prod_{j=1}^k\partial^{\mathbf c_j}G}{G^{1+k}},
\qquad
\mathbf c_0+\dots+\mathbf c_k=\mathbf c,
\quad \mathbf c_j\neq\bzero\ (j\geqslant1).
\]
Each such term is
\[
\ll_{n,N,A}
\frac{|\nabla F|_2(\lambda|\nabla F|_2)^k}
{|\nabla F|_2^{2+2k}}
=\frac{\lambda^k}{|\nabla F|_2^{1+k}}
\leqslant\lambda^{-1},
\]
which proves~\eqref{eq:bbound}.
Expanding $(L^*)^Nv$ by Leibniz's rule, we see that each
term contains a derivative of $v$ and $N$ factors of the
form $\partial^{\mathbf c}b_i$, all of order at most $N$.
It follows from~\eqref{eq:bbound} that
$(L^*)^Nv\ll_{n,N,A}\lambda^{-N}$, and the lemma follows.
\end{proof}

Put
\begin{equation}\label{eq:c4}
c_4=2\sup_{\bz\in\cU}
\bigl(|\nabla C(\bz)|+|\nabla Q(\bz)|\bigr),
\end{equation}
and let $\kappa_1=|\bz_0|/2$ and
$\kappa_2=\max_i|d_i|/2$.
Since $|d_i|\geqslant1$ for every $i$, it follows
from (U1) that
\[
\kappa_1\leqslant|(d_iz_i)_i|\leqslant\kappa_2
\qquad(\bz\in\cU).
\]

Throughout the next four lemmas we write
$F(\bz)=f_{\bgam}(\bz)-\bu\cdot\bz$.
All derivatives of $F$ of order at least two are
$O(\|\bgam\|)$ on $\cU$, while those of order at
least four vanish. We shall also use the trivial bound
\begin{equation}\label{eq:Jtriv}
|J(\bgam;\bu)|\leqslant\int_{\RR^n}w(\bz)\,d\bz.
\end{equation}
Since $w$ is a fixed smooth function supported in
$\cU\subset(-1/2,1/2)^n$, Lemma~\ref{lem:ibp} gives
\begin{equation}\label{eq:Jibp}
J(\bgam;\bu)\ll_N\lambda^{-N},
\end{equation}
provided that $\lambda\geqslant1$, $|\nabla F|\geqslant\lambda$
on $\cU$, and all derivatives of $F$ of order between
$2$ and $N+1$ are $O(\lambda)$ on $\cU$.

\begin{lemma}\label{lem:Jii}
If $|\bu|\geqslant c_4\|\bgam\|$, then
$J(\bgam;\bu)\ll_N|\bu|^{-N}$.
\end{lemma}

\begin{proof}
By~\eqref{eq:c4}, we have
\[
|\nabla f_{\bgam}(\bz)|
\leqslant\frac12c_4\|\bgam\|
\leqslant\frac12|\bu|
\qquad(\bz\in\cU).
\]
Thus $|\nabla F|\geqslant|\bu|/2$ on $\cU$.
Moreover, all derivatives of $F$ of order at least two
are $O(\|\bgam\|)=O(|\bu|)$.
The result follows from~\eqref{eq:Jibp} with
$\lambda=|\bu|/2$ when $|\bu|\geqslant2$,
and from~\eqref{eq:Jtriv} otherwise.
\end{proof}

\begin{lemma}\label{lem:Jiii}
We have $J(\bgam;\bzero)\ll_N\|\bgam\|^{-N}$.
\end{lemma}

\begin{proof}
By (U2), we have
\[
|\nabla f_{\bgam}(\bz)|
\geqslant c_0(|\gamma_3|+|\gamma_2|)
=c_0(\|\bgam\|-1)
\qquad(\bz\in\cU).
\]
The result follows from~\eqref{eq:Jibp} for
$\|\bgam\|$ sufficiently large, and
from~\eqref{eq:Jtriv} otherwise.
\end{proof}

\begin{lemma}\label{lem:Jiv}
For every $P\geqslant1$, we have
\[
J(\bgam;\bu)\ll_{N,\eps}P^{-N}
+\meas\bigl\{\bz\in\cU:
|\nabla f_{\bgam}(\bz)-\bu|
\leqslant P^\eps\|\bgam\|^{1/2}\bigr\}.
\]
\end{lemma}

\begin{proof}
We may assume that $P$ is sufficiently large in terms
of $\eps$, the remaining case being covered
by~\eqref{eq:Jtriv}. Put $\theta=\|\bgam\|$ and
$\sigma=\theta^{-1/2}$. Choose
$\chi\in C_c^\infty(\RR^n)$ supported in $[-1,1]^n$
such that
\[
\sum_{\mathbf j\in\ZZ^n}\chi(\by-\mathbf j)=1,
\]
and write $w=\sum_{\mathbf j}w_{\mathbf j}$, where
\[
w_{\mathbf j}(\bz)
=w(\bz)\chi(\bz/\sigma-\mathbf j).
\]
There are $O(\sigma^{-n})$ non-zero terms, whose supports
have diameter $O(\sigma)$ and bounded overlap.
Since the second derivatives of $F$ are $O(\theta)$
on $\cU$, the variation of $\nabla F$ on each such
support is $O(\theta\sigma)=O(\theta^{1/2})$.

Suppose first that
\[
|\nabla F(\bz)|\geqslant P^{\eps/2}\theta^{1/2}
\qquad(\bz\in\supp w_{\mathbf j}).
\]
Making the substitution $\bz=\sigma(\mathbf j+\by)$,
we obtain
\[
\int w_{\mathbf j}e(F)
=\sigma^n\int v(\by)e(\widetilde F(\by))\,d\by,
\]
where $v(\by)=w(\sigma(\mathbf j+\by))\chi(\by)$
and $\widetilde F(\by)=F(\sigma(\mathbf j+\by))$.
The derivatives of $v$ are uniformly bounded, while
$|\nabla\widetilde F|\geqslant P^{\eps/2}$ and
the derivatives of $\widetilde F$ of order $k\geqslant2$
are $O(\sigma^k\theta)=O(1)$.
Applying Lemma~\ref{lem:ibp} with sufficiently many
integrations by parts, we obtain
\[
\int w_{\mathbf j}e(F)\ll_{N,\eps}\sigma^nP^{-N}.
\]
Summing over these $\mathbf j$ gives a contribution
$O_{N,\eps}(P^{-N})$.

For the remaining $\mathbf j$, there exists a point
$\bz^*\in\supp w_{\mathbf j}$ such that
$|\nabla F(\bz^*)|<P^{\eps/2}\theta^{1/2}$.
By the bound for the variation of $\nabla F$, we have
\[
|\nabla F(\bz)|
\leqslant P^{\eps/2}\theta^{1/2}+O(\theta^{1/2})
\leqslant P^\eps\theta^{1/2}
\qquad(\bz\in\supp w_{\mathbf j}).
\]
Estimating the corresponding integrals trivially
and using the bounded overlap of the supports, we
obtain a total contribution
\[
\ll\meas\bigl\{\bz\in\cU:
|\nabla F(\bz)|\leqslant P^\eps\theta^{1/2}\bigr\}.
\]
This completes the proof.
\end{proof}

\begin{lemma}\label{lem:Jv}
There are constants $K_0\geqslant1$ and $0<c_1<c_2$,
depending only on $C$, $Q$ and $\cU$, with the following
property. Suppose that $|\gamma_2|\geqslant K_0(1+|\gamma_3|)$.
If $|\bu|<c_1|\gamma_2|$ or $|\bu|>c_2|\gamma_2|$, then
\[
J(\bgam;\bu)\ll_N(|\gamma_2|+|\bu|)^{-N}.
\]
Moreover, for all $\bu$ and every $P\geqslant1$,
\[
J(\bgam;\bu)\ll_{N,\eps}P^{-N}
+P^\eps|\gamma_2|^{-n/2}.
\]
\end{lemma}

\begin{proof}
Writing $\mathbf A=\mathrm{diag}(d_1,\dots,d_n)$,
we have
\[
\nabla f_{\bgam}(\bz)
=2\gamma_2\mathbf A\bz+\gamma_3\nabla C(\bz).
\]
Put $M=\sup_{\bz\in\cU}|\nabla C(\bz)|$ and choose
$L\geqslant1$ such that
\[
|\nabla C(\bz)-\nabla C(\bz')|
\leqslant L|\bz-\bz'|
\qquad(\bz,\bz'\in\cU).
\]
We take
\[
K_0=\max\{1,M/\kappa_1,L\},\qquad
c_1=\kappa_1/2,\qquad c_2=6\kappa_2.
\]
Under the hypothesis
$|\gamma_2|\geqslant K_0(1+|\gamma_3|)$,
the quadratic part dominates the cubic part.
More precisely, for $\bz,\bz'\in\cU$ we have
\begin{equation}\label{eq:inj}
\begin{gathered}
\kappa_1|\gamma_2|
\leqslant|\nabla f_{\bgam}(\bz)|
\leqslant3\kappa_2|\gamma_2|,\\
|\nabla f_{\bgam}(\bz)-\nabla f_{\bgam}(\bz')|
\geqslant|\gamma_2|\,|\bz-\bz'|.
\end{gathered}
\end{equation}
Indeed, the first bound follows from
$\kappa_1\leqslant|\mathbf A\bz|\leqslant\kappa_2$
and
\[
|\gamma_3\nabla C(\bz)|
\leqslant M|\gamma_2|/K_0
\leqslant\kappa_1|\gamma_2|.
\]
For the second, using $|d_i|\geqslant1$, we obtain
\[
\begin{aligned}
|\nabla f_{\bgam}(\bz)-\nabla f_{\bgam}(\bz')|
&\geqslant
2|\gamma_2|\,|\mathbf A(\bz-\bz')|
-|\gamma_3|L|\bz-\bz'|\\
&\geqslant|\gamma_2|\,|\bz-\bz'|.
\end{aligned}
\]

If $|\bu|<c_1|\gamma_2|$ or $|\bu|>c_2|\gamma_2|$,
the first bound in~\eqref{eq:inj} gives
\[
|\nabla F(\bz)|\gg|\gamma_2|+|\bu|
\qquad(\bz\in\cU).
\]
Since $\|\bgam\|\ll|\gamma_2|$, all derivatives of $F$
of order at least two are $O(|\gamma_2|)$.
The first assertion therefore follows
from~\eqref{eq:Jibp} and~\eqref{eq:Jtriv}.

For the second assertion, consider the set
\[
\mathcal S=\bigl\{\bz\in\cU:
|\nabla f_{\bgam}(\bz)-\bu|
\leqslant P^\eps\|\bgam\|^{1/2}\bigr\}.
\]
By the second bound in~\eqref{eq:inj}, any two points
$\bz,\bz'\in\mathcal S$ satisfy
\[
|\bz-\bz'|
\leqslant\frac{2P^\eps\|\bgam\|^{1/2}}{|\gamma_2|}
\ll P^\eps|\gamma_2|^{-1/2}.
\]
Consequently,
\[
\meas\mathcal S\ll P^{n\eps}|\gamma_2|^{-n/2}.
\]
The desired bound follows from Lemma~\ref{lem:Jiv}
upon replacing $\eps$ by $\eps/n$.
\end{proof}

\section{Exponential sums}\label{sec:sums}

In this section we study the complete exponential sums that
arise in our method. We first recall some estimates of Browning,
Dietmann and Heath-Brown for sums involving a single modulus.
We then introduce the sums $S_{q_1,q_2}(\bm)$ arising from the
nested $\delta$-symbol and estimate them according to the
distribution of prime factors between the two moduli.

\subsection{The complete sums of Browning, Dietmann and Heath-Brown}
For $q\in\NN$, $\ba=(a_3,a_2)\in\ZZ^2$ and $\bm\in\ZZ^n$,
we define
\[
S(\ba,q;\bm)=\sum_{\by\bmod q}
e_q\bigl(a_3C(\by)+a_2Q(\by)+\bm\cdot\by\bigr).
\]
For a prime $p$, let $\nu_p$ be the largest integer $\nu$
such that $p^\nu$ divides one of $2d_1,\dots,2d_{n-1}$,
as in~\cite[\S6]{BDHB}. Thus $\nu_p=0$ for $p\nmid\Delta$.
Put $C_\Delta=\prod_{p\mid\Delta}p^{\nu_p}$.
If $\gcd(q,a_3,a_2)=1$, we factorise
$q=q^{(0)}q^{(1)}q^{(2)}$, where
\begin{equation}\label{eq:qfact}
q^{(0)}=\prod_{\substack{p^e\|q\\
p^{1+\nu_p}\mid a_3}}p^e,\qquad
q^{(2)}=\prod_{\substack{p^e\|q,\ e\geqslant3\\
p^{1+\nu_p}\nmid a_3}}p^e,
\end{equation}
so that $q^{(1)}$ is cube-free and $q^{(2)}$ is cube-full.

We shall use four results from~\cite[\S6]{BDHB}.
The first is the multiplicativity relation
\cite[(6.6)]{BDHB}: if $q=q'q''$ with $(q',q'')=1$,
then
\begin{equation}\label{eq:BDHBmult}
S(\ba,q;\bm)=S(\ba',q';\bm)\,S(\ba'',q'';\bm),
\qquad
\ba'=(q''^2a_3,q''a_2),\quad
\ba''=(q'^2a_3,q'a_2).
\end{equation}

The remaining three results are stated below.
In~\cite[\S6]{BDHB}, the form $C$ is non-singular and
$Q=\sum_id_ix_i^2$ with $d_1\cdots d_{n-1}\neq0$.
In particular, the coefficient $d_n$ is allowed to vanish,
so these results also apply in the rank-deficient case
treated in \S\ref{sec:sing}. Throughout we assume that
$q\in\NN$ and $\ba\in\ZZ^2$ with $\gcd(q,a_3,a_2)=1$.
The restriction $1\leqslant a_3,a_2\leqslant q$
in~\cite[(6.2)]{BDHB} is immaterial, since
$S(\ba,q;\bm)$ depends only on $\ba$ modulo $q$.
The implied constants in the following lemmas depend
only on $n$, $C$, $Q$ and $\eps$, and are uniform in
$\ba$ and $\bm$, as is clear from the proofs
in~\cite{BDHB}. In Lemma~\ref{lem:BDHBiv}, we take
the bound for $\gcd(q,a_3)$ to be $C_\Delta$.

\begin{lemma}[{\cite[Lemma~6.2]{BDHB}}]\label{lem:BDHBii}
If $q=p^e$ and $p^{1+\nu_p}\mid a_3$, then
\[
S(\ba,q;\bm)\ll q^{(n+1)/2}
\]
for every $\bm\in\ZZ^n$.
\end{lemma}

\begin{lemma}[{\cite[Lemma~6.3]{BDHB}}]\label{lem:BDHBiii}
If $q$ is cube-free and $p^{1+\nu_p}\nmid a_3$
for every prime $p\mid q$, then
\[
S(\ba,q;\bm)\ll q^{n/2+\eps}
\]
for every $\bm\in\ZZ^n$.
\end{lemma}

\begin{lemma}[{\cite[Lemma~6.4]{BDHB}}]\label{lem:BDHBiv}
If $q$ is cube-full and $\gcd(q,a_3)\leqslant C_\Delta$,
then for every $\bm_0\in\RR^n$ and $V\geqslant1$,
\[
\sum_{\substack{\bm\in\ZZ^n\\|\bm-\bm_0|\leqslant V}}
|S(\ba,q;\bm)|
\ll q^{n/2+\eps}\bigl(V^n+q^{n/3}\bigr).
\]
\end{lemma}

Combining these three lemmas with~\eqref{eq:BDHBmult},
we obtain the following result.

\begin{corollary}\label{cor:BDHB}
Let $q\in\NN$ and $\ba\in\ZZ^2$ with
$\gcd(q,a_3,a_2)=1$. Then for every $\bm_0\in\RR^n$
and $V\geqslant1$, we have
\[
\sum_{|\bm-\bm_0|\leqslant V}|S(\ba,q;\bm)|
\ll q^{n/2+\eps}\bigl(q^{(0)}\bigr)^{1/2}
\Bigl(V^n+\bigl(q^{(2)}\bigr)^{n/3}\Bigr).
\]
\end{corollary}

\begin{proof}
Put $u_i=q/q^{(i)}$ for $i=0,1,2$.
Since the moduli $q^{(0)}$, $q^{(1)}$ and $q^{(2)}$
are pairwise coprime, it follows from~\eqref{eq:BDHBmult}
that
\[
S(\ba,q;\bm)
=\prod_{i=0}^2S\bigl(\ba^{(i)},q^{(i)};\bm\bigr),
\qquad
\ba^{(i)}=\bigl(u_i^2a_3,u_ia_2\bigr).
\]
As $(u_i,q^{(i)})=1$, the coprimality condition and
the divisibility conditions on $a_3$ at primes dividing
$q^{(i)}$ are unchanged on passing from $\ba$ to $\ba^{(i)}$.

By multiplicativity and Lemma~\ref{lem:BDHBii}, we have
\[
S\bigl(\ba^{(0)},q^{(0)};\bm\bigr)
\ll q^\eps\bigl(q^{(0)}\bigr)^{(n+1)/2},
\]
where the factor $q^\eps$ absorbs the implied constants
arising from the prime-power moduli.
Similarly, Lemma~\ref{lem:BDHBiii} gives
\[
S\bigl(\ba^{(1)},q^{(1)};\bm\bigr)
\ll\bigl(q^{(1)}\bigr)^{n/2+\eps}.
\]

It remains to estimate the factor corresponding to $q^{(2)}$.
By~\eqref{eq:qfact}, we have $v_p(a_3)\leqslant\nu_p$
for every $p\mid q^{(2)}$, whence
\[
\gcd(q^{(2)},u_2^2a_3)
=\gcd(q^{(2)},a_3)
\leqslant C_\Delta.
\]
Since $q^{(2)}$ is cube-full, Lemma~\ref{lem:BDHBiv}
yields
\[
\sum_{|\bm-\bm_0|\leqslant V}
\bigl|S\bigl(\ba^{(2)},q^{(2)};\bm\bigr)\bigr|
\ll\bigl(q^{(2)}\bigr)^{n/2+\eps}
\Bigl(V^n+\bigl(q^{(2)}\bigr)^{n/3}\Bigr).
\]
This bound also holds trivially when $q^{(2)}=1$.

Combining the above estimates and recalling that
$q^{(0)}q^{(1)}q^{(2)}=q$, we obtain the desired bound
upon rescaling $\eps$.
\end{proof}

\subsection{The nested sums}
For $q_1,q_2\in\NN$ and $\bm\in\ZZ^n$, we define
\begin{equation}\label{eq:Snest}
S_{q_1,q_2}(\bm)
=\sumstar_{a_1\bmod q_1}\ \sumstar_{a_2\bmod q_2}\
\sum_{\substack{\bk\bmod q_1q_2\\ q_1\mid Q(\bk)}}
e_{q_1q_2}\bigl(a_1q_2C(\bk)+a_2Q(\bk)+\bk\cdot\bm\bigr).
\end{equation}
Note that the summand is well defined, since
$q_1\mid Q(\bk)$ ensures that $e_{q_1q_2}(a_2Q(\bk))$
depends only on $a_2$ modulo $q_2$.

\begin{lemma}\label{lem:multi}
If $q_1=q_1'q_1''$ and $q_2=q_2'q_2''$ with
$(q_1'q_2',q_1''q_2'')=1$, then
\[
S_{q_1,q_2}(\bm)
=S_{q_1',q_2'}(\bm)\,S_{q_1'',q_2''}(\bm).
\]
\end{lemma}

The result follows from the Chinese remainder theorem,
and we omit the proof.

\begin{lemma}\label{lem:multii}
For all $q_1,q_2\in\NN$ and $\bm\in\ZZ^n$, we have
\[
S_{q_1,q_2}(\bm)
=\frac1{q_1}\sum_{b\bmod q_1}\
\sumstar_{a_1\bmod q_1}\ \sumstar_{a_2\bmod q_2}
S\bigl((a_1q_2,a_2+bq_2),q_1q_2;\bm\bigr).
\]
Moreover, $\gcd(q_1q_2,a_1q_2,a_2+bq_2)=1$
for every choice of $b$, $a_1$ and $a_2$ in the sum.
\end{lemma}

\begin{proof}
Inserting this into~\eqref{eq:Snest} and interchanging
the sums, we obtain
\begin{align*}
S_{q_1,q_2}(\bm)
&=\frac1{q_1}\sum_{b\bmod q_1}\
\sumstar_{a_1\bmod q_1}\ \sumstar_{a_2\bmod q_2}
\sum_{\bk\bmod q_1q_2}\\
&\qquad\times
e_{q_1q_2}\bigl(a_1q_2C(\bk)
+(a_2+bq_2)Q(\bk)+\bk\cdot\bm\bigr)\\
&=\frac1{q_1}\sum_{b\bmod q_1}\
\sumstar_{a_1\bmod q_1}\ \sumstar_{a_2\bmod q_2}
S\bigl((a_1q_2,a_2+bq_2),q_1q_2;\bm\bigr),
\end{align*}
as required. Note that replacing $a_2$ by $a_2+q_2$
merely shifts the summation variable $b$ by one.

For the coprimality assertion, let $p\mid q_1q_2$ be
a prime. If $p\mid q_2$, then $(a_2,q_2)=1$ implies
$p\nmid a_2+bq_2$. Otherwise, $p\mid q_1$ and
$(a_1,q_1)=1$ implies $p\nmid a_1q_2$.
Thus no prime divides all three of $q_1q_2$, $a_1q_2$
and $a_2+bq_2$, which completes the proof.
\end{proof}

\subsection{The second modulus alone}

\begin{lemma}\label{lem:gauss}
There is a constant $A\geqslant1$ such that, for all
$e\in\NN$ and $\bm\in\ZZ^n$, we have
\[
|S_{1,e}(\bm)|\leqslant
A^{\omega(e)}e^{(n+1)/2}
\bigl(e^\flat\bigr)^{1/2}
\bigl(e^\sharp,\Qt(\bm)\bigr)^{1/2}.
\]
Here $(e^\sharp,0)=e^\sharp$.
\end{lemma}

\begin{proof}
By Lemma~\ref{lem:multi}, it suffices to consider
$e=p^s$. We have
\[
S_{1,p^s}(\bm)
=\sumstar_{a\bmod p^s}\prod_{i=1}^nG(ad_i,m_i),
\qquad
G(u,v)=\sum_{k\bmod p^s}e_{p^s}(uk^2+vk).
\]
Squaring out and using orthogonality, we obtain
\[
|G(u,v)|^2
\leqslant p^s\#\{h\bmod p^s:2uh\equiv0\bmod p^s\}
=p^s(2u,p^s).
\]
If $p\mid\Delta$, it follows that
\[
|S_{1,p^s}(\bm)|
\leqslant (2^n|D|)^{1/2}p^{s(n+2)/2},
\]
which gives the desired bound with
$A=(2^n|D|)^{1/2}$.

Suppose now that $p\nmid\Delta$.
For $p\nmid u$, completing the square gives
\[
G(u,v)=e_{p^s}(-\overline{4u}v^2)
\Bigl(\frac up\Bigr)^sG(1,0),
\]
where $\bigl(\frac{\cdot}{p}\bigr)$ denotes the Legendre
symbol and $|G(1,0)|=p^{s/2}$.
Substituting this into the expression for $S_{1,p^s}(\bm)$
and replacing $a$ by its inverse, we obtain
\[
|S_{1,p^s}(\bm)|
=p^{sn/2}\Bigl|
\sumstar_{a\bmod p^s}
\Bigl(\frac ap\Bigr)^{sn}e_{p^s}(aM)
\Bigr|,
\qquad M=-\overline{4D}\,\Qt(\bm).
\]
If $sn$ is even, the sum over $a$ is a Ramanujan sum
and has modulus at most
\[
(p^s,M)\leqslant p^{s/2}(p^s,M)^{1/2}.
\]
If $sn$ is odd, it is a Gauss sum associated with the
Legendre symbol. It vanishes unless $p^{s-1}\|M$,
in which case its modulus is
\[
p^{s-1/2}=p^{s/2}(p^s,M)^{1/2}.
\]
Since $(p^s,M)=(p^s,\Qt(\bm))$, in either case we obtain
\[
|S_{1,p^s}(\bm)|
\leqslant p^{s(n+1)/2}(p^s,\Qt(\bm))^{1/2}.
\]
This completes the proof.
\end{proof}

\subsection{Moduli with a common prime factor}

We begin with a stationary phase estimate for complete
sums modulo prime powers.

\begin{lemma}\label{lem:statphase}
Let $p$ be an odd prime, $t\geqslant1$, and
\[
g(\bz)=\bz^T\mathbf B\bz+\bell\cdot\bz+c+p\,h(\bz),
\]
where $\mathbf B$ is a symmetric $n\times n$ integer
matrix with $p\nmid\det\mathbf B$, $\bell\in\ZZ^n$,
$c\in\ZZ$ and $h\in\ZZ[z_1,\dots,z_n]$. Then
\[
\Bigl|\sum_{\bz\bmod p^t}
e_{p^t}\bigl(g(\bz)\bigr)\Bigr|=p^{nt/2}.
\]
\end{lemma}

\begin{proof}
For $t=1$, the result follows from the standard
evaluation of quadratic Gauss sums.
Suppose that $t\geqslant2$, and put
$j=\lfloor t/2\rfloor$ and $k=t-j$.
Writing $\bz=\bx+p^k\bv$, with $\bx$ modulo $p^k$
and $\bv$ modulo $p^j$, we have
\[
g(\bx+p^k\bv)
\equiv g(\bx)+p^k\nabla g(\bx)\cdot\bv\pmod{p^t}.
\]
By orthogonality,
\[
\sum_{\bz\bmod p^t}e_{p^t}\bigl(g(\bz)\bigr)
=p^{nj}\sum_{\substack{\bx\bmod p^k\\
\nabla g(\bx)\equiv\bzero\bmod p^j}}
e_{p^t}\bigl(g(\bx)\bigr).
\]
Now
\[
\nabla g(\bx)=2\mathbf B\bx+\bell+p\nabla h(\bx).
\]
Since $p\nmid2\det\mathbf B$, the congruence
$\nabla g(\bx)\equiv\bzero\pmod p$ has a unique
solution. Moreover, the Jacobian matrix of $\nabla g$
is congruent to $2\mathbf B$ modulo $p$.
It follows from Hensel's lemma that
$\nabla g(\bx)\equiv\bzero\pmod{p^j}$ has a unique
solution $\bx_0$ modulo $p^j$.

If $t$ is even, then $k=j$, and the sum has modulus
$p^{nj}=p^{nt/2}$.
If $t$ is odd, then $k=j+1$. Writing
$\bx=\bx_0+p^j\bv'$ with $\bv'$ modulo $p$,
and putting $\nabla g(\bx_0)=p^j\bnu$, we obtain
\[
g(\bx_0+p^j\bv')
\equiv g(\bx_0)+p^{2j}
\bigl(\bv'^T\mathbf B\bv'+\bnu\cdot\bv'\bigr)
\pmod{p^{2j+1}}.
\]
The resulting sum over $\bv'$ modulo $p$ is a
non-singular quadratic Gauss sum of modulus $p^{n/2}$.
Thus the original sum has modulus
$p^{nj+n/2}=p^{nt/2}$, as required.
\end{proof}

\begin{lemma}\label{lem:mixed}
Let $p\nmid\Delta$ and $r,s\geqslant1$. Then for all
$\bm\in\ZZ^n$,
\[
|S_{p^r,p^s}(\bm)|
\leqslant p^{(r+s)(n/2+1)}.
\]
\end{lemma}

\begin{proof}
By Lemma~\ref{lem:multii}, we have
\[
S_{p^r,p^s}(\bm)
=\frac1{p^r}\sum_{b\bmod p^r}\
\sumstar_{a_1\bmod p^r}\
\sumstar_{a_2\bmod p^s}
S\bigl((a_1p^s,a_2+bp^s),p^{r+s};\bm\bigr).
\]
Since $p\nmid\Delta=2D$, the prime $p$ is odd and $p\nmid d_1\cdots d_n$. Moreover, since $(a_2,p)=1$ and $s\geqslant1$, we have $p\nmid a_2+bp^s$.
The polynomial
\[
a_1p^sC(\bk)+(a_2+bp^s)Q(\bk)+\bk\cdot\bm
\]
is therefore of the form considered in
Lemma~\ref{lem:statphase}, with
\[
\mathbf B=(a_2+bp^s)
\operatorname{diag}(d_1,\dots,d_n).
\]
Here $t=r+s$, $\bell=\bm$, $c=0$ and $h=a_1p^{s-1}C$, which has integer coefficients because $s\geqslant1$, and $p\nmid\det\mathbf B$. It follows that
\[
\bigl|S\bigl((a_1p^s,a_2+bp^s),p^{r+s};\bm\bigr)\bigr|
=p^{n(r+s)/2}.
\]
Summing trivially over $b$, $a_1$ and $a_2$, we obtain
\[
|S_{p^r,p^s}(\bm)|
\leqslant\varphi(p^r)\varphi(p^s)p^{n(r+s)/2}
\leqslant p^{(r+s)(n/2+1)},
\]
which completes the proof.
\end{proof}

\subsection{The remaining part}
Throughout this subsection, $\varrho_1,\varrho_2\in\NN$
are such that every prime factor of $\varrho_2$ divides
both $\Delta$ and $\varrho_1$.

\begin{lemma}\label{lem:rest1}
Let $\bm_0\in\RR^n$ and $V\geqslant1$. Then
\[
\sum_{|\bm-\bm_0|\leqslant V}
|S_{\varrho_1,\varrho_2}(\bm)|
\ll(\varrho_1\varrho_2)^{n/2+1+\eps}\varrho_2^{1/2}
\Bigl\{\bigl(\varrho_1^\flat\bigr)^{1/2}V^n
+\kappa(\varrho_1)^{n/3}\Bigr\}.
\]
The implied constant is independent of $\bm_0$.
\end{lemma}

\begin{proof}
Put $q=\varrho_1\varrho_2$. By Lemma~\ref{lem:multii},
we have
\begin{equation}\label{eq:rest1first}
|S_{\varrho_1,\varrho_2}(\bm)|
\leqslant\frac1{\varrho_1}
\sum_{b,a_1,a_2}|S(\ba,q;\bm)|,
\qquad
\ba=(a_1\varrho_2,a_2+b\varrho_2),
\end{equation}
where $b$ runs modulo $\varrho_1$, and $a_1$ and $a_2$
run over the reduced residues modulo $\varrho_1$ and
$\varrho_2$, respectively. In particular,
$\gcd(q,\ba)=1$, and there are at most
$\varrho_1^2\varrho_2$ triples $(b,a_1,a_2)$.

Since every prime factor of $q$ divides $\varrho_1$,
we have $v_p(a_1\varrho_2)=v_p(\varrho_2)$ for
every $p\mid q$. Thus the factorisation
$q=q^{(0)}q^{(1)}q^{(2)}$ in~\eqref{eq:qfact}
is independent of the choice of $(b,a_1,a_2)$.
We claim that
\begin{equation}\label{eq:q0q2}
\begin{gathered}
q^{(0)}\mid\varrho_1^\flat\varrho_2,
\qquad
q^{(2)}\leqslant C_\Delta\kappa(\varrho_1),\\
\bigl(q^{(0)}\bigr)^{1/2}
\bigl(q^{(2)}\bigr)^{n/3}
\leqslant C_\Delta^{n/3}\varrho_2^{1/2}
\kappa(\varrho_1)^{n/3}.
\end{gathered}
\end{equation}
Indeed, every prime factor of $q^{(0)}$ divides
$\varrho_2$ and hence $\Delta$, which gives the
first assertion. For $p\mid q^{(2)}$ we have
$v_p(\varrho_2)\leqslant\nu_p$. Consequently,
the primes dividing $\Delta$ contribute at most
$C_\Delta\varrho_1^\flat$ to $q^{(2)}$, while
the remaining primes contribute
$\cf(\varrho_1^\sharp)$. In fact, we have
\[
q^{(2)}\mid C_\Delta\kappa(\varrho_1).
\]
Moreover,
\[
\frac{q^{(0)}}{(q^{(0)},\varrho_2)}
\mid\varrho_1^\flat.
\]
Since $q^{(0)}$ and $q^{(2)}$ are coprime, it follows that
\[
\frac{q^{(0)}q^{(2)}}{(q^{(0)},\varrho_2)}
\mid C_\Delta\kappa(\varrho_1).
\]
Using $n/3\geqslant1/2$, we therefore obtain
\[
\begin{aligned}
\bigl(q^{(0)}\bigr)^{1/2}
\bigl(q^{(2)}\bigr)^{n/3}
&\leqslant\varrho_2^{1/2}
\left(\frac{q^{(0)}q^{(2)}}
{(q^{(0)},\varrho_2)}\right)^{n/3}\\
&\leqslant C_\Delta^{n/3}\varrho_2^{1/2}
\kappa(\varrho_1)^{n/3},
\end{aligned}
\]
which completes the proof of~\eqref{eq:q0q2}.

By Corollary~\ref{cor:BDHB} and~\eqref{eq:q0q2},
we have
\[
\sum_{|\bm-\bm_0|\leqslant V}|S(\ba,q;\bm)|
\ll q^{n/2+\eps}\varrho_2^{1/2}
\Bigl\{\bigl(\varrho_1^\flat\bigr)^{1/2}V^n
+\kappa(\varrho_1)^{n/3}\Bigr\},
\]
uniformly in $\bm_0$. Summing over the triples
in~\eqref{eq:rest1first} introduces a factor of at most
$\varrho_1^2\varrho_2/\varrho_1=q$, and the lemma follows.
\end{proof}

\begin{lemma}\label{lem:rest2}
Let $\bm_0,\bm_1\in\RR^n$ and $V\geqslant1$. Then
\[
\sum_{\substack{|\bm-\bm_0|\leqslant V\\
\Qt(\bm-\bm_1)=0}}
|S_{\varrho_1,\varrho_2}(\bm)|
\ll(\varrho_1\varrho_2)^{n/2+1+\eps}\varrho_2^{1/2}
\Bigl\{\bigl(\varrho_1^\flat\bigr)^{1/2}
V^{n-1}\min\{V,\kappa(\varrho_1)\}
+\kappa(\varrho_1)^{n/3}\Bigr\}.
\]
The implied constant is independent of $\bm_0$ and $\bm_1$.
\end{lemma}

\begin{proof}
We retain the notation of the proof of
Lemma~\ref{lem:rest1} and put $\kappa'=q^{(2)}$.
By~\eqref{eq:q0q2}, we have
$\kappa'\leqslant C_\Delta\kappa(\varrho_1)$.
If $\kappa'>V$, then
$\min\{V,\kappa(\varrho_1)\}\gg V$, and the result
follows from Lemma~\ref{lem:rest1} on dropping the
condition $\Qt(\bm-\bm_1)=0$.

Suppose now that $\kappa'\leqslant V$.
Fix a triple $(b,a_1,a_2)$ in~\eqref{eq:rest1first}.
By~\eqref{eq:BDHBmult}, we have
\[
S(\ba,q;\bm)
=S(\ba',q/\kappa';\bm)\,S(\ba'',\kappa';\bm)
\]
for suitable $\ba'$ and $\ba''$. As in the proof of
Corollary~\ref{cor:BDHB}, Lemmas~\ref{lem:BDHBii}
and~\ref{lem:BDHBiii} give
\[
S(\ba',q/\kappa';\bm)
\ll(q/\kappa')^{n/2+\eps}
\bigl(q^{(0)}\bigr)^{1/2}.
\]

Since the coefficient of $m_n^2$ in $\Qt(\bm-\bm_1)$
is $d_1\cdots d_{n-1}\neq0$, there are at most two
choices for $m_n$ once $m_1,\dots,m_{n-1}$ are fixed.
Hence, for every $\bnu\in\ZZ^n$,
\[
\#\bigl\{\bm\equiv\bnu\bmod\kappa':
|\bm-\bm_0|\leqslant V,\ \Qt(\bm-\bm_1)=0\bigr\}
\ll\Bigl(\frac V{\kappa'}\Bigr)^{n-1},
\]
since $\kappa'\leqslant V$.

On the other hand, by orthogonality of additive characters,
\[
\sum_{\bnu\bmod\kappa'}|S(\ba'',\kappa';\bnu)|^2
=\kappa'^{2n}.
\]
It follows from Cauchy's inequality that
\[
\sum_{\bnu\bmod\kappa'}|S(\ba'',\kappa';\bnu)|
\leqslant\kappa'^{3n/2}.
\]
Since $S(\ba'',\kappa';\bm)$ depends only on $\bm$
modulo $\kappa'$, we deduce that
\begin{align*}
&\sum_{\substack{|\bm-\bm_0|\leqslant V\\
\Qt(\bm-\bm_1)=0}}|S(\ba,q;\bm)|\\
&\qquad\ll
(q/\kappa')^{n/2+\eps}
\bigl(q^{(0)}\bigr)^{1/2}
\Bigl(\frac V{\kappa'}\Bigr)^{n-1}
\kappa'^{3n/2}\\
&\qquad\ll
q^{n/2+\eps}\bigl(q^{(0)}\bigr)^{1/2}
V^{n-1}\kappa'.
\end{align*}
Using~\eqref{eq:q0q2} and the assumption
$\kappa'\leqslant V$, we see that the last expression
is
\[
\ll q^{n/2+\eps}\varrho_2^{1/2}
\bigl(\varrho_1^\flat\bigr)^{1/2}
V^{n-1}\min\{V,\kappa(\varrho_1)\}.
\]
Summing over the triples in~\eqref{eq:rest1first}
introduces a factor of at most $q$, as in the proof of
Lemma~\ref{lem:rest1}. This completes the proof.
\end{proof}

\subsection{The mean value}

The following proposition provides the arithmetic input for \S\ref{sec:delta}. The factor $Q_2^{3/2}$, rather than $Q_2^2$, reflects the saving obtained from the sum over $a_2$.

\begin{proposition}\label{prop:mean}
Let $Q_1,Q_2\geqslant1/2$ and $V,V_0\geqslant1$, and for each $q_1$ let $\bm_0(q_1)\in\RR^n$ satisfy $|\bm_0(q_1)|\leqslant V_0$. Then
\begin{multline*}
\sum_{Q_1<q_1\leqslant2Q_1}\ \sum_{Q_2<q_2\leqslant2Q_2}\ \sum_{\substack{\bm\in\ZZ^n\\ |\bm-\bm_0(q_1)|\leqslant V}}|S_{q_1,q_2}(\bm)|\\
\ll(Q_1Q_2VV_0)^\eps(Q_1Q_2)^{n/2}Q_1^2Q_2^{3/2}\Bigl\{V^n\bigl(1+Q_2^{1/2}V^{-1/2}\bigr)+Q_1^{n/3-2/3}Q_2^{1/2}\Bigr\}.
\end{multline*}
\end{proposition}

\begin{proof}
Fix $q_1\in(Q_1,2Q_1]$ and write $\bm_0=\bm_0(q_1)$. For $q_2\in(Q_2,2Q_2]$ we put
\[
g_2=\prod_{\substack{p\nmid\Delta\\ p\mid q_1}}p^{v_p(q_2)},\qquad \varrho_2=\prod_{\substack{p\mid\Delta\\ p\mid q_1}}p^{v_p(q_2)},\qquad e=\frac{q_2}{g_2\varrho_2},
\]
and
\[
g_1=\prod_{p\mid g_2}p^{v_p(q_1)},\qquad \varrho_1=\frac{q_1}{g_1}.
\]
Then $(e,q_1)=1$ and $(g_1g_2,\varrho_1\varrho_2e)=1$. Moreover, $g_1$ and $g_2$ have the same prime factors, none of which divides $\Delta$, while $\varrho_1$ and $\varrho_2$ satisfy the hypotheses of Lemmas~\ref{lem:rest1} and~\ref{lem:rest2}. By Lemmas~\ref{lem:multi}, \ref{lem:gauss} and~\ref{lem:mixed}, we have
\begin{align*}
|S_{q_1,q_2}(\bm)|&=|S_{\varrho_1,\varrho_2}(\bm)|\,|S_{1,e}(\bm)|\,|S_{g_1,g_2}(\bm)|\\
&\leqslant |S_{\varrho_1,\varrho_2}(\bm)|A^{\omega(e)}e^{(n+1)/2}(e^\flat)^{1/2}\bigl(e^\sharp,\Qt(\bm)\bigr)^{1/2}(g_1g_2)^{n/2+1}.
\end{align*}
For fixed $q_1$, the pair $(g_2,\varrho_2)$ determines $g_1$ and $\varrho_1$, and $e$ lies in $(E/2,E]$, where $E=2Q_2/(g_2\varrho_2)$. For any non-zero integer $M$, we have
\[
\sum_{e'\leqslant x}(e',M)^{1/2}\leqslant x\sum_{d\mid |M|}d^{-1/2}\leqslant x\tau(|M|).
\]
Writing $e=e^\flat e^\sharp$ and using $A^{\omega(e)}\ll e^\eps$, we obtain, for $\Qt(\bm)\neq0$,
\begin{align*}
&\sum_{e\leqslant E}A^{\omega(e)}e^{(n+1)/2}(e^\flat)^{1/2}\bigl(e^\sharp,\Qt(\bm)\bigr)^{1/2}\\
&\qquad\ll E^{(n+1)/2+\eps}\sum_{b\mid\Delta^\infty}b^{1/2}\sum_{e'\leqslant E/b}\bigl(e',\Qt(\bm)\bigr)^{1/2}\\
&\qquad\ll E^{(n+3)/2+\eps}\tau(|\Qt(\bm)|),
\end{align*}
since $\sum_{b\mid\Delta^\infty}b^{-1/2}\ll1$. For $\Qt(\bm)=0$, we use $(e^\sharp,0)=e^\sharp$ to obtain
\[
\sum_{e\leqslant E}A^{\omega(e)}e^{(n+1)/2}(e^\flat)^{1/2}\bigl(e^\sharp,\Qt(\bm)\bigr)^{1/2}\ll E^{(n+4)/2+\eps}.
\]
Moreover, when $\Qt(\bm)\neq0$ and $|\bm-\bm_0|\leqslant V$, we have $\tau(|\Qt(\bm)|)\ll(V+V_0)^\eps$. We apply Lemma~\ref{lem:rest1} to the contribution from $\Qt(\bm)\neq0$, and Lemma~\ref{lem:rest2}, with $\bm_1=\bzero$, to that from $\Qt(\bm)=0$. Recalling that $\varrho_1^\flat=q_1^\flat$ and $\kappa(\varrho_1)\leqslant\kappa(q_1)$, we obtain
\begin{multline*}
\sum_e\sum_{|\bm-\bm_0|\leqslant V}|S_{q_1,q_2}(\bm)|\ll(Q_1Q_2VV_0)^\eps(g_1g_2)^{n/2+1}E^{(n+3)/2}(\varrho_1\varrho_2)^{n/2+1}\varrho_2^{1/2}\\
\times\Bigl\{\bigl(q_1^\flat\bigr)^{1/2}V^n+\kappa(q_1)^{n/3}+E^{1/2}\Bigl(\bigl(q_1^\flat\bigr)^{1/2}V^{n-1}\min\{V,\kappa(q_1)\}+\kappa(q_1)^{n/3}\Bigr)\Bigr\}.
\end{multline*}
Since $g_1\varrho_1=q_1$ and $E=2Q_2/(g_2\varrho_2)$, we have
\[
(g_1g_2\varrho_1\varrho_2)^{n/2+1}\varrho_2^{1/2}E^{(n+3)/2}\ll q_1^{n/2+1}Q_2^{(n+3)/2}g_2^{-1/2}.
\]
There are $O(Q_2^\eps)$ possible values of $\varrho_2$, since $\varrho_2\mid\Delta^\infty$ and $\varrho_2\leqslant2Q_2$. Furthermore,
\[
\sum_{g_2\mid q_1^\infty}g_2^{-1/2}=\prod_{p\mid q_1}(1-p^{-1/2})^{-1}\ll q_1^\eps.
\]
Summing over $g_2$ and $\varrho_2$ and using $E\leqslant2Q_2$, we conclude that
\begin{multline}\label{eq:fixedq1}
\sum_{Q_2<q_2\leqslant2Q_2}\ \sum_{|\bm-\bm_0|\leqslant V}|S_{q_1,q_2}(\bm)|\ll(Q_1Q_2VV_0)^\eps q_1^{n/2+1}Q_2^{(n+3)/2}\\
\times\Bigl\{\bigl(q_1^\flat\bigr)^{1/2}V^n+Q_2^{1/2}\bigl(q_1^\flat\bigr)^{1/2}V^{n-1}\min\{V,\kappa(q_1)\}+Q_2^{1/2}\kappa(q_1)^{n/3}\Bigr\}.
\end{multline}
It remains to sum over $q_1$. For given $b\mid\Delta^\infty$ and cube-full $\gamma$, there are at most $2Q_1/(b\gamma)$ integers $q_1\leqslant2Q_1$ with $q_1^\flat=b$ and $\cf(q_1^\sharp)=\gamma$. For these integers, $\kappa(q_1)=b\gamma$. Hence
\[
\sum_{q_1\leqslant2Q_1}\bigl(q_1^\flat\bigr)^{1/2}\ll Q_1\sum_b b^{-1/2}\sum_\gamma\gamma^{-1}\ll Q_1.
\]
Using $\min\{V,b\gamma\}\leqslant V^{1/2}(b\gamma)^{1/2}$, we similarly obtain
\begin{align*}
\sum_{q_1\leqslant2Q_1}\bigl(q_1^\flat\bigr)^{1/2}\min\{V,\kappa(q_1)\}&\ll Q_1V^{1/2}\sum_{b\leqslant2Q_1}\sum_\gamma\gamma^{-1/2}\\
&\ll Q_1^{1+\eps}V^{1/2},
\end{align*}
since the sum over the cube-full integers $\gamma$ converges and there are $O(Q_1^\eps)$ possible values of $b$. Finally, there are $O(x^{1/3})$ cube-full integers up to $x$, so partial summation gives
\[
\sum_{\gamma\leqslant x}\gamma^{n/3-1}\ll x^{n/3-2/3}.
\]
It follows that
\begin{align*}
\sum_{q_1\leqslant2Q_1}\kappa(q_1)^{n/3}&\ll Q_1\sum_{b\leqslant2Q_1}b^{n/3-1}\sum_{\gamma\leqslant2Q_1/b}\gamma^{n/3-1}\\
&\ll Q_1^{n/3+1/3}\sum_b b^{-1/3}\ll Q_1^{n/3+1/3}.
\end{align*}
Inserting these estimates into~\eqref{eq:fixedq1} and using $q_1^{n/2+1}\ll Q_1^{n/2+1}$, we obtain the desired bound upon rescaling $\eps$.
\end{proof}

\section{The dissection}\label{sec:dissection}
We now begin the proof of Theorem~\ref{thm:asymp}. In \S\ref{ss:basic} we apply the $\delta$-symbol to the cubic equation and divide the pairs $(q_1,t)$ into four sets, and in \S\ref{ss:weylregion} we treat the set on which a bound of Weyl type suffices.

\subsection{The basic identity}\label{ss:basic}
For $q_1\in\NN$ we write $r_1=q_1P^{-3/2}$.

\begin{lemma}\label{lem:identity}
With $r_0$ and $p_r$ as in \S\ref{sec:prelim}, we have
\[
N_w(P)=\frac{c_*}{P^3}\sum_{q_1\leqslant r_0P^{3/2}}\ \sumstar_{a_1\bmod q_1}\int_{\RR}p_{r_1}(t)\,\cH\Bigl(\frac{a_1}{q_1}+\frac t{P^3}\Bigr)\,dt,
\]
where $c_*$ is the constant $c_R$ in Lemma~\ref{lem:delta} with $R=P^{3/2}$. In particular, $c_*=1+O_N(P^{-N})$ for any $N>0$.
\end{lemma}

\begin{proof}
We write
\[
N_w(P)=\sum_{\substack{\bx\in\ZZ^n\\ Q(\bx)=0}}w(\bx/P)\,\delta\bigl(C(\bx)\bigr).
\]
For every $\bx$ with $w(\bx/P)\neq0$, we have $\bx/P\in\cU$ and hence
\begin{equation}\label{eq:Cbound}
|C(\bx/P)|\leqslant c_C.
\end{equation}
Applying Lemma~\ref{lem:delta} with level $R=P^{3/2}$ and using the homogeneity of $C$, we obtain
\begin{equation}\label{eq:deltaC}
\delta\bigl(C(\bx)\bigr)=\frac{c_*}{P^3}\sum_{q_1=1}^\infty\ \sumstar_{a_1\bmod q_1}e_{q_1}\bigl(a_1C(\bx)\bigr)\,h\bigl(r_1,C(\bx/P)\bigr).
\end{equation}
By the support property of $h$ and~\eqref{eq:Cbound}, the sum over $q_1$ is restricted to $q_1\leqslant r_0P^{3/2}$. Moreover, Lemma~\ref{lem:prii} gives
\begin{equation}\label{eq:hint}
h\bigl(r_1,C(\bx/P)\bigr)=\int_{\RR}p_{r_1}(t)\,e\Bigl(\frac{tC(\bx)}{P^3}\Bigr)\,dt.
\end{equation}
Substituting~\eqref{eq:hint} into~\eqref{eq:deltaC}, multiplying by $w(\bx/P)$ and summing over $\bx$ with $Q(\bx)=0$, we obtain
\[
N_w(P)=\frac{c_*}{P^3}\sum_{q_1\leqslant r_0P^{3/2}}\ \sumstar_{a_1\bmod q_1}\int_{\RR}p_{r_1}(t)\,\cH\Bigl(\frac{a_1}{q_1}+\frac t{P^3}\Bigr)\,dt,
\]
by the definition~\eqref{eq:Hdef} of $\cH$. The interchange of summation and integration is justified by the compact support of $w$ and the rapid decay of $p_{r_1}(t)$ given by Lemma~\ref{lem:prii}. The assertion concerning $c_*$ follows from Lemma~\ref{lem:delta}.
\end{proof}

Throughout the rest of the paper we write
\[
\Theta=\Theta(t)=1+|t|.
\]
We fix
\[
\eta_0=\frac1{43},\qquad\delta_1=\frac1{40},\qquad\delta_2=\frac1{10},
\]
and a sufficiently small $\eps>0$. We partition the set of pairs $(q_1,t)$ with $q_1\leqslant r_0P^{3/2}$ and $t\in\RR$ as follows:
\begin{align}
\cR_\infty&=\{(q_1,t):\ |t|>P^\eps/r_1\},\label{eq:Rinf}\\
\fM_1&=\{(q_1,t):\ q_1\leqslant P^{\delta_1},\ |t|\leqslant P^{\delta_1}\},\label{eq:M1}\\
\cR_W&=\{(q_1,t)\notin\cR_\infty\cup\fM_1:\ q_1^{n/8-2}\Theta^{n/8-1}\geqslant P^{2+\eta_0}\},\label{eq:RW}\\
\cR_\delta&=\{(q_1,t)\notin\cR_\infty\cup\fM_1:\ q_1^{n/8-2}\Theta^{n/8-1}<P^{2+\eta_0}\}.\label{eq:Rdel}
\end{align}
Note that $\cR_\infty$ and $\fM_1$ are disjoint, since for $(q_1,t)\in\fM_1$ we have
\[
|t|\leqslant P^{\delta_1}<P^{3/2-\delta_1}\leqslant P^\eps/r_1.
\]
Thus Lemma~\ref{lem:identity} gives
\begin{equation}\label{eq:split}
N_w(P)=N_\infty+N_{\fM}+N_W+N_\delta,
\end{equation}
where the four terms correspond to the contributions from $\cR_\infty$, $\fM_1$, $\cR_W$ and $\cR_\delta$, respectively. The contribution from $\cR_\infty$ is negligible. Indeed, using the trivial bound $\cH(\alpha)\ll P^n$ and the decay of $p_{r_1}(t)$ from Lemma~\ref{lem:prii}, we obtain
\begin{equation}\label{eq:Ninfty}
N_\infty\ll P^{n-3}\sum_{q_1\ll P^{3/2}}q_1\int_{|t|>P^\eps/r_1}(r_1|t|)^{-N}\,dt\ll P^{n-\eps(N-1)}.
\end{equation}
Taking $N$ sufficiently large, we see that $N_\infty$ is smaller than any negative power of $P$.

\subsection{The Weyl region}\label{ss:weylregion}
We begin by estimating $N_W$. For use in \S\ref{sec:WA}, we shall establish a Weyl bound in the presence of an additional linear phase. For $\bth\in\RR^n$ we write
\[
S(\alpha,\beta;\bth)=\sum_{\bx\in\ZZ^n}w(\bx/P)\,e\bigl(\alpha C(\bx)+\beta Q(\bx)+\bth\cdot\bx\bigr),
\]
so that $S(\alpha,\beta)=S(\alpha,\beta;\bzero)$ by~\eqref{eq:Sdef}. Throughout this subsection the implied constants depend only on $n$, $C$, $Q$, $w$ and $\eps$.

\begin{lemma}[{\cite[Lemma~4.1]{BDHB}}]\label{lem:dioph}
Let $\eps>0$, $\alpha,\beta\in\RR$ and $\bth\in\RR^n$, and suppose that $S(\alpha,\beta;\bth)\neq0$. Define $T>0$ by $|S(\alpha,\beta;\bth)|=P^nT^{-n}$. Then there are coprime integers $s\geqslant1$ and $b$ such that
\[
\alpha=\frac bs+\varphi,\qquad s\bigl(1+P^3|\varphi|\bigr)\ll P^\eps T^8.
\]
\end{lemma}

The lemma is stated in~\cite{BDHB} for $\bth=\bzero$. Since $C$ is non-singular, we are in the case $h=n$ of their notation, and the support condition on $w$ is ensured by (U1). The additional linear phase causes no difficulty. Indeed, after two applications of Weyl differencing, as in Davenport~\cite[\S\S12--13]{Dav} (see also~\cite[\S2]{HB07}), the linear term vanishes and the quadratic term becomes independent of $\bx$. The rest of the argument involves only $\alpha$ and the cubic form $C$, and rests on Heath-Brown's estimate~\cite[Lemma~3]{HB83} for the number of integral zeros of the associated bilinear forms. Thus the proof applies without change, uniformly in $\beta$ and $\bth$.

Arguing as in~\cite[Lemma~5.4]{BDHB}, we deduce the following estimate.

\begin{lemma}\label{lem:weyl}
Let $\alpha=a/q+z$ with $q\in\NN$ and $(a,q)=1$, and put $\Xi=q(1+P^3|z|)$. If $\Xi\leqslant P^{3/2+\eps}$, then
\[
S(\alpha,\beta;\bth)\ll P^{n+n\eps}\Xi^{-n/8},
\]
uniformly in $\beta\in\RR$ and $\bth\in\RR^n$.
\end{lemma}

\begin{proof}
We may assume that $S(\alpha,\beta;\bth)\neq0$, and define $T$ as in Lemma~\ref{lem:dioph}. It suffices to establish
\begin{equation}\label{eq:T8}
T^8\gg P^{-3\eps}\Xi.
\end{equation}
By Lemma~\ref{lem:dioph}, there are coprime integers $s\geqslant1$ and $b$ such that
\begin{equation}\label{eq:bs}
\alpha=\frac bs+\varphi,\qquad s(1+P^3|\varphi|)\ll P^\eps T^8.
\end{equation}
If $b/s=a/q$, then $s=q$ and $\varphi=z$, whence $\Xi\ll P^\eps T^8$. Otherwise, we have
\[
1\leqslant sq\Bigl|\frac aq-\frac bs\Bigr|\leqslant sq(|\varphi|+|z|)\leqslant P^{-3}\Xi s(1+P^3|\varphi|).
\]
It follows from~\eqref{eq:bs} that
\[
T^8\gg P^{3-\eps}\Xi^{-1}\geqslant P^{-3\eps}\Xi,
\]
where the last inequality follows from $\Xi\leqslant P^{3/2+\eps}$. This establishes~\eqref{eq:T8} in either case, and hence
\[
|S(\alpha,\beta;\bth)|=P^nT^{-n}\ll P^{n+3n\eps/8}\Xi^{-n/8}.
\]
The lemma follows.
\end{proof}

\begin{proposition}\label{prop:weyl}
We have $N_W\ll P^{n-5-\eta_0+\eps}$.
\end{proposition}

\begin{proof}
For $(q_1,t)\in\cR_W$, it follows from~\eqref{eq:Rinf} that
\[
q_1\Theta\leqslant q_1+P^{3/2+\eps}\leqslant r_0P^{3/2}+P^{3/2+\eps}\leqslant P^{3/2+2\eps},
\]
for sufficiently large $P$. Applying Lemma~\ref{lem:weyl} with $q=q_1$, $z=t/P^3$ and $2\eps$ in place of $\eps$, and recalling that $\cH(\alpha)=\int_0^1S(\alpha,\beta)\,d\beta$, we obtain
\begin{equation}\label{eq:Hweyl}
\Bigl|\cH\Bigl(\frac{a_1}{q_1}+\frac t{P^3}\Bigr)\Bigr|\ll P^{n+2n\eps}(q_1\Theta)^{-n/8},
\end{equation}
uniformly in $(a_1,q_1)=1$. Since $c_*\ll1$ and $p_{r_1}(t)\ll1$, we deduce from Lemma~\ref{lem:identity} that
\[
N_W\ll P^{n-3+2n\eps}\sum_{q_1}q_1\int_{(q_1,t)\in\cR_W}(q_1\Theta)^{-n/8}\,dt.
\]
We subdivide the ranges of $q_1$ and $\Theta$ into dyadic intervals
\[
Q_1<q_1\leqslant2Q_1,\qquad T\leqslant\Theta<2T.
\]
The contribution from each of the $O((\log P)^2)$ dyadic blocks is
\begin{equation}\label{eq:weylblock}
\ll P^{n-3+2n\eps}Q_1^{2-n/8}T^{1-n/8}.
\end{equation}
For any block meeting $\cR_W$, we have by~\eqref{eq:RW}
\[
Q_1^{n/8-2}T^{n/8-1}\gg P^{2+\eta_0}.
\]
Thus~\eqref{eq:weylblock} is $O(P^{n-5-\eta_0+2n\eps})$. Summing over the dyadic blocks and rescaling $\eps$, we obtain the desired bound.
\end{proof}

\section{The major arcs}\label{sec:major}

In this section we evaluate $N_{\fM}$. We first establish the absolute convergence of the singular series and the singular integral. We then apply Poisson summation to $S(\alpha,\beta)$ and show that the contribution from the major arcs is $\fS\fJ P^{n-5}$, up to an admissible error.

\subsection{The singular series and the singular integral}\label{ss:SJ}
For $q\in\NN$ we put
\begin{equation}\label{eq:SJdef}
A(q)=q^{-n}\sum_{\substack{\ba\bmod q\\ \gcd(q,a_3,a_2)=1}}S(\ba,q;\bzero),\qquad \fS=\sum_{q=1}^\infty A(q),\qquad \fJ=\int_{\RR^2}J(\bgam;\bzero)\,d\bgam.
\end{equation}

\begin{lemma}\label{lem:SJ}
Let $n\geqslant15$.
\begin{enumerate}[label=\textup{(\roman*)}]
\item For $Y\geqslant1$, we have
\[
\sum_{q>Y}q^{-n}\sum_{\substack{\ba\bmod q\\ \gcd(q,a_3,a_2)=1}}|S(\ba,q;\bzero)|\ll Y^{7/6-n/12+\eps}.
\]
In particular, the series $\fS$ converges absolutely.
\item The integral $\fJ$ converges absolutely, and $\fJ>0$.
\end{enumerate}
\end{lemma}

\begin{proof}
(i) Taking $\bm_0=\bzero$ and $V=1$ in Corollary~\ref{cor:BDHB}, we obtain
\[
S(\ba,q;\bzero)\ll q^{n/2+\eps}\bigl(q^{(0)}\bigr)^{1/2}\bigl(q^{(2)}\bigr)^{n/3}.
\]
Put $u=q^{(0)}q^{(1)}$ and $v=q^{(2)}$, so that $q=uv$ and $v$ is cube-full. Since $q^{(0)}\leqslant u$, it follows that
\[
q^{-n}|S(\ba,q;\bzero)|\ll q^\eps u^{(1-n)/2}v^{-n/6}.
\]
For each pair $(u,v)$ there are at most $(uv)^2$ possible choices of $\ba$. Hence the sum in question is
\[
\ll\sum_{\substack{u,v\\ uv>Y}}u^{(5-n)/2+\eps}v^{2-n/6+\eps},
\]
where $v$ runs over cube-full integers. Since there are $O(X^{1/3})$ cube-full integers up to $X$, partial summation gives
\[
\sum_{v>X}v^{2-n/6+\eps}\ll X^{7/3-n/6+\eps}
\]
for $X\geqslant1$, provided that $\eps$ is sufficiently small. As the exponent on the right is negative, the bound also holds for $0<X<1$. Taking $X=Y/u$, we deduce that
\[
\sum_u u^{(5-n)/2+\eps}\sum_{v>Y/u}v^{2-n/6+\eps}\ll Y^{7/3-n/6+\eps}\sum_u u^{1/6-n/3}\ll Y^{7/3-n/6+\eps}.
\]
This is stronger than the asserted bound and establishes the absolute convergence of $\fS$.

(ii) The absolute convergence of $\fJ$ follows immediately from Lemma~\ref{lem:Jiii}. To establish positivity, we use the change of variables provided by (U3). Writing $\bz''=(z_i)_{i\neq i_1,i_2}$, the map $\Psi(\bz)=(C(\bz),Q(\bz),\bz'')$ is a diffeomorphism on a neighbourhood of $\cU$, with Jacobian determinant $\pm\mu(\bz)$, where $\mu(\bz)$ denotes the minor in (U3). Thus, on putting $\by=(C(\bz),Q(\bz))$, we obtain
\[
J(\bgam;\bzero)=\int_{\RR^2}\Phi(\by)e(\gamma_3y_1+\gamma_2y_2)\,d\by,
\]
where
\[
\Phi(\by)=\int\frac{w(\bz)}{|\mu(\bz)|}\,d\bz'',\qquad \bz=\Psi^{-1}(\by,\bz'').
\]
Here the integrand is extended by zero outside the image of $\Psi$. The function $\Phi$ is smooth and compactly supported, and Fourier inversion gives $\fJ=\Phi(\bzero)$. Since $C(\bz_0)=Q(\bz_0)=0$ and $w(\bz_0)>0$, the integrand defining $\Phi(\bzero)$ is positive on a neighbourhood of the point corresponding to $\bz_0$. Hence $\fJ=\Phi(\bzero)>0$.
\end{proof}

\subsection{Application of the Poisson summation formula}\label{ss:majpoisson}
For $q_1,q_2\in\NN$ and $a_1,a_2\in\ZZ$ we write
\[
S^*(a_1,q_1;a_2,q_2)=\sum_{\bk\bmod q_1q_2}e\Bigl(\frac{a_1C(\bk)}{q_1}+\frac{a_2Q(\bk)}{q_2}\Bigr).
\]

\begin{lemma}\label{lem:majorS}
Let $q_1\leqslant P^{\delta_1}$, $(a_1,q_1)=1$ and $|t|\leqslant P^{\delta_1}$, and put $\alpha=a_1/q_1+tP^{-3}$. Let $q_2\leqslant P$, $(a_2,q_2)=1$ and $\beta=a_2/q_2+z_2$ with $|z_2|\leqslant(q_2P)^{-1}$. Then
\[
S(\alpha,\beta)=\frac{P^n}{(q_1q_2)^n}S^*(a_1,q_1;a_2,q_2)J\bigl((t,z_2P^2);\bzero\bigr)+O\bigl(P^{n/2+8n\delta_1}\bigr),
\]
and $S^*(a_1,q_1;a_2,q_2)\ll q_1^{2n}q_2^{n/2}$.
\end{lemma}

\begin{proof}
Put $q=q_1q_2$, $L=P/q$, $t_2=z_2P^2$ and $\bgam=(t,t_2)$. Splitting the sum over $\bx$ into residue classes modulo $q$ and applying Poisson summation, we obtain
\[
S(\alpha,\beta)=L^n\sum_{\bm\in\ZZ^n}S\bigl((a_1q_2,a_2q_1),q;\bm\bigr)J(\bgam;L\bm).
\]
The term corresponding to $\bm=\bzero$ gives the main term in the lemma.

To estimate the complete sums, we write $\bk=\bk_1+q_1\bl$, with $\bk_1$ modulo $q_1$ and $\bl$ modulo $q_2$. For fixed $\bk_1$, the cubic phase is independent of $\bl$, while the sum over $\bl$ splits into $n$ quadratic Gauss sums of the form
\[
\sum_{l\bmod q_2}e_{q_2}(a_2d_iq_1^2l^2+vl)
\]
for suitable integers $v$. By the Gauss sum bound used in the proof of Lemma~\ref{lem:gauss}, the modulus of each such sum is at most
\[
\bigl(q_2(2a_2d_iq_1^2,q_2)\bigr)^{1/2}\ll q_1q_2^{1/2},
\]
since $(a_2,q_2)=1$ and $d_i\neq0$. Summing trivially over $\bk_1$, we obtain
\[
S\bigl((a_1q_2,a_2q_1),q;\bm\bigr)\ll q_1^{2n}q_2^{n/2},
\]
uniformly in $\bm$. In particular, this gives the asserted bound for $S^*$. It remains to show that
\begin{equation}\label{eq:majerr}
L^nq_1^{2n}q_2^{n/2}\sum_{\bm\neq\bzero}|J(\bgam;L\bm)|\ll P^{n/2+8n\delta_1}.
\end{equation}
Recall that $|t|\leqslant P^{\delta_1}$ and $|t_2|\leqslant P/q_2$.

Suppose first that $|t_2|<K_0(1+|t|)$, where $K_0$ is the constant in Lemma~\ref{lem:Jv}. Then $\|\bgam\|\ll P^{\delta_1}$. We use the trivial bound for $J(\bgam;L\bm)$ when $|L\bm|<c_4\|\bgam\|$, and Lemma~\ref{lem:Jii} otherwise. Since the number of non-zero integral vectors $\bm$ with $|\bm|\leqslant X$ is $O(X^n)$, a dyadic summation gives
\[
\sum_{\bm\neq\bzero}|J(\bgam;L\bm)|\ll\Bigl(\frac{\|\bgam\|}{L}\Bigr)^n.
\]
Consequently, the left-hand side of~\eqref{eq:majerr} is
\[
\ll q_1^{2n}q_2^{n/2}\|\bgam\|^n\ll P^{n/2+3n\delta_1}.
\]

Suppose now that $|t_2|\geqslant K_0(1+|t|)$. By Lemma~\ref{lem:Jv}, we have
\[
J(\bgam;L\bm)\ll_N(|t_2|+|L\bm|)^{-N}
\]
unless $c_1|t_2|\leqslant|L\bm|\leqslant c_2|t_2|$. Summing this bound over $\bm\neq\bzero$ outside the indicated range gives
\[
\ll_N L^{-n}|t_2|^{n-N}
\]
for $N>n$. In the remaining range there are $O((|t_2|/L)^n)$ possible vectors $\bm$, and Lemma~\ref{lem:Jv} gives
\[
J(\bgam;L\bm)\ll_{N,\eps}P^{-N}+P^\eps|t_2|^{-n/2}.
\]
Taking $N$ sufficiently large and recalling that $1\leqslant|t_2|\leqslant P$, we therefore obtain
\[
\sum_{\bm\neq\bzero}|J(\bgam;L\bm)|\ll P^\eps L^{-n}|t_2|^{n/2}.
\]
Thus the left-hand side of~\eqref{eq:majerr} is
\[
\ll P^\eps q_1^{2n}(q_2|t_2|)^{n/2}\ll P^{n/2+2n\delta_1+\eps},
\]
since $q_2|t_2|\leqslant P$. This completes the proof of~\eqref{eq:majerr}, and hence of the lemma.
\end{proof}

\subsection{The asymptotic formula}\label{ss:majmain}
We are now in a position to evaluate the contribution from $\fM_1$.

\begin{proposition}\label{prop:major}
Let $n\geqslant28$. Then
\[
N_{\fM}=\fS\fJ P^{n-5}+O(P^{n-5-1/40}).
\]
\end{proposition}

\begin{proof}
By definition,
\[
N_{\fM}=\frac{c_*}{P^3}\sum_{q_1\leqslant P^{\delta_1}}\ \sumstar_{a_1\bmod q_1}\int_{|t|\leqslant P^{\delta_1}}p_{r_1}(t)\,\cH\Bigl(\frac{a_1}{q_1}+\frac t{P^3}\Bigr)\,dt.
\]
We first evaluate $\cH(\alpha)$ for $\alpha=a_1/q_1+tP^{-3}$ with $(q_1,t)\in\fM_1$ and $(a_1,q_1)=1$. Let $\fF(a_2/q_2)$ denote the arcs in the Farey dissection of order $P$. These arcs partition $\RR/\ZZ$ and satisfy
\[
\{\beta:|\beta-a_2/q_2|\leqslant(2q_2P)^{-1}\}\subset\fF(a_2/q_2)\subset\{\beta:|\beta-a_2/q_2|\leqslant(q_2P)^{-1}\}.
\]
By~\eqref{eq:Hdef}, we have
\[
\cH(\alpha)=\sum_{q_2\leqslant P}\ \sumstar_{a_2\bmod q_2}\int_{\fF(a_2/q_2)}S(\alpha,\beta)\,d\beta.
\]
On writing $\beta=a_2/q_2+z_2$, we may apply Lemma~\ref{lem:majorS} to each of these integrals. Since the arcs have total measure $1$, the error is $O(P^{n/2+8n\delta_1})$. In the main term we make the substitution $t_2=P^2z_2$, obtaining
\[
P^{n-2}\sum_{q_2\leqslant P}\ \sumstar_{a_2\bmod q_2}\frac{S^*(a_1,q_1;a_2,q_2)}{(q_1q_2)^n}\int_{P^2(\fF(a_2/q_2)-a_2/q_2)}J\bigl((t,t_2);\bzero\bigr)\,dt_2.
\]
By Lemmas~\ref{lem:Jiii} and~\ref{lem:majorS}, the contribution from $q_2>P^{\delta_2}$ is
\[
\ll P^{n-2}q_1^n\sum_{q_2>P^{\delta_2}}q_2^{1-n/2}\ll P^{n-2+n\delta_1-(n/2-2)\delta_2}.
\]
For $q_2\leqslant P^{\delta_2}$, the range of integration in $t_2$ contains the interval $|t_2|\leqslant P/(2q_2)$. In view of the rapid decay of $J((t,t_2);\bzero)$, we may extend these integrals to $\RR$ at a negligible cost. It follows that
\begin{multline*}
\cH(\alpha)=P^{n-2}\sum_{q_2\leqslant P^{\delta_2}}\ \sumstar_{a_2\bmod q_2}\frac{S^*(a_1,q_1;a_2,q_2)}{(q_1q_2)^n}\int_{\RR}J\bigl((t,t_2);\bzero\bigr)\,dt_2\\
+O\bigl(P^{n-2+n\delta_1-(n/2-2)\delta_2}+P^{n/2+8n\delta_1}\bigr).
\end{multline*}
We now return to $N_{\fM}$. Since $r_1\leqslant P^{\delta_1-3/2}$ and $|t|\leqslant P^{\delta_1}$, Lemma~\ref{lem:prii} gives $p_{r_1}(t)=1+O_N(P^{-N})$ for any $N>0$. Similarly, $c_*=1+O_N(P^{-N})$. Thus we may replace $c_*p_{r_1}(t)$ by $1$ at a negligible cost.

On inserting the above expression for $\cH(\alpha)$ into $N_{\fM}$, we find that the error terms contribute
\[
\ll P^{3\delta_1-3}\bigl(P^{n-2+n\delta_1-(n/2-2)\delta_2}+P^{n/2+8n\delta_1}\bigr).
\]
For $\delta_1=1/40$, $\delta_2=1/10$ and $n\geqslant28$, this is
\[
\ll P^{n-5+(11-n)/40}\ll P^{n-5-17/40}.
\]
Moreover, by Lemma~\ref{lem:Jiii} we have
\[
\int_{|t|\leqslant P^{\delta_1}}\int_{\RR}J\bigl((t,t_2);\bzero\bigr)\,dt_2\,dt=\fJ+O_N(P^{-N}).
\]
Consequently,
\begin{multline}\label{eq:NMmain}
N_{\fM}=P^{n-5}\bigl(\fJ+O_N(P^{-N})\bigr)\sum_{q_1\leqslant P^{\delta_1}}\ \sum_{q_2\leqslant P^{\delta_2}}\ \sumstar_{a_1\bmod q_1}\ \sumstar_{a_2\bmod q_2}\frac{S^*(a_1,q_1;a_2,q_2)}{(q_1q_2)^n}\\
+O\bigl(P^{n-5-17/40}\bigr).
\end{multline}

It remains to relate the sum in~\eqref{eq:NMmain} to the singular series. Put $q=\operatorname{lcm}(q_1,q_2)$ and $\ba=(a_1q/q_1,a_2q/q_2)$. Since the phase in $S^*(a_1,q_1;a_2,q_2)$ is periodic modulo $q$, we have
\[
(q_1q_2)^{-n}S^*(a_1,q_1;a_2,q_2)=q^{-n}S(\ba,q;\bzero).
\]
The correspondence
\[
(q_1,a_1,q_2,a_2)\longmapsto(q,\ba)
\]
is a bijection between pairs of reduced fractions modulo $1$ and the pairs $(q,\ba)$ with $\gcd(q,a_3,a_2)=1$. Indeed, the inverse correspondence is obtained by reducing $a_3/q$ and $a_2/q$ to lowest terms.

Since $\delta_1\leqslant\delta_2$, every pair $(q,\ba)$ with $q\leqslant P^{\delta_1}$ occurs in the sum in~\eqref{eq:NMmain}. It therefore follows from Lemma~\ref{lem:SJ}(i) that this sum is
\[
\fS+O\bigl(P^{\delta_1(7/6-n/12)+\eps}\bigr)=\fS+O\bigl(P^{-7/240+\eps}\bigr),
\]
where we have used $n\geqslant28$. Since $7/240>1/40$, the proposition follows from~\eqref{eq:NMmain} on taking $\eps$ sufficiently small.
\end{proof}

\section{The nested \texorpdfstring{$\delta$}{delta}-symbol}\label{sec:delta}
In this section we estimate $N_\delta$. We first apply a second $\delta$-symbol to detect the equation $Q(\bx)=0$ in \S\ref{sss:second}, followed by Poisson summation in \S\ref{sss:poisson}. The resulting integrals are estimated in \S\ref{ss:nestedint}, and the contribution from each dyadic block of $\cR_\delta$ is treated in \S\S\ref{ss:blocks} and~\ref{ss:book}.

Throughout this section we assume that $n\geqslant28$. For $(q_1,t)\in\cR_\delta$ we put
\begin{equation}\label{eq:Rdef}
\Theta=1+|t|,\qquad R=R(q_1,t)=\frac{P}{(q_1\Theta)^{1/2}}.
\end{equation}
Since $\Theta\geqslant1$ and $n/8-2\geqslant3/2$, it follows from~\eqref{eq:Rdel} that
\[
(q_1\Theta)^{3/2}\leqslant q_1^{n/8-2}\Theta^{n/8-1}<P^{2+\eta_0}.
\]
Recalling that $\eta_0=1/43$, we obtain
\begin{equation}\label{eq:Rsize}
q_1\Theta<P^{3/2},\qquad R>P^{1/4},\qquad q_1R^2\Theta=P^2.
\end{equation}
In particular, we may apply Lemma~\ref{lem:delta} with level $R$.

\subsection{The second $\delta$-symbol}\label{sss:second}
Let $(q_1,t)\in\cR_\delta$ and $\alpha\in\RR$. By~\eqref{eq:Hdef}, we have
\[
\cH(\alpha)=\sum_{\substack{\bx\in\ZZ^n\\ q_1\mid Q(\bx)}}w(\bx/P)e(\alpha C(\bx))\delta(Q(\bx)).
\]
For each $\bx$ in the sum, we put $k=Q(\bx)/q_1$. Since $B(0)=1$, we have
\[
\delta(Q(\bx))=\delta(k)B(k/R^2).
\]
Applying Lemma~\ref{lem:delta} with level $R$ to the integer $k$, and recalling the definition~\eqref{eq:grdef} of $g_r$, we obtain
\[
\delta(k)B(k/R^2)=\frac{c_R}{R^2}\sum_{q_2=1}^\infty\ \sumstar_{a_2\bmod q_2}e_{q_2}(a_2k)\,g_{q_2/R}(k/R^2).
\]
By the support properties of $B$ and $h$, the function $g_{q_2/R}(k/R^2)$ vanishes unless $|k|\leqslant2R^2$ and $q_2\leqslant4R$. Moreover, by~\eqref{eq:Rsize} and the homogeneity of $Q$, we have
\[
\frac{k}{R^2}=\frac{Q(\bx)}{q_1R^2}=\Theta Q(\bx/P).
\]
Substituting these expressions into the formula for $\cH(\alpha)$, we conclude that
\begin{equation}\label{eq:Hsecond}
\cH(\alpha)=\frac{c_R}{R^2}\sum_{q_2\leqslant4R}\ \sumstar_{a_2\bmod q_2}\ \sum_{\substack{\bx\in\ZZ^n\\ q_1\mid Q(\bx)}}w(\bx/P)\,e\Bigl(\alpha C(\bx)+\frac{a_2Q(\bx)}{q_1q_2}\Bigr)g_{q_2/R}\bigl(\Theta Q(\bx/P)\bigr).
\end{equation}

\subsection{Application of the Poisson summation formula}\label{sss:poisson}
We now take $\alpha=a_1/q_1+tP^{-3}$ in~\eqref{eq:Hsecond} and apply Poisson summation to the sum over $\bx$.

\begin{lemma}\label{lem:nested}
Let $(q_1,t)\in\cR_\delta$. Then
\[
\sumstar_{a_1\bmod q_1}\cH\Bigl(\frac{a_1}{q_1}+\frac t{P^3}\Bigr)=\frac{c_R P^n}{R^2}\sum_{q_2\leqslant4R}\frac1{(q_1q_2)^n}\sum_{\bm\in\ZZ^n}S_{q_1,q_2}(\bm)\,I_{q_1,q_2}(t;\bm),
\]
where
\begin{equation}\label{eq:Idef}
I_{q_1,q_2}(t;\bm)=\int_{\RR^n}w(\bz)\,e\bigl(tC(\bz)\bigr)\,g_{q_2/R}\bigl(\Theta Q(\bz)\bigr)\,e\Bigl(-\frac{P\bm\cdot\bz}{q_1q_2}\Bigr)\,d\bz.
\end{equation}
\end{lemma}

\begin{proof}
Put $q=q_1q_2$. By the homogeneity of $C$, the sum over $\bx$ in~\eqref{eq:Hsecond}, with $\alpha=a_1/q_1+tP^{-3}$, can be written as
\[
\sum_{\substack{\bk\bmod q\\ q_1\mid Q(\bk)}}e_q\bigl(a_1q_2C(\bk)+a_2Q(\bk)\bigr)\sum_{\by\in\ZZ^n}F(\bk+q\by),
\]
where
\[
F(\bx)=w(\bx/P)\,e\bigl(tC(\bx/P)\bigr)\,g_{q_2/R}\bigl(\Theta Q(\bx/P)\bigr).
\]
Since $F$ is smooth and compactly supported, Poisson summation gives
\[
\sum_{\by\in\ZZ^n}F(\bk+q\by)=\frac1{q^n}\sum_{\bm\in\ZZ^n}\widehat F(\bm/q)\,e_q(\bk\cdot\bm).
\]
Making the substitution $\bx=P\bz$, we obtain
\[
\widehat F(\bm/q)=\int_{\RR^n}F(\bx)e_q(-\bx\cdot\bm)\,d\bx=P^nI_{q_1,q_2}(t;\bm).
\]
Inserting this into~\eqref{eq:Hsecond} and summing over the reduced residues $a_1$ modulo $q_1$, we obtain the desired formula, by the definition~\eqref{eq:Snest} of $S_{q_1,q_2}(\bm)$.
\end{proof}

By Lemma~\ref{lem:identity}, we have
\[
N_\delta=\frac{c_*}{P^3}\sum_{q_1}\int_{(q_1,t)\in\cR_\delta}p_{r_1}(t)\sumstar_{a_1\bmod q_1}\cH\Bigl(\frac{a_1}{q_1}+\frac t{P^3}\Bigr)\,dt.
\]
Since $c_*,c_R\ll1$ and $p_{r_1}(t)\ll1$, it follows from Lemma~\ref{lem:nested} that
\begin{equation}\label{eq:Ndelta}
N_\delta\ll P^{n-3}\sum_{q_1}\int_{(q_1,t)\in\cR_\delta}\frac1{R^2}\sum_{q_2\leqslant4R}\frac1{(q_1q_2)^n}\sum_{\bm\in\ZZ^n}|S_{q_1,q_2}(\bm)|\,|I_{q_1,q_2}(t;\bm)|\,dt.
\end{equation}

\subsection{The integrals}\label{ss:nestedint}
We write $r_2=q_2/R$, so that $0<r_2\leqslant4\leqslant r_0$, and put $\bu=P\bm/(q_1q_2)$. By Fourier inversion,
\[
g_{r_2}(y)=\int_{\RR}\widehat g_{r_2}(\tau)e(\tau y)\,d\tau.
\]
Taking $y=\Theta Q(\bz)$ in~\eqref{eq:Idef} and interchanging the order of integration, which is justified by Lemma~\ref{lem:priii}, we obtain
\begin{equation}\label{eq:IJ}
I_{q_1,q_2}(t;\bm)=\int_{\RR}\widehat g_{r_2}(\tau)\,J\bigl((t,\tau\Theta);\bu\bigr)\,d\tau,\qquad \|(t,\tau\Theta)\|=\Theta(1+|\tau|).
\end{equation}
Throughout the next three lemmas we assume that $(q_1,t)\in\cR_\delta$, $q_2\leqslant4R$ and $\bm\in\ZZ^n$. We retain the constants $K_0$, $c_1$ and $c_2$ from Lemma~\ref{lem:Jv}, and recall from Lemma~\ref{lem:priii} that
\begin{equation}\label{eq:ghat}
\widehat g_{r_2}(\tau)\ll_N\min\{1,(r_2|\tau|)^{-N}\}.
\end{equation}

\begin{lemma}\label{lem:Ii}
We have $I_{q_1,q_2}(t;\bzero)\ll_N\Theta^{-N}$.
\end{lemma}

\begin{proof}
Since $\widehat g_{r_2}(\tau)\ll1$, it follows from~\eqref{eq:IJ} and Lemma~\ref{lem:Jiii} that
\[
I_{q_1,q_2}(t;\bzero)\ll_N\int_{\RR}\bigl(\Theta(1+|\tau|)\bigr)^{-N-2}\,d\tau\ll_N\Theta^{-N}.
\]
This proves the lemma.
\end{proof}

\begin{lemma}\label{lem:Iii}
If $\bm\neq\bzero$ and $|\bu|\geqslant P^\eps\Theta/r_2$, then
\[
I_{q_1,q_2}(t;\bm)\ll_N P^{-N}|\bm|^{-N}.
\]
\end{lemma}

\begin{proof}
Put $Y=r_2|\bu|/\Theta$, so that $Y\geqslant P^\eps$. By~\eqref{eq:Rdef} and~\eqref{eq:Rsize}, we have
\begin{equation}\label{eq:Yfacts}
Y=\frac{|\bm|}{(q_1\Theta)^{1/2}}\geqslant\frac{|\bm|}{P},\qquad |\bu|=\frac{Y\Theta}{r_2}\geqslant\frac Y4,\qquad r_2^{-1}=\frac R{q_2}\leqslant P.
\end{equation}
We split the integral in~\eqref{eq:IJ} according to whether or not $c_4\Theta(1+|\tau|)\leqslant|\bu|$, where $c_4$ is given by~\eqref{eq:c4}. In the former range, Lemma~\ref{lem:Jii} gives $J((t,\tau\Theta);\bu)\ll_M|\bu|^{-M}$ for any $M\geqslant2$. Since~\eqref{eq:ghat} gives
\[
\int_{\RR}|\widehat g_{r_2}(\tau)|\,d\tau\ll r_2^{-1},
\]
the contribution from this range is $O_M(r_2^{-1}|\bu|^{-M})$.

In the remaining range, we have $|\tau|\geqslant|\bu|/(2c_4\Theta)$ for sufficiently large $P$, since $|\bu|/\Theta\geqslant P^\eps/4$. Using the trivial bound for $J$ together with~\eqref{eq:ghat}, we find that the contribution is
\[
\ll_M\int_{|\tau|\geqslant|\bu|/(2c_4\Theta)}(r_2|\tau|)^{-M}\,d\tau\ll_M r_2^{-1}Y^{1-M}.
\]
Combining these estimates and using~\eqref{eq:Yfacts}, we obtain
\[
I_{q_1,q_2}(t;\bm)\ll_M r_2^{-1}\bigl(|\bu|^{-M}+Y^{1-M}\bigr)\ll_M PY^{1-M}.
\]
Since $Y\geqslant\max\{P^\eps,|\bm|/P\}$, it follows that
\[
PY^{1-M}\leqslant P^{N+1-\eps(M-N-1)}|\bm|^{-N}.
\]
Taking $M$ sufficiently large in terms of $N$ and $\eps$ completes the proof.
\end{proof}

\begin{lemma}\label{lem:Iiii}
If $\bm\neq\bzero$ and $|\bu|<P^\eps\Theta/r_2$, then
\begin{multline*}
I_{q_1,q_2}(t;\bm)\ll_N P^{-N}+\one\bigl[|\bu|\geqslant c_1K_0\Theta\bigr]\frac{P^\eps}{\Theta}|\bu|^{1-n/2}\\
+\int_{-K_0}^{K_0}\bigl|J\bigl((t,\tau\Theta);\bu\bigr)\bigr|\,d\tau+\Theta^{-N}\one\bigl[|\bu|\leqslant P^\eps\Theta\bigr].
\end{multline*}
\end{lemma}

\begin{proof}
We use~\eqref{eq:IJ} together with the bound $\widehat g_{r_2}(\tau)\ll1$. The contribution from $|\tau|\leqslant K_0$ is
\[
\ll\int_{-K_0}^{K_0}\bigl|J\bigl((t,\tau\Theta);\bu\bigr)\bigr|\,d\tau.
\]
For $|\tau|>K_0$, we have $|\tau|\Theta>K_0(1+|t|)$, so that Lemma~\ref{lem:Jv} applies. By its first assertion, the contribution from those $\tau$ for which $|\bu|<c_1|\tau|\Theta$ or $|\bu|>c_2|\tau|\Theta$ is
\[
\ll_N\int_{|\tau|>K_0}(|\tau|\Theta+|\bu|)^{-N-1}\,d\tau\ll_N\Theta^{-1}(\Theta+|\bu|)^{-N}.
\]
This is $O_N(\Theta^{-N})$ if $|\bu|\leqslant P^\eps\Theta$, and $O_N(P^{-N})$ otherwise, upon taking the decay exponent sufficiently large.

It remains to consider those $\tau$ for which $|\tau|>K_0$ and
\[
c_1|\tau|\Theta\leqslant|\bu|\leqslant c_2|\tau|\Theta.
\]
This range is empty unless $|\bu|\geqslant c_1K_0\Theta$, and has measure $O(|\bu|/\Theta)$. Moreover, the second assertion of Lemma~\ref{lem:Jv} gives
\[
J\bigl((t,\tau\Theta);\bu\bigr)\ll_N P^{-N}+P^\eps(|\tau|\Theta)^{-n/2}\ll_N P^{-N}+P^\eps|\bu|^{-n/2}.
\]
The contribution from this range is therefore
\[
\ll_N\one\bigl[|\bu|\geqslant c_1K_0\Theta\bigr]\frac{|\bu|}{\Theta}\bigl(P^{-N}+P^\eps|\bu|^{-n/2}\bigr).
\]
Since $|\bu|/\Theta<P^\eps/r_2\leqslant P^{1+\eps}$, the term involving $P^{-N}$ is negligible upon increasing $N$. Combining the three contributions completes the proof.
\end{proof}

\subsection{Dyadic blocks}\label{ss:blocks}
We return to~\eqref{eq:Ndelta} and first dispose of the negligible contributions. Throughout this subsection we use the trivial bound
\begin{equation}\label{eq:Striv}
|S_{q_1,q_2}(\bm)|\leqslant(q_1q_2)^{n+1}.
\end{equation}
Recall that on $\cR_\delta$ we have $q_1\Theta<P^{3/2}$ and $q_2\leqslant4R\leqslant4P$. By Lemma~\ref{lem:Iii} and~\eqref{eq:Striv}, the terms with $\bm\neq\bzero$ and $|\bu|\geqslant P^\eps\Theta/r_2$ contribute $O_N(P^{-N})$ to~\eqref{eq:Ndelta}, for any $N>0$. Moreover, since
\[
\frac{r_2|\bu|}{\Theta}=\frac{|\bm|}{(q_1\Theta)^{1/2}},
\]
the remaining vectors satisfy $|\bm|<P^\eps(q_1\Theta)^{1/2}\leqslant P^{3/4+\eps}$. Thus the term $P^{-N}$ in Lemma~\ref{lem:Iiii} also makes a negligible contribution, upon taking the decay exponent sufficiently large.

We subdivide $\cR_\delta$ into $O((\log P)^2)$ dyadic blocks
\[
\mathcal B(Q_1,T)=\{(q_1,t)\in\cR_\delta:\ Q_1<q_1\leqslant2Q_1,\ T\leqslant\Theta<2T\},
\]
where $Q_1\geqslant1/2$ and $T\geqslant1$ are powers of two. If $\mathcal B(Q_1,T)$ is non-empty, then by~\eqref{eq:Rdel} and~\eqref{eq:M1}, since $\cR_\delta$ is disjoint from $\fM_1$, we have
\begin{equation}\label{eq:block}
Q_1^{n/8-2}T^{n/8-1}<P^{2+\eta_0},\qquad\text{and}\qquad Q_1>\tfrac12P^{\delta_1}\ \ \text{or}\ \ T>\tfrac12P^{\delta_1}.
\end{equation}
Put $R_0=P(Q_1T)^{-1/2}$. On $\mathcal B(Q_1,T)$ we have
\begin{equation}\label{eq:R0}
\frac{R_0}2<R<R_0,\qquad \frac1{R^2}=\frac{q_1\Theta}{P^2}<\frac{4Q_1T}{P^2}.
\end{equation}
Applying Lemma~\ref{lem:Ii} when $\bm=\bzero$ and Lemma~\ref{lem:Iiii} otherwise, we find that the contribution from $\mathcal B(Q_1,T)$ to the right-hand side of~\eqref{eq:Ndelta} is
\[
\ll\cE_{\mathrm{res}}(Q_1,T)+\cE_{\mathrm{non}}(Q_1,T)+\cE_{\mathrm{tail}}(Q_1,T)+P^{-N},
\]
where the sums over $q_1$ and the integrals over $t$ below are restricted to $\mathcal B(Q_1,T)$, and the sums over $q_2$ are restricted to $q_2\leqslant4R$:
\begin{align}
\cE_{\mathrm{res}}&=P^{n-3+\eps}\sum_{q_1}\int\frac1{R^2\Theta}\sum_{q_2}\frac1{(q_1q_2)^n}\sum_{\substack{\bm\neq\bzero\\ c_1K_0\Theta\leqslant|\bu|<P^\eps\Theta/r_2}}|S_{q_1,q_2}(\bm)|\,|\bu|^{1-n/2}\,dt,\label{eq:Eres}\\
\cE_{\mathrm{non}}&=P^{n-3}\sum_{q_1}\int\frac1{R^2}\sum_{q_2}\frac1{(q_1q_2)^n}\sum_{\substack{\bm\neq\bzero\\ |\bu|<P^\eps\Theta/r_2}}|S_{q_1,q_2}(\bm)|\int_{-K_0}^{K_0}\bigl|J\bigl((t,\tau\Theta);\bu\bigr)\bigr|\,d\tau\,dt,\label{eq:Enon}\\
\cE_{\mathrm{tail}}&=P^{n-3}\sum_{q_1}\int\frac1{R^2\Theta^N}\sum_{q_2}\frac1{(q_1q_2)^n}\sum_{|\bu|\leqslant P^\eps\Theta}|S_{q_1,q_2}(\bm)|\,dt.\label{eq:Etail}
\end{align}
Note that the contribution from $\bm=\bzero$ is included in~\eqref{eq:Etail}.

We estimate these three quantities in Propositions~\ref{prop:res}, \ref{prop:non} and~\ref{prop:tail} below. Throughout their proofs, we subdivide the sum over $q_2$ into $O(\log P)$ dyadic ranges $Q_2<q_2\leqslant2Q_2$, where $Q_2\geqslant1/2$ and $Q_2\leqslant4R_0$. On each such range we use~\eqref{eq:R0}, together with $\Theta^{-1}\leqslant T^{-1}$ and $(q_1q_2)^{-n}\leqslant(Q_1Q_2)^{-n}$. Since all summands are non-negative, we may extend the sums over $q_1$ and the integrals over $t$ to the full dyadic ranges. In particular, the range of integration in $t$ has measure $O(T)$. In each application of Proposition~\ref{prop:mean}, both $V$ and $V_0$ are bounded by a fixed power of $P$. We absorb the resulting factors $P^{O(\eps)}$ and powers of $\log P$ into $P^\eps$ upon rescaling $\eps$.

Finally, we put $M_0=2P^\eps(Q_1T)^{1/2}$. Recalling that $\bu=P\bm/(q_1q_2)$ and $r_2=q_2/R$, we see that the condition $|\bu|<P^\eps\Theta/r_2$ implies
\begin{equation}\label{eq:M0}
|\bm|<\frac{P^\eps\Theta Rq_1}{P}=P^\eps(q_1\Theta)^{1/2}\leqslant M_0.
\end{equation}

\begin{proposition}\label{prop:res}
Let $Q_1,T$ satisfy~\eqref{eq:block}. Then
\[
\cE_{\mathrm{res}}\ll P^\eps\Bigl\{P^{\frac n2-\frac72}Q_1^{\frac{n+9}4}T^{\frac{n+5}4}+P^{\frac n2-3}Q_1^{\frac{n+7}4}T^{\frac{n+3}4}+P^{\frac n2-3}Q_1^{\frac n3+\frac13}\min\Bigl\{1,\Bigl(\frac P{Q_1T}\Bigr)^{\frac n2-2}\Bigr\}\Bigr\}.
\]
\end{proposition}

\begin{proof}
For $q_2\in(Q_2,2Q_2]$, the conditions on $\bu$ in~\eqref{eq:Eres}, together with~\eqref{eq:M0}, give
\[
\frac{c_1K_0TQ_1Q_2}{P}\leqslant|\bm|<M_0.
\]
We subdivide the range of $\bm$ into dyadic shells $M'<|\bm|\leqslant2M'$, where
\begin{equation}\label{eq:Mrange}
\max\{1/2,c_1K_0TQ_1Q_2/(2P)\}\leqslant M'\leqslant M_0.
\end{equation}
On such a shell we have
\[
|\bu|^{1-n/2}\ll\Bigl(\frac{PM'}{Q_1Q_2}\Bigr)^{1-n/2}.
\]
Applying Proposition~\ref{prop:mean} with $\bm_0=\bzero$ and $V=2M'$, and using~\eqref{eq:R0}, we obtain
\begin{multline*}
\cE_{\mathrm{res}}\ll P^{n-5+\eps}Q_1T\sum_{Q_2,M'}Q_1^{2-\frac n2}Q_2^{\frac32-\frac n2}\Bigl(\frac{PM'}{Q_1Q_2}\Bigr)^{1-\frac n2} \Bigl\{M'^n\bigl(1+Q_2^{\frac12}M'^{-\frac12}\bigr)+Q_1^{\frac n3-\frac23}Q_2^{\frac12}\Bigr\}.
\end{multline*}
On collecting the powers, this becomes
\begin{equation}\label{eq:resthree}
\cE_{\mathrm{res}}\ll P^{\frac n2-4+\eps}Q_1T\sum_{Q_2,M'}\Bigl\{Q_1Q_2^{\frac12}M'^{\frac n2+1}+Q_1Q_2M'^{\frac n2+\frac12}+Q_1^{\frac n3+\frac13}Q_2M'^{1-\frac n2}\Bigr\}.
\end{equation}
The first two terms increase with both $Q_2$ and $M'$. Using $Q_2\ll R_0$ and $M'\leqslant M_0$, we see that their total contribution is
\begin{align*}
&\ll P^{\frac n2-4+\eps}Q_1^2T\bigl(R_0^{\frac12}M_0^{\frac n2+1}+R_0M_0^{\frac n2+\frac12}\bigr)\\
&\ll P^\eps\Bigl\{P^{\frac n2-\frac72}Q_1^{\frac{n+9}4}T^{\frac{n+5}4}+P^{\frac n2-3}Q_1^{\frac{n+7}4}T^{\frac{n+3}4}\Bigr\}.
\end{align*}
For the third term in~\eqref{eq:resthree}, we use the lower bound for $M'$ in~\eqref{eq:Mrange}. Writing $\xi=TQ_1/P$, we obtain
\[
\sum_{M'}Q_2M'^{1-\frac n2}\ll Q_2\min\{1,(\xi Q_2)^{1-\frac n2}\}.
\]
Extending the sum over $Q_2$ to all powers of two with $Q_2\geqslant1/2$, we have
\begin{align*}
\sum_{Q_2}Q_2\min\{1,(\xi Q_2)^{1-\frac n2}\}
&\ll\sum_{Q_2\leqslant\xi^{-1}}Q_2+\xi^{1-\frac n2}\sum_{Q_2>\xi^{-1}}Q_2^{2-\frac n2}\\
&\ll\xi^{-1}\min\{1,\xi^{2-\frac n2}\}.
\end{align*}
Consequently, the third term in~\eqref{eq:resthree} contributes
\[
\ll P^{\frac n2-3+\eps}Q_1^{\frac n3+\frac13}\min\Bigl\{1,\Bigl(\frac P{Q_1T}\Bigr)^{\frac n2-2}\Bigr\},
\]
as required.
\end{proof}

\begin{proposition}\label{prop:non}
Let $Q_1,T$ satisfy~\eqref{eq:block}. Then $\cE_{\mathrm{non}}\ll P^\eps(\cE_\alpha+\cE_\beta)$, where
\begin{align*}
\cE_\alpha&=P^{\frac n2-\frac72}Q_1^{\frac{n+9}4}T^{\frac{n+7}4}+P^{\frac n2-3}Q_1^{\frac{n+7}4}T^{\frac{n+6}4} +P^{n-5}Q_1^{\frac73-\frac n6}T^{\frac52}\max\Bigl\{1,\frac{P}{T^{1/2}Q_1}\Bigr\}^{2-\frac n2}
\end{align*}
and
\begin{align*}
\cE_\beta&=P^{n-6}T^3\sup_{Q_2}\Bigl\{Q_1^{4-\frac n2}Q_2^{3-\frac n2}+Q_1^{\frac{10}3-\frac n6}Q_2^{3-\frac n2}\Bigr\},    
\end{align*}
the supremum being over $Q_2\geqslant1/2$ with $Q_1Q_2T\geqslant P^{1-\eps}$.
\end{proposition}

\begin{proof}
We use Lemma~\ref{lem:Jiv} to reduce the estimation of the quantity $\cE_{\mathrm{non}}$ in~\eqref{eq:Enon} to a sum over integral vectors lying in suitable balls. Fix $t$ with $T\leqslant\Theta<2T$ and $\tau$ with $|\tau|\leqslant K_0$, and put $\bgam=(t,\tau\Theta)$ and $\rho=P^\eps\|\bgam\|^{1/2}$. By~\eqref{eq:IJ},
\begin{equation}\label{eq:gamsize}
T\leqslant\|\bgam\|\leqslant2(1+K_0)T.
\end{equation}
It follows from Lemma~\ref{lem:Jiv} that
\[
|J(\bgam;\bu)|\ll_N P^{-N}+\meas\{\bz\in\cU:|\nabla f_{\bgam}(\bz)-\bu|\leqslant\rho\}.
\]
Summing over $q_1\in(Q_1,2Q_1]$, $q_2\in(Q_2,2Q_2]$ and the vectors $\bm$ satisfying~\eqref{eq:M0}, and using~\eqref{eq:Striv} to dispose of the error term, we obtain
\begin{multline}\label{eq:measure}
\sum_{q_1,q_2}\ \sum_{0<|\bm|\leqslant M_0}|S_{q_1,q_2}(\bm)|\,|J(\bgam;\bu)|\\
\ll_N P^{-N}+\int_{\cU}\sum_{q_1,q_2}\sum_{\bm\neq\bzero}|S_{q_1,q_2}(\bm)|\,\one\Bigl[\Bigl|\nabla f_{\bgam}(\bz)-\frac{P\bm}{q_1q_2}\Bigr|\leqslant\rho\Bigr]\,d\bz.
\end{multline}
Fix $\bz\in\cU$ and $q_1$, and write $\bw=\nabla f_{\bgam}(\bz)$, so that $|\bw|\leqslant c_4\|\bgam\|$ by~\eqref{eq:c4}. The condition on $\bm$ in~\eqref{eq:measure} implies
\[
\Bigl|\bm-\frac{q_1q_2}{P}\bw\Bigr|\leqslant\frac{\rho q_1q_2}{P}\leqslant V_1:=\frac{4\rho Q_1Q_2}{P}.
\]
As $q_2$ varies, the points $(q_1q_2/P)\bw$ lie on a segment of length at most
\[
\Lambda:=\frac{2c_4Q_1Q_2\|\bgam\|}{P}.
\]
Put $V=\max\{1,V_1\}$. The $V_1$-neighbourhood of this segment can be covered by $O(1+\Lambda/V)$ balls of radius $2V$, with centres on the segment. The important point is that the centres may depend on $q_1$ but not on $q_2$. Moreover, by~\eqref{eq:gamsize}, the number of balls needed is bounded uniformly in $q_1$ and $\bz$ by
\begin{equation}\label{eq:balls}
\ll1+\min\Bigl\{\Lambda,\frac{\Lambda}{V_1}\Bigr\}\ll1+\min\Bigl\{\frac{TQ_1Q_2}{P},T^{1/2}\Bigr\}.
\end{equation}
We also note that the existence of a non-zero integral vector satisfying the condition in~\eqref{eq:measure} implies
\[
1\leqslant|\bm|\leqslant\frac{4Q_1Q_2}{P}\bigl(c_4\|\bgam\|+\rho\bigr)\ll\frac{P^\eps Q_1Q_2T}{P}.
\]
In particular, for sufficiently large $P$, we must have
\begin{equation}\label{eq:exist}
Q_1Q_2T\geqslant P^{1-2\eps}.
\end{equation}
We may enumerate the covering balls for each $q_1$, repeating centres if necessary so that the number of balls is independent of $q_1$. We then apply Proposition~\ref{prop:mean}, with $2V$ in place of $V$, to the sum corresponding to each index in this enumeration. This is permissible since the centres depend on $q_1$ but are independent of $q_2$, and their norms are $O(Q_1Q_2T/P)$. Integrating over $\bz\in\cU$, $|\tau|\leqslant K_0$ and $t$, and using~\eqref{eq:R0}, we deduce from~\eqref{eq:measure} and~\eqref{eq:balls} that
\begin{multline}\label{eq:nonsum}
\cE_{\mathrm{non}}\ll P^{n-5+\eps}Q_1T^2\sum_{Q_2}\Bigl(1+\min\Bigl\{\frac{TQ_1Q_2}{P},T^{\frac12}\Bigr\}\Bigr)Q_1^{2-\frac n2}Q_2^{\frac32-\frac n2}\\
\times\Bigl\{V^n\bigl(1+Q_2^{\frac12}V^{-\frac12}\bigr)+Q_1^{\frac n3-\frac23}Q_2^{\frac12}\Bigr\},
\end{multline}
where the sum is over $Q_2\leqslant4R_0$ satisfying~\eqref{eq:exist}, and
\[
V\asymp\max\{1,P^\eps T^{1/2}Q_1Q_2/P\}.
\]
We distinguish two ranges according to the size of $T^{1/2}Q_1Q_2$.

Suppose first that $T^{1/2}Q_1Q_2>P$. Then the number of balls in~\eqref{eq:balls} is $O(T^{1/2})$, and $V\ll P^\eps T^{1/2}Q_1Q_2/P$. Substituting these bounds into~\eqref{eq:nonsum}, we find that the contribution from this range is
\begin{multline*}
\ll P^\eps\sum_{Q_2}\Bigl\{P^{-5}Q_1^{3+\frac n2}T^{\frac52+\frac n2}Q_2^{\frac32+\frac n2}+P^{-\frac92}Q_1^{\frac52+\frac n2}T^{\frac94+\frac n2}Q_2^{\frac32+\frac n2}
+P^{n-5}Q_1^{\frac73-\frac n6}T^{\frac52}Q_2^{2-\frac n2}\Bigr\}.
\end{multline*}
The first two terms increase with $Q_2$, and using $Q_2\ll R_0=P(Q_1T)^{-1/2}$ we find that their contribution is
\[
\ll P^\eps\Bigl\{P^{\frac n2-\frac72}Q_1^{\frac{n+9}4}T^{\frac{n+7}4}+P^{\frac n2-3}Q_1^{\frac{n+7}4}T^{\frac{n+6}4}\Bigr\}.
\]
The third term decreases with $Q_2$. Since $Q_2\gg\max\{1,P/(T^{1/2}Q_1)\}$, its contribution is
\[
\ll P^{n-5+\eps}Q_1^{\frac73-\frac n6}T^{\frac52}\max\Bigl\{1,\frac{P}{T^{1/2}Q_1}\Bigr\}^{2-\frac n2}.
\]
Thus the range $T^{1/2}Q_1Q_2>P$ contributes $O(P^\eps\cE_\alpha)$.

Suppose now that $T^{1/2}Q_1Q_2\leqslant P$. Then $V\ll P^\eps$, while~\eqref{eq:exist} gives
\[
1+\frac{TQ_1Q_2}{P}\ll P^{2\eps}\frac{TQ_1Q_2}{P}.
\]
It follows from~\eqref{eq:nonsum} that the contribution from this range is
\[
\ll P^{n-6+\eps}Q_1^{4-\frac n2}T^3\sum_{Q_2}Q_2^{\frac52-\frac n2}\Bigl\{1+Q_2^{\frac12}+Q_1^{\frac n3-\frac23}Q_2^{\frac12}\Bigr\}.
\]
Since $Q_2\geqslant1/2$, this is
\[
\ll P^{n-6+\eps}T^3\sup_{\substack{Q_2\geqslant1/2\\ Q_1Q_2T\geqslant P^{1-2\eps}}}\Bigl\{Q_1^{4-\frac n2}Q_2^{3-\frac n2}+Q_1^{\frac{10}3-\frac n6}Q_2^{3-\frac n2}\Bigr\}.
\]
Replacing the condition $Q_1Q_2T\geqslant P^{1-2\eps}$ by $Q_1Q_2T\geqslant P^{1-\eps}$ costs at most a factor $P^{(n/2-3)\eps}$, as is seen by replacing $Q_2$ by $P^\eps Q_2$ in the supremum. Upon rescaling $\eps$, this gives the required bound $O(P^\eps\cE_\beta)$ and completes the proof.
\end{proof}

\begin{proposition}\label{prop:tail}
Let $Q_1,T$ satisfy~\eqref{eq:block}. If $T\geqslant P^\eps$, then $\cE_{\mathrm{tail}}\ll P^{-N}$, upon taking the decay exponent in~\eqref{eq:Etail} sufficiently large. If $T<P^\eps$, then
\[
\cE_{\mathrm{tail}}\ll P^\eps\Bigl\{P^{\frac n2-\frac72}Q_1^{\frac{n+9}4}+P^{\frac n2-3}Q_1^{\frac{n+7}4}+P^{n-5}Q_1^{\frac73-\frac n6}\Bigr\}.
\]
\end{proposition}

\begin{proof}
The condition $|\bu|\leqslant P^\eps\Theta$ in~\eqref{eq:Etail} implies
\[
|\bm|\leqslant\frac{P^\eps\Theta q_1q_2}{P}\leqslant\frac{8P^\eps TQ_1Q_2}{P}.
\]
Applying Proposition~\ref{prop:mean} with $\bm_0=\bzero$ and $V=\max\{1,8P^\eps TQ_1Q_2/P\}$, and using~\eqref{eq:R0}, we obtain
\begin{equation}\label{eq:tailsum}
\cE_{\mathrm{tail}}\ll P^{n-5+\eps}Q_1^{3-\frac n2}T^{2-N}\sum_{Q_2\leqslant4R_0}Q_2^{\frac32-\frac n2}\Bigl\{V^n\bigl(1+Q_2^{\frac12}V^{-\frac12}\bigr)+Q_1^{\frac n3-\frac23}Q_2^{\frac12}\Bigr\}.
\end{equation}
If $T\geqslant P^\eps$, the factor $T^{-N}\leqslant P^{-\eps N}$ renders this contribution negligible, since all the remaining factors are bounded by a fixed power of $P$.

Suppose therefore that $T<P^\eps$. Then $T^{2-N}\ll P^{2\eps}$, $R_0\leqslant PQ_1^{-1/2}$ and
\[
V\ll P^{2\eps}\max\{1,Q_1Q_2/P\}.
\]
In particular,
\[
V^n+Q_2^{1/2}V^{n-1/2}\ll P^{2n\eps}\Bigl\{1+Q_2^{1/2}+\Bigl(\frac{Q_1Q_2}{P}\Bigr)^n+Q_2^{1/2}\Bigl(\frac{Q_1Q_2}{P}\Bigr)^{n-1/2}\Bigr\}.
\]
Inserting this into~\eqref{eq:tailsum} and collecting the powers, we obtain
\begin{multline*}
\cE_{\mathrm{tail}}\ll P^\eps\sum_{Q_2\leqslant4R_0}\Bigl\{P^{n-5}Q_1^{3-\frac n2}Q_2^{\frac32-\frac n2}(1+Q_2^{1/2})+P^{-5}Q_1^{3+\frac n2}Q_2^{\frac32+\frac n2} \\
+P^{-\frac92}Q_1^{\frac52+\frac n2}Q_2^{\frac32+\frac n2}+P^{n-5}Q_1^{\frac73-\frac n6}Q_2^{2-\frac n2}\Bigr\}.
\end{multline*}
The first and fourth terms decrease with $Q_2$, and hence their total contribution is
\[
\ll P^{n-5+\eps}\bigl(Q_1^{3-\frac n2}+Q_1^{\frac73-\frac n6}\bigr)\ll P^{n-5+\eps}Q_1^{\frac73-\frac n6},
\]
since $3-n/2\leqslant7/3-n/6$. For the second and third terms we use $Q_2\ll PQ_1^{-1/2}$, obtaining
\[
\ll P^\eps\Bigl\{P^{\frac n2-\frac72}Q_1^{\frac{n+9}4}+P^{\frac n2-3}Q_1^{\frac{n+7}4}\Bigr\}.
\]
Combining these estimates completes the proof.
\end{proof}

\subsection{The bookkeeping}\label{ss:book}
We now examine the bounds obtained in Propositions~\ref{prop:res}, \ref{prop:non} and~\ref{prop:tail}. Throughout this subsection we assume that
\begin{equation}\label{eq:Z}
n\geqslant28,\qquad 0<\eta_0\leqslant\frac1{20},\qquad Q_1\geqslant\frac12,\qquad T\geqslant1,\qquad Z:=Q_1^{n/8-2}T^{n/8-1}<P^{2+\eta_0}.
\end{equation}
The last condition is the first inequality in~\eqref{eq:block}. Since $Q_1T\geqslant1/2$, we also have
\[
Q_1^{3/2}T^{5/2}=Z(Q_1T)^{-(n-28)/8}\ll Z<P^{2+\eta_0}.
\]
This observation will be useful in several of the estimates below.

\begin{lemma}\label{lem:LPa}
Suppose that~\eqref{eq:Z} holds. Then
\[
P^{\frac n2-\frac72}Q_1^{\frac{n+9}4}T^{\frac{n+7}4}\ll P^{n-5-1/6+(37/6)\eta_0}.
\]
\end{lemma}

\begin{proof}
Put $\lambda=2(n+9)/(n-16)=2+50/(n-16)$. Since
\[
\lambda\Bigl(\frac n8-2\Bigr)=\frac{n+9}4,\qquad \lambda\Bigl(\frac n8-1\Bigr)\geqslant\frac{n+7}4,
\]
where the inequality holds because $(n+9)(n-8)-(n+7)(n-16)=10n+40>0$, and since $T\geqslant1$, we have
\[
P^{\frac n2-\frac72}Q_1^{\frac{n+9}4}T^{\frac{n+7}4}\leqslant P^{\frac n2-\frac72}Z^\lambda<P^{\frac n2-\frac72+2\lambda+\lambda\eta_0}.
\]
For $n\geqslant28$ we have $\lambda\leqslant37/6$ and
\[
\frac n2-\frac72+2\lambda=n-5+\Bigl\{\frac{11}2-\frac n2+\frac{100}{n-16}\Bigr\}\leqslant n-5-\frac16,
\]
since the expression in braces decreases with $n$ and equals $-1/6$ at $n=28$. This proves the lemma.
\end{proof}

\begin{lemma}\label{lem:LPb}
Suppose that~\eqref{eq:Z} holds. Then
\[
P^{\frac n2-3}Q_1^{\frac{n+7}4}T^{\frac{n+6}4}\ll P^{n-5-1/3+(35/6)\eta_0}.
\]
\end{lemma}

\begin{proof}
Arguing as in the preceding proof, we put $\lambda'=2(n+7)/(n-16)=2+46/(n-16)$. Then
\[
\lambda'\Bigl(\frac n8-2\Bigr)=\frac{n+7}4,\qquad \lambda'\Bigl(\frac n8-1\Bigr)\geqslant\frac{n+6}4,
\]
the inequality being a consequence of $(n+7)(n-8)-(n+6)(n-16)=9n+40>0$. Since $T\geqslant1$, it follows that
\[
P^{\frac n2-3}Q_1^{\frac{n+7}4}T^{\frac{n+6}4}\leqslant P^{\frac n2-3}Z^{\lambda'}<P^{\frac n2-3+2\lambda'+\lambda'\eta_0}.
\]
Now $\lambda'\leqslant35/6$, and
\[
\frac n2-3+2\lambda'=n-5+\Bigl\{6-\frac n2+\frac{92}{n-16}\Bigr\}\leqslant n-5-\frac13,
\]
where the last inequality follows on taking $n\geqslant28$.
\end{proof}

\begin{lemma}\label{lem:LPc}
Let $n\geqslant28$, $Q_1\geqslant1/2$ and $T\geqslant1$. Then
\[
P^{\frac n2-3}Q_1^{\frac n3+\frac13}\min\Bigl\{1,\Bigl(\frac P{Q_1T}\Bigr)^{\frac n2-2}\Bigr\}\ll P^{n-5-7/3}.
\]
\end{lemma}

\begin{proof}
Since $0<n/3+1/3\leqslant n/2-2$, we have
\[
\min\Bigl\{1,\Bigl(\frac P{Q_1T}\Bigr)^{\frac n2-2}\Bigr\}\leqslant\Bigl(\frac P{Q_1T}\Bigr)^{\frac n3+\frac13}.
\]
The expression to be estimated is therefore at most
\[
P^{\frac{5n}6-\frac83}T^{-\frac n3-\frac13}\leqslant P^{\frac{5n}6-\frac83}\leqslant P^{n-5-7/3},
\]
since $T\geqslant1$ and $n\geqslant28$.
\end{proof}

\begin{lemma}\label{lem:LPd}
Suppose that~\eqref{eq:Z} holds. Then
\[
P^{n-5}Q_1^{\frac73-\frac n6}T^{\frac52}\max\Bigl\{1,\frac P{T^{1/2}Q_1}\Bigr\}^{2-\frac n2}\ll P^{n-5-9/7+(44/21)\eta_0}.
\]
\end{lemma}

\begin{proof}
Since $n\geqslant28$ and $Q_1\geqslant1/2$, the expression on the left is
\[
\ll P^{n-5}Q_1^{-7/3}T^{5/2}\max\Bigl\{1,\frac P{T^{1/2}Q_1}\Bigr\}^{-12}.
\]
Using the elementary inequality $\max\{1,x\}^{-12}\leqslant x^{-115/21}$ for $x>0$, we see that this is
\begin{align*}
&\ll P^{n-5-\frac{115}{21}}Q_1^{-7/3}T^{5/2}(Q_1T^{1/2})^{115/21}\\
&=P^{n-5-\frac{115}{21}}\bigl(Q_1^{3/2}T^{5/2}\bigr)^{44/21}\\
&\ll P^{n-5-\frac{115}{21}+\frac{44}{21}(2+\eta_0)}=P^{n-5-\frac97+\frac{44}{21}\eta_0},
\end{align*}
as required.
\end{proof}

\begin{lemma}\label{lem:LPe}
Suppose that~\eqref{eq:Z} holds, and let $Q_2\geqslant1/2$ with $Q_1Q_2T\geqslant P^{1-\eps}$. Then
\begin{align*}
P^{n-6}T^3Q_1^{4-\frac n2}Q_2^{3-\frac n2}&\ll P^{n-5-3/5+(26/5)\eta_0+n\eps},\\
P^{n-6}T^3Q_1^{\frac{10}3-\frac n6}Q_2^{3-\frac n2}&\ll P^{n-5-1/6+(13/3)\eta_0+n\eps}.
\end{align*}
\end{lemma}

\begin{proof}
Since $n\geqslant28$ and $Q_1,Q_2\geqslant1/2$, we have
\[
Q_1^{4-n/2}Q_2^{3-n/2}\ll Q_1^{-10}Q_2^{-11}\ll(Q_1Q_2)^{-10}.
\]
Using $Q_1Q_2T\geqslant P^{1-\eps}$, we deduce that the first expression is
\[
\ll P^{n-6}T^3(Q_1Q_2)^{-10}\leqslant P^{n-16+10\eps}T^{13}.
\]
On the other hand, since $Q_1^{3/2}T^{5/2}\ll P^{2+\eta_0}$ and $Q_1\geqslant1/2$, we have $T\ll P^{2(2+\eta_0)/5}$. Thus
\[
P^{n-16+10\eps}T^{13}\ll P^{n-16+10\eps+\frac{26}5(2+\eta_0)}=P^{n-5-\frac35+\frac{26}5\eta_0+10\eps},
\]
which establishes the first bound.

For the second bound, we similarly have
\[
P^{n-6}T^3Q_1^{\frac{10}3-\frac n6}Q_2^{3-\frac n2}\ll P^{n-6}T^3Q_1^{-4/3}Q_2^{-11}.
\]
Since $Q_2\geqslant1/2$ and $Q_2\geqslant P^{1-\eps}/(Q_1T)$, it follows that
\[
Q_2^{-11}\ll\min\Bigl\{1,\Bigl(\frac{Q_1T}{P^{1-\eps}}\Bigr)^{11}\Bigr\}\leqslant\Bigl(\frac{Q_1T}{P^{1-\eps}}\Bigr)^{47/6}.
\]
Consequently, the second expression is
\begin{align*}
&\ll P^{n-6-\frac{47}6(1-\eps)}Q_1^{-4/3}T^3(Q_1T)^{47/6}\\
&=P^{n-6-\frac{47}6(1-\eps)}\bigl(Q_1^{3/2}T^{5/2}\bigr)^{13/3}\\
&\ll P^{n-6-\frac{47}6(1-\eps)+\frac{13}3(2+\eta_0)}=P^{n-5-\frac16+\frac{13}3\eta_0+\frac{47}6\eps}.
\end{align*}
This completes the proof.
\end{proof}

\begin{proposition}\label{prop:delta}
Let $n\geqslant28$. Then $N_\delta\ll P^{n-5-1/43+\eps}$.
\end{proposition}

\begin{proof}
By the discussion at the beginning of \S\ref{ss:blocks}, it suffices to show that each of $\cE_{\mathrm{res}}$, $\cE_{\mathrm{non}}$ and $\cE_{\mathrm{tail}}$ is $O(P^{n-5-1/43+\eps})$, uniformly over the dyadic blocks satisfying~\eqref{eq:block}. We apply Lemmas~\ref{lem:LPa}--\ref{lem:LPe} with $\eta_0=1/43$.

Since $T\geqslant1$, the three terms in the bound for $\cE_{\mathrm{res}}$ in Proposition~\ref{prop:res} are bounded by the expressions occurring in Lemmas~\ref{lem:LPa}, \ref{lem:LPb} and~\ref{lem:LPc}, respectively. Similarly, the three terms of $\cE_\alpha$ in Proposition~\ref{prop:non} are estimated by Lemmas~\ref{lem:LPa}, \ref{lem:LPb} and~\ref{lem:LPd}, while the two terms of $\cE_\beta$ are estimated by Lemma~\ref{lem:LPe}. The smallest saving in the resulting bounds is
\[
\frac16-\frac{37}6\eta_0=\frac1{43},
\]
the savings in the other five estimates being strictly larger. We therefore obtain
\[
\cE_{\mathrm{res}}+\cE_{\mathrm{non}}\ll P^{n-5-1/43+\eps}.
\]

It remains to estimate $\cE_{\mathrm{tail}}$. By Proposition~\ref{prop:tail}, this contribution is negligible unless $T<P^\eps$. In this case, provided that $\eps<\delta_1$, it follows from~\eqref{eq:block} that $Q_1>\tfrac12P^{\delta_1}$ for sufficiently large $P$. The first two terms in the bound of Proposition~\ref{prop:tail} are covered by Lemmas~\ref{lem:LPa} and~\ref{lem:LPb} with $T=1$ (this is permissible, since $Q_1^{n/8-2}\leqslant Z<P^{2+\eta_0}$), while the third is
\[
\ll P^{n-5+\eps}Q_1^{\frac73-\frac n6}\ll P^{n-5+\eps-(n/6-7/3)\delta_1}\leqslant P^{n-5-7/120+\eps},
\]
since $n\geqslant28$ and $\delta_1=1/40$. As $7/120>1/43$, this establishes the required bound for $\cE_{\mathrm{tail}}$. Summing over the $O((\log P)^2)$ dyadic blocks and rescaling $\eps$ completes the proof.
\end{proof}

\section{Proof of the theorems}\label{sec:proofs}

It remains to establish the positivity of the singular series and to deduce Theorems~\ref{thm:HP} and~\ref{thm:asymp} from the preceding estimates. Throughout this section we assume that $n\geqslant28$. Recall that $d_n\neq0$ throughout \S\S\ref{sec:prelim}--\ref{sec:proofs}. The case $d_n=0$ is treated in \S\ref{sec:sing}.

\subsection{The singular series}
For a prime $p$ and $k\geqslant0$ we put
\[
\lambda(p^k)=\#\bigl\{\bx\bmod p^k:\ C(\bx)\equiv Q(\bx)\equiv0\pmod{p^k}\bigr\}.
\]

\begin{lemma}\label{lem:local}
For every prime $p$ there is $\bx\in\QQ_p^n\setminus\{\bzero\}$ with $C(\bx)=Q(\bx)=0$.
\end{lemma}

\begin{proof}
We argue as in~\cite{BDHB}. Recall that every quadratic form over $\QQ_p$ in at least five variables is isotropic~\cite[Chapter~IV, Theorem~6]{Ser}. Since $Q$ is non-singular, we may split off a hyperbolic plane, leaving a non-singular quadratic form in $n-2$ variables. Repeating this process, we see that $Q$ is equivalent over $\QQ_p$ to an orthogonal sum of hyperbolic planes and a form in at most four variables. In particular, since $n\geqslant28$, there are at least twelve hyperbolic planes.

Let $\mathbf e_1,\dots,\mathbf e_{12}$ be non-zero isotropic vectors, one from each of twelve mutually orthogonal hyperbolic planes. Writing $\langle\bx,\by\rangle=Q(\bx+\by)-Q(\bx)-Q(\by)$ for the bilinear form associated to $Q$, we have
\begin{equation}\label{eq:isotropic}
Q(\mathbf e_i)=0\quad(1\leqslant i\leqslant12),\qquad \langle\mathbf e_i,\mathbf e_j\rangle=0\quad(i\neq j).
\end{equation}
The vectors $\mathbf e_1,\dots,\mathbf e_{12}$ are linearly independent, and~\eqref{eq:isotropic} shows that $Q$ vanishes identically on their span $W$. By the theorem of Lewis~\cite{Lew}, every cubic form over $\QQ_p$ in at least ten variables has a non-trivial zero. Applying this result to the restriction of $C$ to the twelve-dimensional subspace $W$, we obtain a non-zero vector $\bx\in W$ with $C(\bx)=Q(\bx)=0$.
\end{proof}

\begin{lemma}\label{lem:series}
The function $A(q)$ is multiplicative, and
\[
\fS=\prod_p\sigma_p,\qquad \sigma_p=\sum_{k=0}^\infty A(p^k)=\lim_{k\to\infty}p^{-k(n-2)}\lambda(p^k),
\]
where the product converges absolutely. Moreover, $\fS>0$.
\end{lemma}

\begin{proof}
Let $q=q'q''$ with $(q',q'')=1$, and for $\ba=(a_3,a_2)$ modulo $q$ put
\[
\ba'=(q''^2a_3,q''a_2)\bmod q',\qquad \ba''=(q'^2a_3,q'a_2)\bmod q''.
\]
By the Chinese remainder theorem, the correspondence $\ba\mapsto(\ba',\ba'')$ is a bijection between pairs modulo $q$ satisfying $\gcd(q,a_3,a_2)=1$ and pairs modulo $q'$ and $q''$ satisfying $\gcd(q',a_3',a_2')=\gcd(q'',a_3'',a_2'')=1$. Thus, on summing the identity
\[
S(\ba,q;\bzero)=S(\ba',q';\bzero)S(\ba'',q'';\bzero)
\]
from~\eqref{eq:BDHBmult} over $\ba$ and recalling the definition~\eqref{eq:SJdef} of $A(q)$, we obtain
\begin{equation}\label{eq:Amult}
A(q'q'')=A(q')A(q'')\qquad\text{for }(q',q'')=1.
\end{equation}
Moreover, Lemma~\ref{lem:SJ}(i) gives
\begin{equation}\label{eq:Aabs}
\sum_{q=1}^\infty|A(q)|<\infty.
\end{equation}
It follows from~\eqref{eq:Amult} and~\eqref{eq:Aabs} that
\[
\fS=\prod_p\sigma_p,\qquad \sigma_p=\sum_{k=0}^\infty A(p^k).
\]
The Euler product converges absolutely, since
\begin{equation}\label{eq:sigconv}
\sum_p|\sigma_p-1|\leqslant\sum_p\sum_{k\geqslant1}|A(p^k)|\leqslant\sum_{q>1}|A(q)|<\infty.
\end{equation}

We next express $\sigma_p$ in terms of the number of solutions modulo powers of $p$. By orthogonality of characters,
\[
\lambda(p^k)=p^{-2k}\sum_{\ba\bmod p^k}\sum_{\bx\bmod p^k}e_{p^k}\bigl(a_3C(\bx)+a_2Q(\bx)\bigr).
\]
We write $\ba=p^{k-j}\bb$, where $0\leqslant j\leqslant k$ and $\bb=(b_3,b_2)$ runs over pairs modulo $p^j$ with $\gcd(p^j,b_3,b_2)=1$. The corresponding exponential sum over $\bx$ depends only on $\bx$ modulo $p^j$, and hence is equal to $p^{(k-j)n}S(\bb,p^j;\bzero)$. Therefore
\begin{equation}\label{eq:lamA}
\lambda(p^k)=p^{-2k}\sum_{j=0}^kp^{(k-j)n}p^{jn}A(p^j)=p^{k(n-2)}\sum_{j=0}^kA(p^j).
\end{equation}
Dividing by $p^{k(n-2)}$ and letting $k\to\infty$, we obtain
\[
\sigma_p=\lim_{k\to\infty}p^{-k(n-2)}\lambda(p^k).
\]
In particular, $\sigma_p\geqslant0$.

In view of~\eqref{eq:sigconv}, the positivity of $\fS$ follows once we show that $\sigma_p>0$ for every prime $p$. Fix a prime $p$. By Lemma~\ref{lem:local} and the homogeneity of $C$ and $Q$, there is a primitive vector $\bx_0\in\ZZ_p^n$ with $C(\bx_0)=Q(\bx_0)=0$. Since $X$ is non-singular, the vectors $\nabla C(\bx_0)$ and $\nabla Q(\bx_0)$ are linearly independent. Thus there are indices $i<j$ for which the minor
\[
M(\bx)=\partial_iC(\bx)\partial_jQ(\bx)-\partial_jC(\bx)\partial_iQ(\bx)
\]
satisfies $M(\bx_0)\neq0$. Write $\mu=v_p(M(\bx_0))$.

Let $k>2\mu$ and choose the coordinates $y_l\in\ZZ_p$, for $l\neq i,j$, subject to the conditions $y_l\equiv x_{0,l}\pmod{p^{2\mu+1}}$. Taking $y_i=x_{0,i}$ and $y_j=x_{0,j}$, we have
\[
C(\by)\equiv Q(\by)\equiv0\pmod{p^{2\mu+1}},\qquad v_p(M(\by))=\mu.
\]
We use Hensel's lemma in the following form. Let $F_1,F_2\in\ZZ_p[X,Y]$, let $(a,b)\in\ZZ_p^2$ be such that the Jacobian determinant $\partial_XF_1\,\partial_YF_2-\partial_YF_1\,\partial_XF_2$ has valuation $\mu$ at $(a,b)$, and let $k_0\geqslant2\mu+1$ be such that $F_1(a,b)\equiv F_2(a,b)\equiv0\pmod{p^{k_0}}$. Then there is $(a^*,b^*)\in\ZZ_p^2$ with $F_1(a^*,b^*)=F_2(a^*,b^*)=0$ and $(a^*,b^*)\equiv(a,b)\pmod{p^{k_0-\mu}}$. Applying this with $k_0=2\mu+1$ to the equations $C=Q=0$ in the two variables $x_i$ and $x_j$, we obtain a solution $\bx\in\ZZ_p^n$ with
\[
C(\bx)=Q(\bx)=0,\qquad x_l=y_l\quad(l\neq i,j).
\]
There are $p^{(k-2\mu-1)(n-2)}$ admissible choices for the coordinates $(y_l)_{l\neq i,j}$ modulo $p^k$, and distinct choices give distinct solutions modulo $p^k$. Consequently,
\begin{equation}\label{eq:lamlower}
\lambda(p^k)\geqslant p^{(k-2\mu-1)(n-2)}\qquad\text{for all }k>2\mu.
\end{equation}
It follows that
\[
\sigma_p=\lim_{k\to\infty}p^{-k(n-2)}\lambda(p^k)\geqslant p^{-(2\mu+1)(n-2)}>0.
\]
This completes the proof.
\end{proof}

\subsection{Proof of Theorem~\ref{thm:asymp}}
We are now in a position to complete the proof of Theorem~\ref{thm:asymp} in the case $d_n\neq0$. Recall from~\eqref{eq:split} that
\[
N_w(P)=N_\infty+N_{\fM}+N_W+N_\delta.
\]
By~\eqref{eq:Ninfty} and Propositions~\ref{prop:weyl}, \ref{prop:major} and~\ref{prop:delta}, we have
\begin{align*}
N_\infty&\ll_N P^{-N},\\
N_W&\ll P^{n-5-1/43+\eps},\\
N_{\fM}&=\fS\fJ P^{n-5}+O\bigl(P^{n-5-1/40}\bigr),\\
N_\delta&\ll P^{n-5-1/43+\eps}.
\end{align*}
Combining these estimates, we obtain
\[
N_w(P)=\fS\fJ P^{n-5}+O_\eps\bigl(P^{n-5-1/43+\eps}\bigr).
\]
Finally, $\fJ>0$ by Lemma~\ref{lem:SJ}(ii), and $\fS>0$ by Lemma~\ref{lem:series}. This establishes Theorem~\ref{thm:asymp} for $d_n\neq0$.

\subsection{Proof of Theorem~\ref{thm:HP}}
The necessity of the condition $X(\RR)\neq\emptyset$ is clear. For the converse, suppose that $X(\RR)\neq\emptyset$. By the discussion in \S\ref{sec:prelim} and Remark~\ref{rem:diagonal}, we may assume, after a linear change of variables over $\QQ$, that $X$ is given by $C=Q=0$, with $C$ and $Q$ as in~\eqref{eq:normal}.

Theorem~\ref{thm:asymp}, established above for $d_n\neq0$ and in \S\ref{sec:sing} for $d_n=0$, gives
\[
N_w(P)=\fS\fJ P^{n-5}\bigl(1+O(P^{-1/86})\bigr),
\]
on taking $\eps=1/86$. Since $\fS\fJ>0$, we have $N_w(P)>0$ for sufficiently large $P$. Hence there is $\bx\in\ZZ^n$ with $C(\bx)=Q(\bx)=0$ and $w(\bx/P)>0$. By (U1), the support of $w$ is bounded away from the origin, so that $\bx\neq\bzero$. Thus $\bx$ represents a point of $X(\QQ)$, as required.

\section{Quadratic forms of rank \texorpdfstring{$n-1$}{n-1}}\label{sec:sing}

In this section we complete the proofs of Theorems~\ref{thm:asymp} and~\ref{thm:HP} by treating the case $d_n=0$. Thus
\[
Q(\bx)=\sum_{i=1}^{n-1}d_ix_i^2,\qquad d_1\cdots d_{n-1}\neq0.
\]
We write $\bx=(\bx',x_n)$ with $\bx'=(x_1,\dots,x_{n-1})$, and similarly for other vectors. Throughout this section we put $D=d_1\cdots d_{n-1}$ and $\Delta=2D$, and define $q^\flat$, $q^\sharp$, $\cf(q)$ and $\kappa(q)$ as in \S1 with this choice of $\Delta$. We retain the parameters $\eta_0$, $\delta_1$ and $\delta_2$ and the dissection introduced in \S\ref{sec:dissection}, and assume that $n\geqslant28$.

Much of the preceding argument carries over without change. In particular, Lemmas~\ref{lem:delta}--\ref{lem:ibp}, the bound~\eqref{eq:Jtriv}, and Lemmas~\ref{lem:Jii}, \ref{lem:Jiii} and~\ref{lem:Jiv} remain valid. The results of~\cite{BDHB} quoted in~\eqref{eq:BDHBmult} and Lemmas~\ref{lem:BDHBii}--\ref{lem:BDHBiv} require only that $d_1\cdots d_{n-1}\neq0$, so that Corollary~\ref{cor:BDHB} also holds in the present setting. The same is true of Lemmas~\ref{lem:multi} and~\ref{lem:multii}, all the results of \S\ref{sec:dissection}, and Lemmas~\ref{lem:SJ} and~\ref{lem:nested}. We shall use these results freely. The main changes concern the estimation of the oscillatory integrals when the quadratic phase dominates, and the arithmetic mean value estimate for $S_{q_1,q_2}(\bm)$. The loss arising from the rank of $Q$ will be compensated for by a restriction on the support of these sums.

\subsection{The weight function and the integrals}
Let $\mathbf e_n=(0,\dots,0,1)$. Since $Q(\mathbf e_n)=0$ and $\nabla Q(\mathbf e_n)=\bzero$, the non-singularity of $X$ implies that $C(\mathbf e_n)\neq0$. In particular, $\bz_0'\neq\bzero$. In the construction of the weight function in \S\ref{ss:weight}, we may therefore choose $\rho_0$ sufficiently small that, in addition to (U1)--(U3), we have $|\bz'|\geqslant|\bz_0'|/2$ for $\bz\in\cU$. Thus there are constants $0<\kappa_1\leqslant\kappa_2$ such that
\[
\kappa_1\leqslant|(d_iz_i)_{i<n}|\leqslant\kappa_2
\]
for all $\bz\in\cU$.

\begin{lemma}\label{lem:Jsing}
There are constants $K_0\geqslant1$ and $0<c_1<c_2$, depending only on $C$, $Q$ and $\cU$, with the following property. Suppose that $|\gamma_2|\geqslant K_0(1+|\gamma_3|)$. If $|\bu|<c_1|\gamma_2|$ or $|\bu|>c_2|\gamma_2|$, then
\[
J(\bgam;\bu)\ll_N(|\gamma_2|+|\bu|)^{-N}.
\]
Moreover, for all $\bu$ and every $P\geqslant1$, we have
\[
J(\bgam;\bu)\ll_{N,\eps}P^{-N}+P^\eps|\gamma_2|^{-(n-1)/2}.
\]
\end{lemma}

\begin{proof}
We have
\[
\nabla f_{\bgam}(\bz)=2\gamma_2(d_1z_1,\dots,d_{n-1}z_{n-1},0)+\gamma_3\nabla C(\bz).
\]
Let $M$ and $L$ be as in the proof of Lemma~\ref{lem:Jv}, and take $K_0=\max\{1,M/\kappa_1,L\}$. For $|\gamma_2|\geqslant K_0(1+|\gamma_3|)$ we have
\[
\kappa_1|\gamma_2|\leqslant|\nabla f_{\bgam}(\bz)|\leqslant3\kappa_2|\gamma_2|
\]
throughout $\cU$. The first assertion therefore follows exactly as in the proof of Lemma~\ref{lem:Jv}, with $c_1=\kappa_1/2$ and $c_2=6\kappa_2$.

For the second assertion, suppose that $\bz,\bw\in\cU$ have the same last coordinate. Since $|d_i|\geqslant1$ for $i<n$ and $|\gamma_3|L\leqslant|\gamma_2|$, we have
\[
|\nabla f_{\bgam}(\bz)-\nabla f_{\bgam}(\bw)|\geqslant(2|\gamma_2|-L|\gamma_3|)|\bz-\bw|\geqslant|\gamma_2||\bz-\bw|.
\]
Put $\rho=P^\eps\|\bgam\|^{1/2}$. For each fixed $z_n$, the set of $\bz'\in\RR^{n-1}$ for which $\bz=(\bz',z_n)\in\cU$ and $|\nabla f_{\bgam}(\bz)-\bu|\leqslant\rho$ has diameter at most
\[
\frac{2\rho}{|\gamma_2|}\ll P^\eps|\gamma_2|^{-1/2}.
\]
Integrating over the bounded range of $z_n$, we deduce that
\[
\meas\{\bz\in\cU:|\nabla f_{\bgam}(\bz)-\bu|\leqslant\rho\}\ll P^{(n-1)\eps}|\gamma_2|^{-(n-1)/2}.
\]
The lemma now follows from Lemma~\ref{lem:Jiv}, upon rescaling $\eps$.
\end{proof}

Using Lemma~\ref{lem:Jsing} in place of Lemma~\ref{lem:Jv}, we see that Lemmas~\ref{lem:Ii} and~\ref{lem:Iii} remain valid, while Lemma~\ref{lem:Iiii} holds with $|\bu|^{3/2-n/2}$ in place of $|\bu|^{1-n/2}$ in the second term on the right-hand side.

\subsection{Exponential sums}
The following observation is crucial to the estimation of the sums $S_{q_1,q_2}(\bm)$.

\begin{lemma}\label{lem:supp}
Let $q_1,q_2\in\NN$ and $\bm\in\ZZ^n$. Then $S_{q_1,q_2}(\bm)=0$ unless $q_2\mid m_n$.
\end{lemma}

\begin{proof}
In~\eqref{eq:Snest} we make the change of variables $\bk\mapsto\bk+q_1\mathbf e_n$. Since $Q$ is independent of $x_n$, this leaves $Q(\bk)$ unchanged. Moreover, $C(\bk+q_1\mathbf e_n)\equiv C(\bk)\pmod{q_1}$. Thus the only change in the summand is the introduction of the factor $e_{q_2}(m_n)$, and we obtain
\[
S_{q_1,q_2}(\bm)=e_{q_2}(m_n)S_{q_1,q_2}(\bm).
\]
The lemma follows.
\end{proof}

\begin{lemma}\label{lem:e}
For all $e\in\NN$ and $\bm\in\ZZ^n$ we have
\[
|S_{1,e}(\bm)|\leqslant(2^{n-1}|D|)^{1/2}e^{(n+3)/2}.
\]
\end{lemma}

\begin{proof}
Writing $G(u,v)=\sum_{k\bmod e}e_e(uk^2+vk)$, we have
\[
S_{1,e}(\bm)=\sumstar_{a\bmod e}\Bigl(\prod_{i=1}^{n-1}G(ad_i,m_i)\Bigr)\sum_{k\bmod e}e_e(km_n).
\]
As in the proof of Lemma~\ref{lem:gauss}, the Gauss sums satisfy $|G(u,v)|^2\leqslant e(2u,e)$. Since $(a,e)=1$, it follows that
\[
\prod_{i=1}^{n-1}|G(ad_i,m_i)|\leqslant(2^{n-1}|D|)^{1/2}e^{(n-1)/2}.
\]
Estimating the sum over $k$ and the sum over $a$ trivially gives the desired bound.
\end{proof}

For the part of $q_2$ supported on the prime divisors of $q_1$, we shall need the following variant of Corollary~\ref{cor:BDHB}, in which one of the coordinates of $\bm$ is fixed.

\begin{lemma}\label{lem:slab}
Let $q\in\NN$ and $\ba\in\ZZ^2$ with $\gcd(q,a_3,a_2)=1$. Let $\bm_0'\in\RR^{n-1}$, $m_n\in\ZZ$ and $V\geqslant1$. Then
\[
\sum_{\substack{\bm'\in\ZZ^{n-1}\\ |\bm'-\bm_0'|\leqslant V}}|S(\ba,q;(\bm',m_n))|\ll q^{n/2+\eps}\bigl(q^{(0)}\bigr)^{1/2}\Bigl(V^{n-1}\bigl(q^{(2)}\bigr)^{1/3}+\bigl(q^{(2)}\bigr)^{n/3}\Bigr).
\]
\end{lemma}

\begin{proof}
As in the proof of Corollary~\ref{cor:BDHB}, it follows from~\eqref{eq:BDHBmult} and Lemmas~\ref{lem:BDHBii} and~\ref{lem:BDHBiii} that it suffices to treat cube-full moduli $q$ with $\gcd(q,a_3)\leqslant C_\Delta$. Put $U=\min\{V,q^{1/3}\}$. The ball $|\bm'-\bm_0'|\leqslant V$ can be covered by $O((V/U)^{n-1})$ balls of radius $U$. Applying Lemma~\ref{lem:BDHBiv} to each of these, with the last coordinate fixed at $m_n$, we obtain
\[
\sum_{|\bm'-\bm_0'|\leqslant V}|S(\ba,q;(\bm',m_n))|\ll q^{n/2+\eps}\Bigl(\frac VU\Bigr)^{n-1}(U^n+q^{n/3}).
\]
If $V\geqslant q^{1/3}$, this is $O(q^{n/2+\eps}V^{n-1}q^{1/3})$, while if $V<q^{1/3}$, it is $O(q^{n/2+\eps}q^{n/3})$. This completes the proof.
\end{proof}

In the next two lemmas we suppose that $q_1,\varrho_2\in\NN$ and that every prime divisor of $\varrho_2$ divides $q_1$. Let $\mathcal A$ be the set of primes $p\mid q_1$ for which $v_p(\varrho_2)\geqslant1+\nu_p$, and put
\begin{equation}\label{eq:w0w2}
w_0=\prod_{p\in\mathcal A}p^{v_p(q_1\varrho_2)},\qquad w_2=\prod_{\substack{p\notin\mathcal A\\ v_p(q_1\varrho_2)\geqslant3}}p^{v_p(q_1\varrho_2)}.
\end{equation}

\begin{lemma}\label{lem:rhoi}
For all $\bm_0'\in\RR^{n-1}$, $m_n\in\ZZ$ and $V\geqslant1$, we have
\[
\sum_{|\bm'-\bm_0'|\leqslant V}|S_{q_1,\varrho_2}(\bm',m_n)|\ll(q_1\varrho_2)^{n/2+1+\eps}w_0^{1/2}\bigl(V^{n-1}w_2^{1/3}+w_2^{n/3}\bigr).
\]
\end{lemma}

\begin{proof}
Put $q=q_1\varrho_2$. By Lemma~\ref{lem:multii}, we have
\[
|S_{q_1,\varrho_2}(\bm)|\leqslant q_1^{-1}\sum_{b\bmod q_1}\ \sumstar_{a_1\bmod q_1}\ \sumstar_{a_2\bmod\varrho_2}|S((a_1\varrho_2,a_2+b\varrho_2),q;\bm)|.
\]
For each triple $(b,a_1,a_2)$ occurring here, we have $\gcd(q,a_1\varrho_2,a_2+b\varrho_2)=1$. Moreover, since every prime divisor of $q$ divides $q_1$ and $(a_1,q_1)=1$, we have $v_p(a_1\varrho_2)=v_p(\varrho_2)$ for all $p\mid q$. Hence the factorisation $q=q^{(0)}q^{(1)}q^{(2)}$ attached to $\ba=(a_1\varrho_2,a_2+b\varrho_2)$ satisfies $q^{(0)}=w_0$ and $q^{(2)}=w_2$. The result now follows from Lemma~\ref{lem:slab}, on noting that there are at most $q_1^2\varrho_2$ triples $(b,a_1,a_2)$.
\end{proof}

\begin{lemma}\label{lem:rhoii}
Let $q_1\in\NN$, and let $w_0$ and $w_2$ be as in~\eqref{eq:w0w2}. Then
\[
\sum_{\varrho_2}\varrho_2^{-3/2}w_0^{1/2}w_2^{1/3}\ll q_1^\eps\kappa(q_1)^{1/2},\qquad \sum_{\varrho_2}\varrho_2^{-3/2}w_0^{1/2}w_2^{n/3}\ll q_1^\eps\kappa(q_1)^{n/3},
\]
where both sums are over integers $\varrho_2$ whose prime divisors divide $q_1$.
\end{lemma}

\begin{proof}
For $j\in\{1/3,n/3\}$, the sum of $\varrho_2^{-3/2}w_0^{1/2}w_2^j$ factors into a product of local sums over the primes dividing $q_1$. Let $r=v_p(q_1)\geqslant1$ and $s=v_p(\varrho_2)$. By~\eqref{eq:w0w2}, the local factor corresponding to $s$ is
\[
\begin{cases}
p^{r/2-s},&s>\nu_p,\\
p^{-3s/2+(r+s)j},&s\leqslant\nu_p,\ r+s\geqslant3,\\
p^{-3s/2},&s\leqslant\nu_p,\ r+s<3.
\end{cases}
\]
If $p\nmid\Delta$ and $r\leqslant2$, then $\nu_p=0$ and the local sum is at most
\[
1+\sum_{s\geqslant1}p^{1-s}\leqslant3.
\]
Otherwise, $p^r$ is the exact power of $p$ dividing $\kappa(q_1)$, and the local sum is
\[
\leqslant(\nu_p+1)p^{\nu_pj}p^{rj}+\sum_{s>\nu_p}p^{r/2-s}\leqslant c_p p^{r\max\{j,1/2\}},
\]
where we may take $c_p=3$ for $p\nmid\Delta$, and where $c_p$ depends only on $p$, $Q$ and $n$ for $p\mid\Delta$. Multiplying these estimates over $p\mid q_1$ and using $3^{\omega(q_1)}\ll q_1^\eps$, we obtain the two asserted bounds.
\end{proof}

\begin{proposition}\label{prop:meansing}
Let $Q_1,Q_2\geqslant1/2$ and $V\geqslant1$, and for all $q_1,q_2$ let $\bm_0(q_1,q_2)\in\RR^n$. Then
\begin{multline*}
\sum_{Q_1<q_1\leqslant2Q_1}\ \sum_{Q_2<q_2\leqslant2Q_2}\ \sum_{\substack{\bm\in\ZZ^n\\ |\bm-\bm_0(q_1,q_2)|\leqslant V}}|S_{q_1,q_2}(\bm)|\\
\ll(Q_1Q_2)^{n/2+\eps}Q_1^2Q_2^{3/2}(Q_2+V)\bigl\{V^{n-1}+Q_1^{n/3-2/3}\bigr\}.
\end{multline*}
\end{proposition}

Note that, unlike in Proposition~\ref{prop:mean}, the centres $\bm_0(q_1,q_2)$ are allowed to depend on both moduli. This will be useful in the estimation of the oscillatory integrals.

\begin{proof}
Fix $q_1\in(Q_1,2Q_1]$ and $q_2\in(Q_2,2Q_2]$, and write $\bm_0=\bm_0(q_1,q_2)$. Put
\[
\varrho_2=\prod_{p\mid q_1}p^{v_p(q_2)},\qquad e=\frac{q_2}{\varrho_2}.
\]
Since $(e,q_1\varrho_2)=1$, Lemma~\ref{lem:multi} gives $S_{q_1,q_2}(\bm)=S_{q_1,\varrho_2}(\bm)S_{1,e}(\bm)$. By Lemma~\ref{lem:supp}, only the vectors $\bm$ with $q_2\mid m_n$ contribute. There are $O(1+V/Q_2)$ such values of $m_n$ satisfying $|m_n-m_{0,n}|\leqslant V$. Applying Lemmas~\ref{lem:e} and~\ref{lem:rhoi} for each of these, we obtain
\[
\sum_{|\bm-\bm_0|\leqslant V}|S_{q_1,q_2}(\bm)|\ll\Bigl(1+\frac V{Q_2}\Bigr)e^{(n+3)/2}(q_1\varrho_2)^{n/2+1+\eps}w_0^{1/2}\bigl(V^{n-1}w_2^{1/3}+w_2^{n/3}\bigr).
\]
We now sum over $q_2$. For fixed $q_1$ and $\varrho_2$, the sum over $e$ is bounded by
\[
\sum_{e\leqslant2Q_2/\varrho_2}e^{(n+3)/2}\ll(Q_2/\varrho_2)^{(n+5)/2}.
\]
It follows from Lemma~\ref{lem:rhoii} that
\begin{multline*}
\sum_{Q_2<q_2\leqslant2Q_2}\ \sum_{|\bm-\bm_0(q_1,q_2)|\leqslant V}|S_{q_1,q_2}(\bm)|\\
\ll(Q_1Q_2)^\eps q_1^{n/2+1}Q_2^{(n+3)/2}(Q_2+V)\bigl\{\kappa(q_1)^{1/2}V^{n-1}+\kappa(q_1)^{n/3}\bigr\}.
\end{multline*}
It remains to sum over $q_1$. As in the proof of Proposition~\ref{prop:mean}, the number of integers $q_1\leqslant2Q_1$ with $q_1^\flat=b$ and $\cf(q_1^\sharp)=\gamma$ is at most $2Q_1/(b\gamma)$, and for these integers we have $\kappa(q_1)=b\gamma$. Thus
\[
\sum_{q_1}\kappa(q_1)^{1/2}\ll Q_1\sum_bb^{-1/2}\sum_\gamma\gamma^{-1/2}\ll Q_1,
\]
where $b$ runs over the integers supported on the prime divisors of $\Delta$ and $\gamma$ over the cube-full integers. Similarly, using the fact that there are $O(X^{1/3})$ cube-full integers up to $X$, we obtain
\[
\sum_{q_1}\kappa(q_1)^{n/3}\ll Q_1\sum_b b^{n/3-1}\sum_{\gamma\leqslant2Q_1/b}\gamma^{n/3-1}\ll Q_1^{n/3+1/3}\sum_b b^{-1/3}\ll Q_1^{n/3+1/3}.
\]
Combining these estimates completes the proof.
\end{proof}

\subsection{The major arcs}

\begin{lemma}\label{lem:majorsing}
The statements of Lemma~\ref{lem:majorS} hold with the error term $O(P^{(n+1)/2+8n\delta_1})$ and with the bound
\[
S^*(a_1,q_1;a_2,q_2)\ll q_1^{2n}q_2^{(n+1)/2}.
\]
Moreover, Proposition~\ref{prop:major} holds.
\end{lemma}

\begin{proof}
We use the notation of the proof of Lemma~\ref{lem:majorS}. On writing $\bk=\bk_1+q_1\bl$, the sum over $\bl$ splits into $n$ one-dimensional sums. Those corresponding to $i<n$ are estimated as before, while the sum corresponding to $i=n$ has modulus at most $q_2$. Consequently,
\[
S((a_1q_2,a_2q_1),q;\bm)\ll q_1^{2n}q_2^{(n+1)/2}
\]
uniformly in $\bm$. In particular, this establishes the asserted bound for $S^*$. To estimate the error arising from Poisson summation, it suffices to show that
\[
L^nq_1^{2n}q_2^{(n+1)/2}\sum_{\bm\neq\bzero}|J(\bgam;L\bm)|\ll P^{(n+1)/2+8n\delta_1}.
\]
Let $K_0$ now denote the constant in Lemma~\ref{lem:Jsing}. If $|t_2|<K_0(1+|t|)$, then $\|\bgam\|\ll P^{\delta_1}$, and the argument in the proof of Lemma~\ref{lem:majorS} gives
\[
\sum_{\bm\neq\bzero}|J(\bgam;L\bm)|\ll\Bigl(\frac{\|\bgam\|}{L}\Bigr)^n.
\]
Hence the contribution from this range is
\[
\ll q_1^{2n}q_2^{(n+1)/2}\|\bgam\|^n\ll P^{(n+1)/2+3n\delta_1}.
\]
Suppose now that $|t_2|\geqslant K_0(1+|t|)$. Applying Lemma~\ref{lem:Jsing} and summing over $\bm$ as in the proof of Lemma~\ref{lem:majorS}, we obtain
\[
\sum_{\bm\neq\bzero}|J(\bgam;L\bm)|\ll P^\eps L^{-n}|t_2|^{(n+1)/2}.
\]
Since $q_2|t_2|\leqslant P$, the contribution from this range is
\[
\ll P^\eps q_1^{2n}(q_2|t_2|)^{(n+1)/2}\ll P^{(n+1)/2+2n\delta_1+\eps}.
\]
This proves the first assertion of the lemma.

We now follow the proof of Proposition~\ref{prop:major}. The arcs corresponding to $q_2>P^{\delta_2}$ contribute
\[
\ll P^{n-2}q_1^n\sum_{q_2>P^{\delta_2}}q_2^{(3-n)/2}\ll P^{n-2+n\delta_1-(n-5)\delta_2/2}.
\]
Thus the total contribution from the error terms is
\begin{align*}
&\ll P^{3\delta_1-3}\bigl(P^{n-2+n\delta_1-(n-5)\delta_2/2}+P^{(n+1)/2+8n\delta_1}\bigr)\\
&=P^{n-5-(n-13)/40}+P^{n-5-(12n-103)/40}\\
&\ll P^{n-5-3/8},
\end{align*}
where we have used $\delta_1=1/40$, $\delta_2=1/10$ and $n\geqslant28$. The rest of the proof of Proposition~\ref{prop:major} is unchanged. In particular, by Lemma~\ref{lem:SJ}(i), the sum over $q_1,q_2,a_1,a_2$ in~\eqref{eq:NMmain} is $\fS+O(P^{-7\delta_1/6+\eps})$. The lemma follows.
\end{proof}

\subsection{The nested \texorpdfstring{$\delta$}{delta}-symbol}
Lemma~\ref{lem:nested} and the bound~\eqref{eq:Ndelta} remain valid in the present setting. We define the blocks $\mathcal B(Q_1,T)$ and the quantities $\cE_{\mathrm{res}}$, $\cE_{\mathrm{non}}$ and $\cE_{\mathrm{tail}}$ as in \S\ref{sec:delta}, except that $|\bu|^{1-n/2}$ is replaced by $|\bu|^{3/2-n/2}$ in~\eqref{eq:Eres}. By the observation following Lemma~\ref{lem:Jsing}, the contribution from $\mathcal B(Q_1,T)$ to the right-hand side of~\eqref{eq:Ndelta} is again
\[
\ll\cE_{\mathrm{res}}+\cE_{\mathrm{non}}+\cE_{\mathrm{tail}}+P^{-N}.
\]
The following three propositions are the analogues of Propositions~\ref{prop:res}, \ref{prop:non} and~\ref{prop:tail}. In their proofs we retain the notation and conventions introduced before Proposition~\ref{prop:res}, but use Proposition~\ref{prop:meansing} in place of Proposition~\ref{prop:mean}.

\begin{proposition}\label{prop:ressing}
Let $Q_1,T$ satisfy~\eqref{eq:block}. Then
\[
\cE_{\mathrm{res}}\ll P^\eps\Bigl\{P^{\frac n2-\frac72}Q_1^{\frac{n+9}4}T^{\frac{n+7}4}+P^{\frac n2-\frac52}(Q_1T)^{\frac{n+5}4}+P^{\frac{5n}6-\frac83}\Bigr\}.
\]
\end{proposition}

\begin{proof}
We proceed as in the proof of Proposition~\ref{prop:res}, subdividing the range of $\bm$ into dyadic shells $M'<|\bm|\leqslant2M'$, with $M'$ satisfying~\eqref{eq:Mrange}. On each such shell we have
\[
|\bu|^{3/2-n/2}\ll\Bigl(\frac{PM'}{Q_1Q_2}\Bigr)^{3/2-n/2}.
\]
Applying Proposition~\ref{prop:meansing} with $\bm_0=\bzero$ and $V=2M'$, we obtain
\begin{multline*}
\cE_{\mathrm{res}}\ll P^{n-5+\eps}Q_1T\sum_{Q_2,M'}Q_1^{2-\frac n2}Q_2^{\frac32-\frac n2}\Bigl(\frac{PM'}{Q_1Q_2}\Bigr)^{\frac32-\frac n2} (Q_2+M')\bigl\{M'^{n-1}+Q_1^{\frac n3-\frac23}\bigr\}.
\end{multline*}
On collecting the powers, this becomes
\begin{multline*}
\cE_{\mathrm{res}}\ll P^{\frac n2-\frac72+\eps}Q_1T\sum_{Q_2,M'}\Bigl\{Q_1^{\frac12}M'^{\frac n2+\frac32}+Q_1^{\frac12}Q_2M'^{\frac n2+\frac12}\\
+Q_1^{\frac n3-\frac16}Q_2M'^{\frac32-\frac n2}+Q_1^{\frac n3-\frac16}M'^{\frac52-\frac n2}\Bigr\}.
\end{multline*}
Using $M'\leqslant M_0$ and $Q_2\ll R_0$, we see that the first two terms contribute
\begin{align*}
&\ll P^{\frac n2-\frac72+\eps}Q_1^{3/2}T\bigl(M_0^{\frac n2+\frac32}+R_0M_0^{\frac n2+\frac12}\bigr)\\
&\ll P^\eps\Bigl\{P^{\frac n2-\frac72}Q_1^{\frac{n+9}4}T^{\frac{n+7}4}+P^{\frac n2-\frac52}Q_1^{\frac{n+5}4}T^{\frac{n+3}4}\Bigr\}.
\end{align*}
Since $T\geqslant1$, these are bounded by the first two terms in the proposition.

For the last two terms, put $\xi=TQ_1/P$. By~\eqref{eq:Mrange}, we have $M'\gg\max\{1,\xi Q_2\}$. Since $n/2-5/2\geqslant n/3+5/6>1$ for $n\geqslant28$, summing over $M'$ gives
\[
\sum_{M'}\bigl(Q_2M'^{\frac32-\frac n2}+M'^{\frac52-\frac n2}\bigr)\ll(1+Q_2)(\xi Q_2)^{-\frac n3-\frac56}.
\]
Extending the sum over $Q_2$ to all powers of two with $Q_2\geqslant1/2$, we obtain
\[
\sum_{Q_2,M'}\bigl(Q_2M'^{\frac32-\frac n2}+M'^{\frac52-\frac n2}\bigr)\ll\xi^{-\frac n3-\frac56}.
\]
Thus the contribution from the last two terms is
\[
\ll P^{\frac n2-\frac72+\eps}Q_1^{\frac n3+\frac56}T\xi^{-\frac n3-\frac56}=P^{\frac{5n}6-\frac83+\eps}T^{\frac16-\frac n3}\leqslant P^{\frac{5n}6-\frac83+\eps}.
\]
This completes the proof.
\end{proof}

\begin{proposition}\label{prop:nonsing}
Let $Q_1,T$ satisfy~\eqref{eq:block}. Then $\cE_{\mathrm{non}}\ll P^\eps(\cE_\alpha'+\cE_\beta')$, where
\begin{align*}
\cE_\alpha'&=P^{\frac n2-\frac72}Q_1^{\frac{n+9}4}T^{\frac{n+7}4}+P^{\frac n2-\frac52}(Q_1T)^{\frac{n+5}4}+\mathcal D,\\
\mathcal D&=P^{n-5}Q_1^{\frac73-\frac n6}T^{\frac52}\max\Bigl\{1,\frac P{T^{1/2}Q_1}\Bigr\}^{\frac52-\frac n2}\max\Bigl\{1,\frac{T^{1/2}Q_1}P\Bigr\},\\
\cE_\beta'&=P^{n-6}T^3\sup_{Q_2}\Bigl\{Q_1^{4-\frac n2}Q_2^{\frac72-\frac n2}+Q_1^{\frac{10}3-\frac n6}Q_2^{\frac72-\frac n2}\Bigr\},
\end{align*}
the supremum being over $Q_2\geqslant1/2$ with $Q_1Q_2T\geqslant P^{1-\eps}$.
\end{proposition}

\begin{proof}
We begin as in the proof of Proposition~\ref{prop:non}, using Lemma~\ref{lem:Jiv} to obtain~\eqref{eq:measure}. For fixed $\bz$, $t$ and $\tau$, the vectors $\bm$ occurring on the right-hand side of~\eqref{eq:measure} satisfy
\[
\Bigl|\bm-\frac{q_1q_2}{P}\nabla f_{\bgam}(\bz)\Bigr|\leqslant\frac{\rho q_1q_2}{P}\leqslant\frac{4\rho Q_1Q_2}{P},
\]
where $\bgam=(t,\tau\Theta)$ and $\rho=P^\eps\|\bgam\|^{1/2}$. Unlike Proposition~\ref{prop:mean}, Proposition~\ref{prop:meansing} allows the centre of the ball to depend on both $q_1$ and $q_2$. We may therefore apply it directly, without the covering argument used in the proof of Proposition~\ref{prop:non}, taking
\[
\bm_0(q_1,q_2)=\frac{q_1q_2}{P}\nabla f_{\bgam}(\bz),\qquad V=\max\Bigl\{1,\frac{4\rho Q_1Q_2}{P}\Bigr\}.
\]
As before, the existence of a non-zero vector $\bm$ satisfying the above condition implies~\eqref{eq:exist}. Integrating over $\bz$, $\tau$ and $t$, and recalling~\eqref{eq:R0}, we obtain
\begin{multline*}
\cE_{\mathrm{non}}\ll P^{n-5+\eps}Q_1T^2\sum_{Q_2}Q_1^{2-\frac n2}Q_2^{\frac32-\frac n2} (Q_2+V)\bigl\{V^{n-1}+Q_1^{\frac n3-\frac23}\bigr\},
\end{multline*}
where $Q_2\leqslant4R_0$, $Q_1Q_2T\geqslant P^{1-2\eps}$ and $V\asymp\max\{1,P^\eps T^{1/2}Q_1Q_2/P\}$.

Suppose first that $T^{1/2}Q_1Q_2>P$. Then $V\ll P^\eps T^{1/2}Q_1Q_2/P$. Bounding the last display with $T^{5/2}$ in place of $T^2$, which is permissible since $T\geqslant1$, we find that the four terms contribute
\begin{gather*}
P^{-5+\eps}Q_1^{3+\frac n2}T^{\frac52+\frac n2}Q_2^{\frac32+\frac n2},\qquad P^{-4+\eps}Q_1^{2+\frac n2}T^{2+\frac n2}Q_2^{\frac32+\frac n2},\\
P^{n-5+\eps}Q_1^{\frac73-\frac n6}T^{\frac52}Q_2^{\frac52-\frac n2},\qquad P^{n-6+\eps}Q_1^{\frac{10}3-\frac n6}T^3Q_2^{\frac52-\frac n2}.
\end{gather*}
The first two increase with $Q_2$. Using $Q_2\ll R_0=P(Q_1T)^{-1/2}$, we see that their contribution is
\[
\ll P^\eps\Bigl\{P^{\frac n2-\frac72}Q_1^{\frac{n+9}4}T^{\frac{n+7}4}+P^{\frac n2-\frac52}(Q_1T)^{\frac{n+5}4}\Bigr\}.
\]
The last two decrease with $Q_2$ and can be combined as
\[
P^{n-5+\eps}Q_1^{\frac73-\frac n6}T^{\frac52}Q_2^{\frac52-\frac n2}\Bigl(1+\frac{T^{1/2}Q_1}P\Bigr).
\]
Since $Q_2\gg\max\{1,P/(T^{1/2}Q_1)\}$ in the range under consideration, their contribution is $O(P^\eps\mathcal D)$. Thus the terms with $T^{1/2}Q_1Q_2>P$ contribute $O(P^\eps\cE_\alpha')$.

Suppose now that $T^{1/2}Q_1Q_2\leqslant P$. Then $V\ll P^\eps$, and since $Q_2\geqslant1/2$ we have
\[
(Q_2+V)\bigl\{V^{n-1}+Q_1^{\frac n3-\frac23}\bigr\}\ll P^{O(\eps)}Q_2\bigl\{1+Q_1^{\frac n3-\frac23}\bigr\}.
\]
Moreover, by~\eqref{eq:exist}, we have $1\leqslant P^{2\eps}TQ_1Q_2/P$. The contribution from this range is therefore
\[
\ll P^{n-6+\eps}T^3\sum_{Q_2}\Bigl\{Q_1^{4-\frac n2}Q_2^{\frac72-\frac n2}+Q_1^{\frac{10}3-\frac n6}Q_2^{\frac72-\frac n2}\Bigr\}.
\]
As in the proof of Proposition~\ref{prop:non}, we may replace the sum by a supremum and the condition $Q_1Q_2T\geqslant P^{1-2\eps}$ by $Q_1Q_2T\geqslant P^{1-\eps}$, at the cost of a factor $P^{O(\eps)}$. This gives $O(P^\eps\cE_\beta')$ after rescaling $\eps$, and completes the proof.
\end{proof}

\begin{proposition}\label{prop:tailsing}
Let $Q_1,T$ satisfy~\eqref{eq:block}. If $T\geqslant P^\eps$, then $\cE_{\mathrm{tail}}\ll P^{-N}$, upon taking the decay exponent in~\eqref{eq:Etail} sufficiently large. If $T<P^\eps$, then
\[
\cE_{\mathrm{tail}}\ll P^\eps\Bigl\{P^{\frac n2-\frac72}Q_1^{\frac{n+9}4}+P^{\frac n2-\frac52}Q_1^{\frac{n+5}4}+P^{n-5}Q_1^{\frac73-\frac n6}+P^{\frac{5n}6-\frac83}\Bigr\}.
\]
\end{proposition}

\begin{proof}
As in the proof of Proposition~\ref{prop:tail}, the contribution is negligible if $T\geqslant P^\eps$. We may therefore suppose that $T<P^\eps$. Applying Proposition~\ref{prop:meansing} with $\bm_0=\bzero$ and $V=\max\{1,8P^\eps TQ_1Q_2/P\}$, we obtain
\[
\cE_{\mathrm{tail}}\ll P^{n-5+\eps}Q_1^{3-\frac n2}\sum_{Q_2\leqslant4R_0}Q_2^{\frac32-\frac n2}(Q_2+V)\bigl\{V^{n-1}+Q_1^{\frac n3-\frac23}\bigr\}.
\]
Recall that $V\ll P^{2\eps}\max\{1,Q_1Q_2/P\}$ and $R_0\leqslant PQ_1^{-1/2}$. Thus
\[
(Q_2+V)V^{n-1}\ll P^{2n\eps}\Bigl\{1+Q_2+\Bigl(\frac{Q_1Q_2}P\Bigr)^n+Q_2\Bigl(\frac{Q_1Q_2}P\Bigr)^{n-1}\Bigr\}.
\]
It follows that the terms involving $V^{n-1}$ contribute
\begin{multline*}
\ll P^\eps\sum_{Q_2\leqslant4R_0}\Bigl\{P^{n-5}Q_1^{3-\frac n2}Q_2^{\frac32-\frac n2}(1+Q_2)
+P^{-5}Q_1^{3+\frac n2}Q_2^{\frac32+\frac n2}+P^{-4}Q_1^{2+\frac n2}Q_2^{\frac32+\frac n2}\Bigr\}.
\end{multline*}
Using $Q_2\ll PQ_1^{-1/2}$ for the terms that increase with $Q_2$, and $Q_2\geqslant1/2$ for the remaining terms, we find that this is
\[
\ll P^\eps\Bigl\{P^{n-5}Q_1^{3-\frac n2}+P^{\frac n2-\frac72}Q_1^{\frac{n+9}4}+P^{\frac n2-\frac52}Q_1^{\frac{n+5}4}\Bigr\}.
\]
The first term here is $O(P^{n-5+\eps}Q_1^{7/3-n/6})$.

It remains to estimate the contribution from the term $Q_1^{n/3-2/3}$. This is
\begin{align*}
&\ll P^{n-5+\eps}Q_1^{\frac73-\frac n6}\sum_{Q_2}Q_2^{\frac32-\frac n2}(Q_2+V)\\
&\ll P^{n-5+\eps}Q_1^{\frac73-\frac n6}\Bigl(1+\frac{Q_1}P\Bigr).
\end{align*}
If $Q_1\leqslant P$, this is $O(P^{n-5+\eps}Q_1^{7/3-n/6})$. Otherwise, since $10/3-n/6<0$, we have
\[
P^{n-6}Q_1^{\frac{10}3-\frac n6}\leqslant P^{\frac{5n}6-\frac83}.
\]
Combining these estimates proves the proposition.
\end{proof}

We now turn to the bookkeeping. The following three lemmas are the analogues of Lemmas~\ref{lem:LPb}, \ref{lem:LPd} and~\ref{lem:LPe}. As in \S\ref{ss:book}, we shall use the consequence
\[
Q_1^{3/2}T^{5/2}\ll Z<P^{2+\eta_0}
\]
of~\eqref{eq:Z}.

\begin{lemma}\label{lem:LPsinga}
Suppose that~\eqref{eq:Z} holds. Then
\[
P^{\frac n2-\frac52}(Q_1T)^{\frac{n+5}4}\ll P^{n-5-1/2+(11/2)\eta_0}.
\]
\end{lemma}

\begin{proof}
We argue as in the proof of Lemma~\ref{lem:LPa}, taking $\lambda''=2(n+5)/(n-16)=2+42/(n-16)$. Since $T\geqslant1$, we have
\[
(Q_1T)^{(n+5)/4}\leqslant Z^{\lambda''}<P^{\lambda''(2+\eta_0)}.
\]
For $n\geqslant28$ we have $\lambda''\leqslant11/2$ and
\[
\frac n2-\frac52+2\lambda''=n-5+\Bigl\{\frac{13}2-\frac n2+\frac{84}{n-16}\Bigr\}\leqslant n-5-\frac12,
\]
since the expression in braces decreases with $n$ and equals $-1/2$ at $n=28$. This proves the lemma.
\end{proof}

\begin{lemma}\label{lem:LPsingb}
Suppose that~\eqref{eq:Z} holds, and let $\mathcal D$ be as in Proposition~\ref{prop:nonsing}. Then
\[
\mathcal D\ll P^{n-5-9/7+(44/21)\eta_0}.
\]
\end{lemma}

\begin{proof}
Since $n\geqslant28$ and $Q_1\geqslant1/2$, we have
\[
\mathcal D\ll P^{n-5}Q_1^{-7/3}T^{5/2}\max\Bigl\{1,\frac P{T^{1/2}Q_1}\Bigr\}^{-23/2}\max\Bigl\{1,\frac{T^{1/2}Q_1}P\Bigr\}.
\]
For $x>0$, we have the elementary inequality
\[
\max\{1,x\}^{-23/2}\max\{1,x^{-1}\}\leqslant x^{-115/21}.
\]
Taking $x=P/(T^{1/2}Q_1)$, we obtain
\begin{align*}
\mathcal D&\ll P^{n-5-\frac{115}{21}}Q_1^{-7/3}T^{5/2}(Q_1T^{1/2})^{115/21}\\
&=P^{n-5-\frac{115}{21}}\bigl(Q_1^{3/2}T^{5/2}\bigr)^{44/21}\\
&\ll P^{n-5-\frac{115}{21}+\frac{44}{21}(2+\eta_0)}=P^{n-5-\frac97+\frac{44}{21}\eta_0},
\end{align*}
as required.
\end{proof}

\begin{lemma}\label{lem:LPsingc}
Suppose that~\eqref{eq:Z} holds, and let $Q_2\geqslant1/2$ with $Q_1Q_2T\geqslant P^{1-\eps}$. Then
\begin{align*}
P^{n-6}T^3Q_1^{4-\frac n2}Q_2^{\frac72-\frac n2}&\ll P^{n-5-3/5+(26/5)\eta_0+n\eps},\\
P^{n-6}T^3Q_1^{\frac{10}3-\frac n6}Q_2^{\frac72-\frac n2}&\ll P^{n-5-1/6+(13/3)\eta_0+n\eps}.
\end{align*}
\end{lemma}

\begin{proof}
Since $n\geqslant28$ and $Q_1,Q_2\geqslant1/2$, the first expression is
\[
\ll P^{n-6}T^3(Q_1Q_2)^{-10},
\]
which has already been estimated in the proof of Lemma~\ref{lem:LPe}.

For the second expression, using $n\geqslant28$ and $Q_1,Q_2\geqslant1/2$, we obtain
\[
P^{n-6}T^3Q_1^{\frac{10}3-\frac n6}Q_2^{\frac72-\frac n2}\ll P^{n-6}T^3Q_1^{-4/3}Q_2^{-21/2}.
\]
The conditions on $Q_2$ give
\[
Q_2^{-21/2}\ll\min\Bigl\{1,\Bigl(\frac{Q_1T}{P^{1-\eps}}\Bigr)^{21/2}\Bigr\}\leqslant\Bigl(\frac{Q_1T}{P^{1-\eps}}\Bigr)^{47/6}.
\]
Consequently, the second expression is
\begin{align*}
&\ll P^{n-6-\frac{47}6(1-\eps)}Q_1^{-4/3}T^3(Q_1T)^{47/6}\\
&=P^{n-6-\frac{47}6(1-\eps)}\bigl(Q_1^{3/2}T^{5/2}\bigr)^{13/3}\\
&\ll P^{n-5-\frac16+\frac{13}3\eta_0+\frac{47}6\eps},
\end{align*}
which completes the proof.
\end{proof}

\begin{proposition}\label{prop:deltasing}
We have $N_\delta\ll P^{n-5-1/43+\eps}$.
\end{proposition}

\begin{proof}
We argue as in the proof of Proposition~\ref{prop:delta}, taking $\eta_0=1/43$. The first two terms in the bounds for $\cE_{\mathrm{res}}$ and $\cE_\alpha'$ are estimated by Lemmas~\ref{lem:LPa} and~\ref{lem:LPsinga}. Moreover, since $n\geqslant28$, we have $P^{5n/6-8/3}\leqslant P^{n-5-7/3}$. The term $\mathcal D$ is covered by Lemma~\ref{lem:LPsingb}, and the two terms of $\cE_\beta'$ are estimated by Lemma~\ref{lem:LPsingc}.

The savings obtained from these estimates, apart from multiples of $\eps$, are
\[
\frac16-\frac{37}6\eta_0,\qquad \frac12-\frac{11}2\eta_0,\qquad \frac73,\qquad \frac97-\frac{44}{21}\eta_0,\qquad \frac35-\frac{26}5\eta_0,\qquad \frac16-\frac{13}3\eta_0.
\]
For $\eta_0=1/43$, the smallest of these is the first, which equals $1/43$. Thus
\[
\cE_{\mathrm{res}}+\cE_{\mathrm{non}}\ll P^{n-5-1/43+\eps}.
\]
By Proposition~\ref{prop:tailsing}, the contribution from $\cE_{\mathrm{tail}}$ is negligible unless $T<P^\eps$. In this case, taking $\eps<\delta_1$, we have $Q_1>\tfrac12P^{\delta_1}$ for sufficiently large $P$, by~\eqref{eq:block}. The first two terms of Proposition~\ref{prop:tailsing} are bounded by Lemmas~\ref{lem:LPa} and~\ref{lem:LPsinga} with $T=1$, which is permissible since $Q_1^{n/8-2}\leqslant Z<P^{2+\eta_0}$, while
\[
P^{n-5}Q_1^{\frac73-\frac n6}\ll P^{n-5-7/120}.
\]
The last term is $O(P^{n-5-7/3})$, as noted above. Consequently, $\cE_{\mathrm{tail}}\ll P^{n-5-1/43+\eps}$. Summing over the $O((\log P)^2)$ dyadic blocks and rescaling $\eps$ completes the proof.
\end{proof}

\subsection{Proof of Theorems~\ref{thm:HP} and~\ref{thm:asymp} for \texorpdfstring{$d_n=0$}{d\_n=0}}

\begin{lemma}\label{lem:localsing}
For every prime $p$ there is $\bx\in\QQ_p^n\setminus\{\bzero\}$ with $C(\bx)=Q(\bx)=0$.
\end{lemma}

\begin{proof}
The restriction of $Q$ to the first $n-1\geqslant27$ variables is non-singular. As in the proof of Lemma~\ref{lem:local}, it is equivalent over $\QQ_p$ to an orthogonal sum of at least twelve hyperbolic planes and a form in at most four variables. Thus there is a twelve-dimensional linear subspace of $\QQ_p^n$ on which $Q$ vanishes identically. The result follows on applying the theorem of Lewis~\cite{Lew} to the restriction of $C$ to this subspace.
\end{proof}

The proof of Lemma~\ref{lem:series} carries over without change, with Lemma~\ref{lem:localsing} in place of Lemma~\ref{lem:local}. In particular, the singular series is absolutely convergent and satisfies $\fS=\prod_p\sigma_p>0$. Combining~\eqref{eq:split} and~\eqref{eq:Ninfty} with Proposition~\ref{prop:weyl}, Lemma~\ref{lem:majorsing} and Proposition~\ref{prop:deltasing}, we obtain
\[
N_w(P)=\fS\fJ P^{n-5}+O_\eps\bigl(P^{n-5-1/43+\eps}\bigr).
\]
Since $\fJ>0$ by Lemma~\ref{lem:SJ}(ii), this proves Theorem~\ref{thm:asymp} for $d_n=0$. Theorem~\ref{thm:HP} follows as in \S\ref{sec:proofs}.

\section{Weak approximation}\label{sec:WA}

We now prove Theorem~\ref{thm:WA}, retaining the assumptions of Theorem~\ref{thm:asymp}. We give the argument for $d_n\neq0$ and indicate the necessary modifications when $d_n=0$. Recall from \S\ref{ss:weight} that the point $\bz_0$ in the construction of $w$ may be any real common zero of $C$ and $Q$ with $0<|\bz_0|\leqslant1/4$, and that the radius $\rho_0$ may be taken arbitrarily small. In the case $d_n=0$ we impose the additional condition on $\cU$ introduced in \S\ref{sec:sing}. Throughout this section we fix $H\in\NN$ and allow the implied constants to depend on $H$.

\subsection{The asymptotic formula with a congruence condition}
For $\bb\in\ZZ^n$ we put
\[
N_w(P;\bb,H)=\sum_{\substack{\bx\in\ZZ^n,\ \bx\equiv\bb\bmod H\\ C(\bx)=Q(\bx)=0}}w(\bx/P).
\]
For each prime $p$ let $h_p=v_p(H)$, and for $k\geqslant h_p$ put
\[
\lambda_{\bb}(p^k)=\#\bigl\{\bx\bmod p^k:\ \bx\equiv\bb\pmod{p^{h_p}},\ C(\bx)\equiv Q(\bx)\equiv0\pmod{p^k}\bigr\}.
\]
In particular, $\lambda_{\bb}(p^k)=\lambda(p^k)$ whenever $p\nmid H$.

\begin{theorem}\label{thm:cong}
Let $\bb\in\ZZ^n$. The limits $\sigma_p(\bb)=\lim_{k\to\infty}p^{-k(n-2)}\lambda_{\bb}(p^k)$ exist, the product $\fS(\bb)=\prod_p\sigma_p(\bb)$ converges absolutely, and for every $\eps>0$ we have
\[
N_w(P;\bb,H)=\fS(\bb)\fJ P^{n-5}+O_\eps\bigl(P^{n-5-1/43+\eps}\bigr).
\]
Moreover, if for every prime $p\mid H$ there is a non-zero vector $\by\in\ZZ_p^n$ satisfying $\by\equiv\bb\pmod{p^{h_p}}$ and $C(\by)=Q(\by)=0$, then $\fS(\bb)>0$.
\end{theorem}

\subsection{Additive characters}
Recall the definition of $S(\alpha,\beta;\bth)$ from \S\ref{sec:dissection}. For $\bth\in\RR^n$ we put
\begin{align}
\cH(\alpha;\bth)&=\sum_{\substack{\bx\in\ZZ^n\\ Q(\bx)=0}}w(\bx/P)e\bigl(\alpha C(\bx)+\bth\cdot\bx\bigr)=\int_0^1S(\alpha,\beta;\bth)\,d\beta,\label{eq:Hthdef}\\
N_w(P;\bth)&=\sum_{\substack{\bx\in\ZZ^n\\ C(\bx)=Q(\bx)=0}}w(\bx/P)e(\bth\cdot\bx).\notag
\end{align}
By orthogonality of additive characters modulo $H$, we have
\begin{equation}\label{eq:orth}
N_w(P;\bb,H)=\frac1{H^n}\sum_{\bc\bmod H}e_H(-\bb\cdot\bc)N_w(P;\bc/H).
\end{equation}
It therefore suffices to establish an asymptotic formula for $N_w(P;\bth)$ when $\bth=\bc/H$ with $\bc\in\ZZ^n$.

Henceforth we fix such a vector $\bth$. Applying the argument in the proof of Lemma~\ref{lem:identity}, with $w(\bx/P)e(\bth\cdot\bx)$ in place of $w(\bx/P)$, we obtain
\begin{equation}\label{eq:identityth}
N_w(P;\bth)=\frac{c_*}{P^3}\sum_{q_1\leqslant r_0P^{3/2}}\ \sumstar_{a_1\bmod q_1}\int_{\RR}p_{r_1}(t)\cH\Bigl(\frac{a_1}{q_1}+\frac t{P^3};\bth\Bigr)\,dt.
\end{equation}
We use the same dissection of the range of $(q_1,t)$ as in \S\ref{sec:dissection}, writing
\begin{equation}\label{eq:splitth}
N_w(P;\bth)=N_\infty(\bth)+N_{\fM}(\bth)+N_W(\bth)+N_\delta(\bth),
\end{equation}
where the four terms correspond to the four regions in~\eqref{eq:split}. Since $\cH(\alpha;\bth)\ll P^n$, the proof of~\eqref{eq:Ninfty} carries over without change and gives
\begin{equation}\label{eq:Ninftyth}
N_\infty(\bth)\ll_N P^{-N}.
\end{equation}

\subsection{The Weyl region}

\begin{lemma}\label{lem:weylth}
We have $N_W(\bth)\ll P^{n-5-\eta_0+\eps}$.
\end{lemma}

\begin{proof}
Let $(q_1,t)\in\cR_W$ and $(a_1,q_1)=1$. As in the proof of Proposition~\ref{prop:weyl}, we have $q_1\Theta\leqslant P^{3/2+2\eps}$. Since the estimate in Lemma~\ref{lem:weyl} is uniform in $\bth$, it follows from~\eqref{eq:Hthdef} that
\[
\Bigl|\cH\Bigl(\frac{a_1}{q_1}+\frac t{P^3};\bth\Bigr)\Bigr|\ll P^{n+2n\eps}(q_1\Theta)^{-n/8}.
\]
This is precisely the analogue of~\eqref{eq:Hweyl} needed to apply the proof of Proposition~\ref{prop:weyl} to~\eqref{eq:identityth}. The lemma follows.
\end{proof}

\subsection{The major arcs}
For $q\in\NN$ we put
\begin{equation}\label{eq:Athdef}
A(q;\bth)=\one[q\bth\in\ZZ^n]\,q^{-n}\sum_{\substack{\ba\bmod q\\ \gcd(q,a_3,a_2)=1}}S(\ba,q;q\bth),\qquad \fS(\bth)=\sum_{q=1}^\infty A(q;\bth),
\end{equation}
where $A(q;\bth)$ is understood to be zero if $q\bth\notin\ZZ^n$. Taking $\bm_0=\bm$ and $V=1$ in Corollary~\ref{cor:BDHB}, we see that the bound for $S(\ba,q;\bzero)$ used in the proof of Lemma~\ref{lem:SJ}(i) holds uniformly for all $\bm\in\ZZ^n$. The same argument therefore gives
\begin{equation}\label{eq:tailth}
\sum_{q>Y}q^{-n}\sum_{\substack{\ba\bmod q\\ \gcd(q,a_3,a_2)=1}}\max_{\bm\in\ZZ^n}|S(\ba,q;\bm)|\ll Y^{7/6-n/12+\eps},
\end{equation}
for $Y\geqslant1$. In particular, the series defining $\fS(\bth)$ converges absolutely.

\begin{lemma}\label{lem:majorth}
We have $N_{\fM}(\bth)=\fS(\bth)\fJ P^{n-5}+O(P^{n-5-1/40})$.
\end{lemma}

\begin{proof}
We retain the notation and hypotheses of Lemma~\ref{lem:majorS} and its proof. The additional linear phase $e(\bth\cdot\bx)$ has the effect of translating the Fourier transform by $\bth$. Thus Poisson summation gives
\begin{equation}\label{eq:poissonth}
S(\alpha,\beta;\bth)=L^n\sum_{\bm\in\ZZ^n}S((a_1q_2,a_2q_1),q_1q_2;\bm)\,J\bigl(\bgam;L(\bm-q_1q_2\bth)\bigr),
\end{equation}
where $L=P/(q_1q_2)$, $t_2=z_2P^2$ and $\bgam=(t,t_2)$. As in the proof of Lemma~\ref{lem:majorS}, we have
\[
S((a_1q_2,a_2q_1),q_1q_2;\bm)\ll q_1^{2n}q_2^{n/2}
\]
uniformly in $\bm$.

Writing $\bv=\bm-q_1q_2\bth$, we see that $H\bv\in\ZZ^n$, and hence
\[
\bv=\bzero\qquad\text{or}\qquad|\bv|\geqslant\frac1H.
\]
The term with $\bv=\bzero$ occurs only when $q_1q_2\bth\in\ZZ^n$, and its contribution to~\eqref{eq:poissonth} is $L^nS^*(a_1,q_1;a_2,q_2;\bth)J(\bgam;\bzero)$, where
\begin{equation}\label{eq:Sstarth}
S^*(a_1,q_1;a_2,q_2;\bth)=\one[q_1q_2\bth\in\ZZ^n]\sum_{\bk\bmod q_1q_2}e\Bigl(\frac{a_1C(\bk)}{q_1}+\frac{a_2Q(\bk)}{q_2}+\bth\cdot\bk\Bigr).
\end{equation}
Here the sum is understood to be zero if $q_1q_2\bth\notin\ZZ^n$. In particular,
\[
S^*(a_1,q_1;a_2,q_2;\bth)\ll q_1^{2n}q_2^{n/2}.
\]

We claim that
\begin{equation}\label{eq:majerrth}
L^nq_1^{2n}q_2^{n/2}\sum_{\substack{\bm\in\ZZ^n\\ \bv\neq\bzero}}|J(\bgam;L\bv)|\ll P^{n/2+8n\delta_1}.
\end{equation}
Indeed, the vectors $\bv$ lie in $H^{-1}\ZZ^n$, and the number of non-zero vectors in this lattice of norm at most $X$ is $O_H(X^n)$. Consequently, for $N>n$ and $A\geqslant1$ we have
\[
\sum_{\bv\neq\bzero}(A+|L\bv|)^{-N}\ll_{N,H}L^{-n}A^{n-N}.
\]
The proof of~\eqref{eq:majerr} thus applies with $\bv$ in place of $\bm$. More precisely, if $|t_2|<K_0(1+|t|)$, then $\|\bgam\|\ll P^{\delta_1}$, and Lemma~\ref{lem:Jii} gives
\[
\sum_{\bv\neq\bzero}|J(\bgam;L\bv)|\ll_H L^{-n}\|\bgam\|^n.
\]
The left-hand side of~\eqref{eq:majerrth} is therefore $O_H(P^{n/2+3n\delta_1})$. If $|t_2|\geqslant K_0(1+|t|)$, we use Lemma~\ref{lem:Jv} to obtain
\[
\sum_{\bv\neq\bzero}|J(\bgam;L\bv)|\ll_H P^\eps L^{-n}|t_2|^{n/2}.
\]
Since $q_2|t_2|\leqslant P$, this gives $O_H(P^{n/2+2n\delta_1+\eps})$ for the left-hand side of~\eqref{eq:majerrth}. This establishes the claim.

Combining~\eqref{eq:poissonth}, \eqref{eq:Sstarth} and~\eqref{eq:majerrth}, we obtain
\begin{equation}\label{eq:majorSth}
S(\alpha,\beta;\bth)=\frac{P^n}{(q_1q_2)^n}S^*(a_1,q_1;a_2,q_2;\bth)J\bigl((t,z_2P^2);\bzero\bigr)+O\bigl(P^{n/2+8n\delta_1}\bigr).
\end{equation}
Since the bound for $S^*(a_1,q_1;a_2,q_2;\bth)$ is the same as that for $S^*(a_1,q_1;a_2,q_2)$, the argument leading to~\eqref{eq:NMmain} carries over without change. We thus have
\begin{multline}\label{eq:NMth}
N_{\fM}(\bth)=P^{n-5}\bigl(\fJ+O_N(P^{-N})\bigr)\sum_{q_1\leqslant P^{\delta_1}}\ \sum_{q_2\leqslant P^{\delta_2}}\ \sumstar_{a_1\bmod q_1}\ \sumstar_{a_2\bmod q_2}\frac{S^*(a_1,q_1;a_2,q_2;\bth)}{(q_1q_2)^n}\\
+O\bigl(P^{n-5-17/40}\bigr).
\end{multline}

It remains to identify the sum over the quadruples $(q_1,a_1,q_2,a_2)$. As in the proof of Proposition~\ref{prop:major}, put $q=\operatorname{lcm}(q_1,q_2)$ and $\ba=(a_1q/q_1,a_2q/q_2)$. We claim that
\begin{equation}\label{eq:meanpsi}
\frac{S^*(a_1,q_1;a_2,q_2;\bth)}{(q_1q_2)^n}=\one[q\bth\in\ZZ^n]\,q^{-n}S(\ba,q;q\bth),
\end{equation}
with the right-hand side interpreted as zero when $q\bth\notin\ZZ^n$. If $q_1q_2\bth\notin\ZZ^n$, then both sides vanish. Otherwise, on writing $\bk=\bk_0+q\mathbf j$ in~\eqref{eq:Sstarth}, with $\bk_0$ modulo $q$ and $\mathbf j$ modulo $q_1q_2/q$, we obtain
\[
S^*(a_1,q_1;a_2,q_2;\bth)=\sum_{\bk_0\bmod q}e_q\bigl(a_3C(\bk_0)+a_2Q(\bk_0)\bigr)e(\bth\cdot\bk_0)\sum_{\mathbf j\bmod q_1q_2/q}e(q\bth\cdot\mathbf j).
\]
Here $\ba=(a_3,a_2)$ in the phase on the right. By orthogonality, the sum over $\mathbf j$ vanishes unless $q\bth\in\ZZ^n$, in which case it equals $(q_1q_2/q)^n$. This proves~\eqref{eq:meanpsi}.

It follows that the sum in~\eqref{eq:NMth} consists of the corresponding terms in the series defining $\fS(\bth)$. Since every pair $(q,\ba)$ with $q\leqslant P^{\delta_1}$ occurs, we deduce from~\eqref{eq:tailth} that this sum is
\[
\fS(\bth)+O\bigl(P^{-7\delta_1/6+\eps}\bigr).
\]
Recalling that $\delta_1=1/40$, we obtain the desired estimate from~\eqref{eq:NMth} upon taking $\eps$ sufficiently small.

When $d_n=0$, we use Lemma~\ref{lem:Jsing} in place of Lemma~\ref{lem:Jv} and the bound $O(q_1^{2n}q_2^{(n+1)/2})$ for the complete sums, as in the proof of Lemma~\ref{lem:majorsing}. This gives~\eqref{eq:majorSth} with error $O(P^{(n+1)/2+8n\delta_1})$ and~\eqref{eq:NMth} with error $O(P^{n-5-3/8})$. The rest of the argument is unchanged.
\end{proof}

\subsection{The nested \texorpdfstring{$\delta$}{delta}-symbol}
For $\bv\in\RR^n$ we define $I_{q_1,q_2}(t;\bv)$ by~\eqref{eq:Idef}, with $\bv$ in place of $\bm$.

\begin{lemma}\label{lem:nestedth}
Let $(q_1,t)\in\cR_\delta$. Then
\[
\sumstar_{a_1\bmod q_1}\cH\Bigl(\frac{a_1}{q_1}+\frac t{P^3};\bth\Bigr)=\frac{c_R P^n}{R^2}\sum_{q_2\leqslant4R}\frac1{(q_1q_2)^n}\sum_{\bm\in\ZZ^n}S_{q_1,q_2}(\bm)\,I_{q_1,q_2}(t;\bm-q_1q_2\bth).
\]
Moreover, Lemmas~\ref{lem:Ii}, \ref{lem:Iii} and~\ref{lem:Iiii} hold for $I_{q_1,q_2}(t;\bv)$ with any $\bv\in\RR^n$ in place of $\bm$, where $\bu=P\bv/(q_1q_2)$.
\end{lemma}

\begin{proof}
Applying the argument of \S\ref{sss:second} with the additional factor $e(\bth\cdot\bx)$, we obtain the following analogue of~\eqref{eq:Hsecond}:
\begin{multline*}
\cH(\alpha;\bth)=\frac{c_R}{R^2}\sum_{q_2\leqslant4R}\ \sumstar_{a_2\bmod q_2}\ \sum_{\substack{\bx\in\ZZ^n\\ q_1\mid Q(\bx)}}w(\bx/P)e\Bigl(\alpha C(\bx)+\frac{a_2Q(\bx)}{q_1q_2}+\bth\cdot\bx\Bigr)\\
\times g_{q_2/R}\bigl(\Theta Q(\bx/P)\bigr).
\end{multline*}
We now proceed as in the proof of Lemma~\ref{lem:nested}, putting $\alpha=a_1/q_1+tP^{-3}$ and $q=q_1q_2$. With $F$ as in that proof, the function to which Poisson summation is applied is now $F_{\bth}(\bx)=F(\bx)e(\bth\cdot\bx)$. Its Fourier transform satisfies
\begin{equation}\label{eq:Fth}
\widehat{F_{\bth}}(\bm/q)=\widehat F(\bm/q-\bth)=P^nI_{q_1,q_2}(t;\bm-q_1q_2\bth).
\end{equation}
The complete exponential sums are unaffected by this modification. Inserting~\eqref{eq:Fth} into the Poisson summation formula and summing over the reduced residues $a_1$ modulo $q_1$, we obtain the first assertion.

For the second assertion, note that the representation~\eqref{eq:IJ} remains valid with $\bu=P\bv/(q_1q_2)$. None of the proofs of Lemmas~\ref{lem:Ii}, \ref{lem:Iii} and~\ref{lem:Iiii} uses the integrality of $\bm$. They therefore apply without change to any $\bv\in\RR^n$, with the indicated choice of $\bu$.
\end{proof}

The new feature is that the range of $\bm$ is centred at $q_1q_2\bth$, which depends on $q_2$. When $d_n=0$, this is already permitted in Proposition~\ref{prop:meansing}. For $d_n\neq0$, however, we require the following variant of Proposition~\ref{prop:mean}.

\begin{proposition}\label{prop:meanth}
Suppose that $d_n\neq0$. Let $Q_1,Q_2\geqslant1/2$ and $V,V_0\geqslant1$, and for each $q_1$ let $\bm_0(q_1)\in\RR^n$ with $|\bm_0(q_1)|\leqslant V_0$. Then the bound of Proposition~\ref{prop:mean} holds for the sum
\[
\sum_{Q_1<q_1\leqslant2Q_1}\ \sum_{Q_2<q_2\leqslant2Q_2}\ \sum_{\substack{\bm\in\ZZ^n\\ |\bm-\bm_0(q_1)-q_1q_2\bth|\leqslant V}}|S_{q_1,q_2}(\bm)|.
\]
\end{proposition}

\begin{proof}
We follow the proof of Proposition~\ref{prop:mean}, removing the dependence of the centre on $q_2$ by a translation of $\bm$. Recall that $\bth=\bc/H$ with $\bc\in\ZZ^n$.

Fix $q_1\in(Q_1,2Q_1]$ and write $\bm_0=\bm_0(q_1)$. We use the same factorisations
\[
q_2=g_2\varrho_2e,\qquad q_1=g_1\varrho_1,\qquad (e,q_1)=1
\]
as in the proof of Proposition~\ref{prop:mean}. For fixed $g_2$ and $\varrho_2$, we subdivide the sum over $e$ into residue classes modulo $H$. Suppose that $e\equiv e_0\pmod H$, with $0\leqslant e_0<H$, and put
\[
\bv_1=q_1g_2\varrho_2e_0\bth,\qquad \bl=q_1g_2\varrho_2\frac{e-e_0}{H}\bc.
\]
Then $\bl\in\ZZ^n$ and
\[
q_1q_2\bth=\bv_1+\bl.
\]
Writing $\bm=\bm'+\bl$, the condition on $\bm$ becomes
\begin{equation}\label{eq:mprime}
|\bm'-\bm_0-\bv_1|\leqslant V,
\end{equation}
which is independent of $e$.

By Lemma~\ref{lem:multi}, we have
\[
|S_{q_1,q_2}(\bm)|=|S_{\varrho_1,\varrho_2}(\bm)|\,|S_{1,e}(\bm)|\,|S_{g_1,g_2}(\bm)|.
\]
Since $\varrho_1\varrho_2\mid q_1g_2\varrho_2$, we have $\bl\equiv\bzero\pmod{\varrho_1\varrho_2}$, and hence
\[
S_{\varrho_1,\varrho_2}(\bm)=S_{\varrho_1,\varrho_2}(\bm').
\]
The factor $S_{g_1,g_2}(\bm)$ is estimated by Lemma~\ref{lem:mixed}, as before. It remains to consider the greatest common divisor involving $\Qt(\bm)$ in the bound for $S_{1,e}(\bm)$ given by Lemma~\ref{lem:gauss}. Since
\[
H\bm=H\bm'+q_1g_2\varrho_2(e-e_0)\bc\equiv H(\bm'-\bv_1)\pmod e,
\]
we have
\begin{equation}\label{eq:QtH}
\begin{gathered}
H^2\Qt(\bm)\equiv\Qt_H(\bm')\pmod e,\\
\Qt_H(\bm')=\Qt\bigl(H(\bm'-\bv_1)\bigr)=H^2\Qt(\bm'-\bv_1)\in\ZZ.
\end{gathered}
\end{equation}
Let $e'$ be the largest divisor of $e$ supported on the prime divisors of $\Delta H$, and put $e''=e/e'$. Since $e^\flat\mid e'$ and $(e'',H)=1$, it follows from~\eqref{eq:QtH} that
\[
\bigl(e^\flat\bigr)^{1/2}\bigl(e^\sharp,\Qt(\bm)\bigr)^{1/2}\leqslant(e')^{1/2}\bigl(e'',\Qt_H(\bm')\bigr)^{1/2}.
\]
Combining Lemmas~\ref{lem:gauss} and~\ref{lem:mixed} with the above observations, we obtain
\[
|S_{q_1,q_2}(\bm)|\leqslant|S_{\varrho_1,\varrho_2}(\bm')|A^{\omega(e)}e^{(n+1)/2}(e')^{1/2}\bigl(e'',\Qt_H(\bm')\bigr)^{1/2}(g_1g_2)^{n/2+1}.
\]

Put $E=2Q_2/(g_2\varrho_2)$. Dropping the congruence condition on $e$ in the resulting upper bound, we may sum over $e\leqslant E$ as in the proof of Proposition~\ref{prop:mean}, with $\Delta H$ in place of $\Delta$. This gives
\begin{equation}\label{eq:esumth}
\sum_{e\leqslant E}A^{\omega(e)}e^{(n+1)/2}(e')^{1/2}\bigl(e'',\Qt_H(\bm')\bigr)^{1/2}\ll E^{(n+3)/2+\eps}\times
\begin{cases}
\tau(|\Qt_H(\bm')|),&\Qt_H(\bm')\neq0,\\
E^{1/2},&\Qt_H(\bm')=0.
\end{cases}
\end{equation}
By~\eqref{eq:mprime}, we have $|\bm'-\bv_1|\leqslant V+V_0$, and hence $|\Qt_H(\bm')|\ll_H(V+V_0)^2$. Thus the divisor function in~\eqref{eq:esumth} is $O_H((VV_0)^\eps)$, upon rescaling $\eps$.

It remains to estimate the sums of $|S_{\varrho_1,\varrho_2}(\bm')|$ over the vectors satisfying~\eqref{eq:mprime}, and over those satisfying the additional condition $\Qt(\bm'-\bv_1)=0$. For the former we apply Lemma~\ref{lem:rest1} with centre $\bm_0+\bv_1$, and for the latter we apply Lemma~\ref{lem:rest2} with the same centre and with $\bm_1=\bv_1$. Since both estimates are uniform in these vectors, the resulting bounds are precisely those obtained in the proof of Proposition~\ref{prop:mean}.

Summing over the $H$ residue classes $e_0$ introduces only a constant depending on $H$. The remaining summations over $g_2$, $\varrho_2$ and $q_1$ are carried out as in the proof of Proposition~\ref{prop:mean}, yielding the asserted bound.
\end{proof}

\begin{proposition}\label{prop:deltath}
We have $N_\delta(\bth)\ll P^{n-5-1/43+\eps}$.
\end{proposition}

\begin{proof}
We follow the argument of \S\ref{sec:delta}. Inserting Lemma~\ref{lem:nestedth} into the contribution to~\eqref{eq:identityth} from $\cR_\delta$, and recalling that $c_*,c_R,p_{r_1}(t)\ll1$, we obtain
\begin{equation}\label{eq:Ndeltath}
N_\delta(\bth)\ll P^{n-3}\sum_{q_1}\int_{(q_1,t)\in\cR_\delta}\frac1{R^2}\sum_{q_2\leqslant4R}\frac1{(q_1q_2)^n}\sum_{\bm\in\ZZ^n}|S_{q_1,q_2}(\bm)|\,|I_{q_1,q_2}(t;\bm-q_1q_2\bth)|\,dt.
\end{equation}
Throughout the proof we write $\bv=\bm-q_1q_2\bth$ and $\bu=P\bv/(q_1q_2)$. Since $H\bv\in\ZZ^n$, we have
\begin{equation}\label{eq:vlowerdelta}
\bv=\bzero\qquad\text{or}\qquad|\bv|\geqslant\frac1H.
\end{equation}

We first dispose of the negligible terms. For fixed $q_1$ and $q_2$, the non-zero vectors $\bv$ are distinct points of $H^{-1}\ZZ^n$, so that $\sum_{\bv\neq\bzero}|\bv|^{-N}\ll_{N,H}1$ for $N>n$. It follows from Lemma~\ref{lem:nestedth} and~\eqref{eq:Striv} that the terms with $\bv\neq\bzero$ and $|\bu|\geqslant P^\eps\Theta/r_2$ make a negligible contribution to~\eqref{eq:Ndeltath}. For the remaining vectors we have $|\bv|<P^\eps(q_1\Theta)^{1/2}\leqslant P^{3/4+\eps}$, by~\eqref{eq:Rsize}. Thus the term $P^{-N}$ in Lemma~\ref{lem:Iiii} also contributes $O_N(P^{-N})$, upon taking the decay exponent sufficiently large.

We now subdivide $\cR_\delta$ into the blocks $\mathcal B(Q_1,T)$ introduced in \S\ref{ss:blocks}. By Lemma~\ref{lem:nestedth}, the contribution from each block to the right-hand side of~\eqref{eq:Ndeltath} is
\[
\ll\cE_{\mathrm{res}}+\cE_{\mathrm{non}}+\cE_{\mathrm{tail}}+P^{-N},
\]
where the three quantities are defined as in~\eqref{eq:Eres}--\eqref{eq:Etail}, with the present choice of $\bu$ and with the condition $\bm\neq\bzero$ replaced by $\bv\neq\bzero$. In particular, the term with $\bv=\bzero$, if it occurs, is included in $\cE_{\mathrm{tail}}$. We show that the bounds of Propositions~\ref{prop:res}, \ref{prop:non} and~\ref{prop:tail} remain valid.

For $\cE_{\mathrm{res}}$, the conditions on $\bu$ give
\[
\frac{c_1K_0TQ_1Q_2}{P}\leqslant|\bv|<M_0.
\]
We subdivide this range into the dyadic shells $M'<|\bv|\leqslant2M'$ satisfying~\eqref{eq:Mrange}, including the vectors with $0<|\bv|\leqslant1/2$ in the shell corresponding to $M'=1/2$. By~\eqref{eq:vlowerdelta}, we have $|\bv|\gg_H M'$ throughout each such shell, and hence
\[
|\bu|^{1-n/2}\ll_H\Bigl(\frac{PM'}{Q_1Q_2}\Bigr)^{1-n/2}.
\]
On applying Proposition~\ref{prop:meanth} with $\bm_0=\bzero$ and $V=2M'$, we recover~\eqref{eq:resthree}. The rest of the proof of Proposition~\ref{prop:res} is unchanged.

For $\cE_{\mathrm{non}}$, we apply Lemma~\ref{lem:Jiv} with the present $\bu$. The condition on $\bm$ in the analogue of~\eqref{eq:measure} becomes
\[
\Bigl|\bm-q_1q_2\bth-\frac{q_1q_2}{P}\nabla f_{\bgam}(\bz)\Bigr|\leqslant\frac{\rho q_1q_2}{P},
\]
where $\bgam=(t,\tau\Theta)$ and $\rho=P^\eps\|\bgam\|^{1/2}$. For fixed $\bz$, $q_1$, $t$ and $\tau$, we cover the segment traced out by $(q_1q_2/P)\nabla f_{\bgam}(\bz)$ as in the proof of Proposition~\ref{prop:non}. This gives a collection of sets of the form
\[
\{\bm\in\ZZ^n:\ |\bm-\bm_0-q_1q_2\bth|\leqslant2V\},
\]
where the centres $\bm_0$ are independent of $q_2$ and their number satisfies~\eqref{eq:balls}. Moreover, their norms are bounded by a fixed power of $P$. As before, the existence of a vector $\bm$ with $\bv\neq\bzero$ satisfying the above condition implies
\[
\frac1H\leqslant|\bv|\ll\frac{P^\eps Q_1Q_2T}{P}.
\]
Thus~\eqref{eq:exist} remains valid for sufficiently large $P$. Applying Proposition~\ref{prop:meanth} to each of the covering sets, we recover~\eqref{eq:nonsum}, and the bound of Proposition~\ref{prop:non} follows.

Finally, in $\cE_{\mathrm{tail}}$ the condition $|\bu|\leqslant P^\eps\Theta$ gives
\[
|\bm-q_1q_2\bth|\leqslant8P^\eps TQ_1Q_2/P.
\]
Applying Proposition~\ref{prop:meanth} with $\bm_0=\bzero$ and $V=\max\{1,8P^\eps TQ_1Q_2/P\}$, we recover~\eqref{eq:tailsum}. This gives the bound of Proposition~\ref{prop:tail}.

All three estimates having been established, the required bound for $N_\delta(\bth)$ follows from Lemmas~\ref{lem:LPa}--\ref{lem:LPe}, exactly as in the proof of Proposition~\ref{prop:delta}.

When $d_n=0$, we proceed in the same way, using the quantities $\cE_{\mathrm{res}}$, $\cE_{\mathrm{non}}$ and $\cE_{\mathrm{tail}}$ of \S\ref{sec:sing}. Proposition~\ref{prop:meansing} allows the centres to depend on both $q_1$ and $q_2$, and hence accommodates the additional translation by $q_1q_2\bth$ without further modification. The observations above concerning the smallest shell and the condition~\eqref{eq:exist} remain valid. We thus recover the bounds of Propositions~\ref{prop:ressing}, \ref{prop:nonsing} and~\ref{prop:tailsing}, from which the result follows as in the proof of Proposition~\ref{prop:deltasing}.
\end{proof}

\subsection{The singular series}

\begin{lemma}\label{lem:seriesth}
Let $\bb\in\ZZ^n$. The limits $\sigma_p(\bb)$ exist, the product $\fS(\bb)=\prod_p\sigma_p(\bb)$ converges absolutely, and
\[
\frac1{H^n}\sum_{\bc\bmod H}e_H(-\bb\cdot\bc)\fS(\bc/H)=\fS(\bb).
\]
Moreover, the last assertion of Theorem~\ref{thm:cong} holds.
\end{lemma}

\begin{proof}
For $q\in\NN$ put $g=(q,H)$ and define
\begin{equation}\label{eq:Bdef}
B(q)=\Bigl(\frac gq\Bigr)^n\sum_{\substack{\ba\bmod q\\ \gcd(q,a_3,a_2)=1}}\ \sum_{\substack{\by\bmod q\\ \by\equiv\bb\bmod g}}e_q\bigl(a_3C(\by)+a_2Q(\by)\bigr).
\end{equation}
We first relate $B(q)$ to the sums $A(q;\bc/H)$. By~\eqref{eq:Athdef}, only those $\bc$ for which $q\bc/H\in\ZZ^n$ contribute to the sum over $\bc$. Equivalently, $\bc=(H/g)\bc'$ with $\bc'$ modulo $g$. It follows that
\begin{multline*}
\sum_{\bc\bmod H}e_H(-\bb\cdot\bc)A(q;\bc/H)\\
=q^{-n}\sum_{\substack{\ba\bmod q\\ \gcd(q,a_3,a_2)=1}}\ \sum_{\by\bmod q}e_q\bigl(a_3C(\by)+a_2Q(\by)\bigr)\sum_{\bc'\bmod g}e_g\bigl(\bc'\cdot(\by-\bb)\bigr).
\end{multline*}
Evaluating the inner sum by orthogonality, we obtain
\begin{equation}\label{eq:AB}
\frac1{H^n}\sum_{\bc\bmod H}e_H(-\bb\cdot\bc)A(q;\bc/H)=\frac{B(q)}{H^n}.
\end{equation}
Since the series $\fS(\bc/H)$ converge absolutely by~\eqref{eq:tailth}, this also shows that $\sum_q|B(q)|<\infty$.

Next we show that $B$ is multiplicative. Let $q=q'q''$ with $(q',q'')=1$. Since $(q,H)=(q',H)(q'',H)$, the condition $\by\equiv\bb\pmod{(q,H)}$ is equivalent to the corresponding conditions modulo $(q',H)$ and $(q'',H)$. Moreover, by the Chinese remainder theorem, we have
\[
e_q\bigl(a_3C(\by)+a_2Q(\by)\bigr)=e_{q'}\bigl(a_3'C(\by')+a_2'Q(\by')\bigr)e_{q''}\bigl(a_3''C(\by'')+a_2''Q(\by'')\bigr),
\]
where $\by'$ and $\by''$ are the reductions of $\by$ modulo $q'$ and $q''$, respectively, and $\ba'=\overline{q''}\ba\bmod q'$, $\ba''=\overline{q'}\ba\bmod q''$. The bars here denote the appropriate multiplicative inverses. The conditions on $\ba$ are equivalent to the corresponding conditions on $\ba'$ and $\ba''$. Consequently,
\[
B(q'q'')=B(q')B(q'')\qquad\text{for }(q',q'')=1.
\]
By absolute convergence, we deduce that
\begin{equation}\label{eq:Bprod}
\sum_{q=1}^\infty B(q)=\prod_p\sum_{j=0}^\infty B(p^j).
\end{equation}

We now interpret the factors on the right as local densities. Fix a prime $p$, write $h=h_p$, and let $k\geqslant h$. By orthogonality of characters, grouping the pairs of residues according to their common divisor with $p^k$ as in the proof of~\eqref{eq:lamA}, we obtain
\begin{equation}\label{eq:lamb}
\lambda_{\bb}(p^k)=p^{-2k}\sum_{j=0}^k\ \sum_{\substack{\ba\bmod p^j\\ \gcd(p^j,a_3,a_2)=1}}\ \sum_{\substack{\bx\bmod p^k\\ \bx\equiv\bb\bmod p^h}}e_{p^j}\bigl(a_3C(\bx)+a_2Q(\bx)\bigr).
\end{equation}
Put $g_j=(p^j,H)=p^{\min\{h,j\}}$. The reduction modulo $p^j$ of the vectors $\bx$ in the inner sum runs over the vectors $\by\bmod p^j$ with $\by\equiv\bb\pmod{g_j}$, each occurring $p^{(k-h)n}(g_j/p^j)^n$ times. Hence it follows from~\eqref{eq:Bdef} and~\eqref{eq:lamb} that
\[
\lambda_{\bb}(p^k)=p^{-2k}p^{(k-h)n}\sum_{j=0}^kB(p^j).
\]
Dividing by $p^{k(n-2)}$ and letting $k\to\infty$, we obtain
\[
\sigma_p(\bb)=p^{-hn}\sum_{j=0}^\infty B(p^j).
\]
In particular, the limit defining $\sigma_p(\bb)$ exists. Since $\sigma_p(\bb)=\sigma_p$ for $p\nmid H$, the product $\fS(\bb)$ converges absolutely by~\eqref{eq:sigconv}. Moreover, using $\prod_pp^{h_pn}=H^n$ in~\eqref{eq:Bprod}, we find that
\[
\sum_{q=1}^\infty B(q)=H^n\prod_p\sigma_p(\bb).
\]
Summing~\eqref{eq:AB} over $q$, we conclude that
\[
\frac1{H^n}\sum_{\bc\bmod H}e_H(-\bb\cdot\bc)\fS(\bc/H)=\prod_p\sigma_p(\bb)=\fS(\bb).
\]

It remains to establish the positivity of $\fS(\bb)$ under the local solubility condition in Theorem~\ref{thm:cong}. By Lemma~\ref{lem:series} and its analogue for $d_n=0$, we have $\prod_{p\nmid H}\sigma_p(\bb)=\prod_{p\nmid H}\sigma_p>0$. It therefore suffices to show that $\sigma_p(\bb)>0$ for every prime $p\mid H$.

Fix such a prime $p$, write $h=h_p$, and let $\by\in\ZZ_p^n\setminus\{\bzero\}$ satisfy $C(\by)=Q(\by)=0$ and $\by\equiv\bb\pmod{p^h}$. By the non-singularity of $X$, there is a non-vanishing minor $M(\by)$ of the matrix with rows $\nabla C(\by)$ and $\nabla Q(\by)$, as in the proof of Lemma~\ref{lem:series}. Let $\mu=v_p(M(\by))$ and put
\[
k_0=\max\{2\mu+1,h+\mu\}.
\]
For each choice of the coordinates $y_l'\equiv y_l\pmod{p^{k_0}}$, with $l\neq i,j$, we take $y_i'=y_i$ and $y_j'=y_j$. Then
\[
C(\by')\equiv Q(\by')\equiv0\pmod{p^{k_0}},\qquad v_p(M(\by'))=\mu.
\]
By Hensel's lemma, in the form stated in the proof of Lemma~\ref{lem:series}, there is a common zero $\bx\in\ZZ_p^n$ of $C$ and $Q$ satisfying
\[
x_l=y_l'\quad(l\neq i,j),\qquad \bx\equiv\by'\pmod{p^{k_0-\mu}}.
\]
Since $k_0-\mu\geqslant h$, we have $\bx\equiv\by\equiv\bb\pmod{p^h}$. Thus, as in the proof of~\eqref{eq:lamlower}, varying the $n-2$ free coordinates modulo $p^k$ gives
\[
\lambda_{\bb}(p^k)\geqslant p^{(k-k_0)(n-2)}\qquad(k\geqslant k_0).
\]
It follows that
\[
\sigma_p(\bb)=\lim_{k\to\infty}p^{-k(n-2)}\lambda_{\bb}(p^k)\geqslant p^{-k_0(n-2)}>0.
\]
This completes the proof.
\end{proof}

\subsection{Proof of Theorem~\ref{thm:cong}}
Let $\bth=\bc/H$ with $\bc\in\ZZ^n$. Combining~\eqref{eq:splitth} and~\eqref{eq:Ninftyth} with Lemmas~\ref{lem:weylth} and~\ref{lem:majorth} and Proposition~\ref{prop:deltath}, and recalling that $\eta_0=1/43$, we obtain
\[
N_w(P;\bc/H)=\fS(\bc/H)\fJ P^{n-5}+O_\eps\bigl(P^{n-5-1/43+\eps}\bigr).
\]
Inserting this into~\eqref{eq:orth} and applying Lemma~\ref{lem:seriesth}, we deduce that
\[
N_w(P;\bb,H)=\fS(\bb)\fJ P^{n-5}+O_\eps\bigl(P^{n-5-1/43+\eps}\bigr).
\]
The remaining assertions of the theorem are contained in Lemma~\ref{lem:seriesth}.

\subsection{Proof of Theorem~\ref{thm:WA}}
We may suppose that $X(\RR)\neq\emptyset$, since otherwise there is nothing to prove. Moreover, weak approximation is invariant under linear changes of variables over $\QQ$, so we may assume that $X$ is given by $C=Q=0$ with $C$ and $Q$ as in~\eqref{eq:normal}.

Let $\mathcal S$ be a finite set of primes, let $\xi_\infty\in X(\RR)$ and $\xi_p\in X(\QQ_p)$ for $p\in\mathcal S$, and let $\mathcal W_\infty$ and $\mathcal W_p$ be open neighbourhoods of these points in $X(\RR)$ and $X(\QQ_p)$, respectively. It suffices to find a rational point lying in $\mathcal W_\infty$ and in $\mathcal W_p$ for every $p\in\mathcal S$.

Choose representatives $\xi_\infty=[\bz_0]$ with $0<|\bz_0|\leqslant1/4$, and $\xi_p=[\bb_p]$ with $\bb_p\in\ZZ_p^n$ primitive for $p\in\mathcal S$. By continuity of the natural maps to projective space, there are $\rho_0>0$ and $k\in\NN$ such that
\[
[\bz]\in\mathcal W_\infty
\]
whenever $C(\bz)=Q(\bz)=0$ and $|\bz-\bz_0|\leqslant\rho_0$, and
\[
[\by]\in\mathcal W_p
\]
whenever $C(\by)=Q(\by)=0$, $\by\in\ZZ_p^n$ and $\by\equiv\bb_p\pmod{p^k}$, for $p\in\mathcal S$. On decreasing $\rho_0$ if necessary, we may construct the weight $w$ as in \S\ref{ss:weight}, with the additional condition of \S\ref{sec:sing} when $d_n=0$.

Put $H=\prod_{p\in\mathcal S}p^k$. By the Chinese remainder theorem, there is $\bb\in\ZZ^n$ such that $\bb\equiv\bb_p\pmod{p^k}$ for every $p\in\mathcal S$. Since each $\bb_p$ is a non-zero common zero of $C$ and $Q$, the local solubility condition in Theorem~\ref{thm:cong} is satisfied. Thus $\fS(\bb)>0$. Moreover, $\fJ>0$ by Lemma~\ref{lem:SJ}(ii), and hence Theorem~\ref{thm:cong} gives $N_w(P;\bb,H)>0$ for sufficiently large $P$.

It follows that there is $\bx\in\ZZ^n$ with $C(\bx)=Q(\bx)=0$, $\bx\equiv\bb\pmod H$ and $w(\bx/P)>0$. In particular, $\bx\neq\bzero$ by (U1), and
\[
|\bx/P-\bz_0|\leqslant\rho_0,\qquad \bx\equiv\bb_p\pmod{p^k}\quad(p\in\mathcal S).
\]
By our choice of $\rho_0$ and $k$, the rational point $[\bx]=[\bx/P]$ belongs to $\mathcal W_\infty$ and to $\mathcal W_p$ for every $p\in\mathcal S$. This completes the proof of Theorem~\ref{thm:WA}.

\subsection*{AI Declaration}
The strategy of the paper, the structure of the proofs and most of the ideas are due to the author, who directed the work throughout. The author used the AI system Claude (Anthropic) to work out details of the proofs, to check arguments, calculations and references, and to revise the exposition. The author has checked all the statements and proofs and takes full responsibility for the content of the paper.

\subsection*{Acknowledgements}
The author is grateful to Professor Ritabrata Munshi for suggesting this problem and for several helpful discussions. This work was initiated at the Indian Statistical Institute, Kolkata, and completed at the Indian Institute of Technology Bombay. The author thanks both institutions for providing excellent working environments and acknowledges the support of a Research Associate fellowship at the Indian Statistical Institute, Kolkata, and a Project Research Scientist position at the Indian Institute of Technology Bombay (Project Code No.~RD/0525-IRCCSH0-005).

\end{document}